\ExplSyntaxOn
\msg_new:nnn { tex-studies-arxiv } { xelatex-required }
{ This~arXiv~wrapper~requires~XeLaTeX.~Run~latexmk~-xelatex. }
\sys_if_engine_xetex:F
{ \msg_fatal:nn { tex-studies-arxiv } { xelatex-required } }
\ExplSyntaxOff

\documentclass[12pt, reqno]{amsart}
\makeatletter
\ExplSyntaxOn

\ExplSyntaxOff

\def\part{\@startsection{part}{0}%
  \z@{\linespacing\@plus\linespacing}{.5\linespacing}%
  {\normalfont\bfseries\centering}}
\def\yj@part{part}
\def\@seccntformat#1{%
  \expandafter\ifx\csname yj@#1\endcsname\yj@part
    \csname the#1\endcsname\@secnumpunct
  \else
    \protect\textup{\protect\@secnumfont
      \csname the#1\endcsname
      \protect\@secnumpunct
    }%
  \fi
}
\ExplSyntaxOn

\keys_define:nn { yj-bib }
  {}

\usepackage[
  backend=biber,
  datamodel=yj-amsalpha,
  backref=true,
  bibstyle=alphabetic,
  citestyle=yj-amsalpha,
  isbn=false,
  doi=false,
  url=false,
  giveninits=true,
  maxnames=4,
  minnames=4,
  date=year,
  labeldate=year
]{biblatex}
\usepackage{biblatex-shortfields}

\newtoggle{bbx:mr}
\DeclareBibliographyOption[boolean]{mr}[true]{\settoggle{bbx:mr}{#1}}

\DeclareLabelalphaTemplate{
  \labelelement{
    \field[final]{shorthand}
    \field{label}
    \field[strwidth=3,strside=left,ifnames=1]{labelname}
    \field[strwidth=1,strside=left]{labelname}
  }
  \labelelement{
    \field[strwidth=2,strside=right]{year}
    \literal{nd}
  }
}
\tl_new:N \l__yjamsalpha_label_tl
\DeclareFieldFormat{labelalpha}{%
  \ifboolexpr{
    test {\iffieldundef{year}}
    and
    test {\iffieldundef{shorthand}}
  }
    {\savefield{labelalpha}{\l__yjamsalpha_label_tl}%
     \exp_args:NV \tl_range:nnn \l__yjamsalpha_label_tl {1}{-3}}
    {#1}}

\DeclareSortingTemplate{yjamsalpha}{
  \sort{\field{presort}}
  \sort[final]{\field{sortkey}}
  \sort{
    \field{shorthand}
    \field[strwidth=-2,strside=left]{labelalpha}
  }
  \sort{
    \field{sortyear}
    \field{year}
    \literal{0000}
  }
  \sort{
    \field{sortname}
    \field{author}
    \field{editor}
    \field{translator}
    \field{sorttitle}
    \field{title}
  }
  \sort{
    \field{sortyear}
    \field{year}
  }
  \sort{
    \field{sorttitle}
    \field{title}
  }
  \sort{
    \field{volume}
    \literal{0}
  }
}
\renewcommand*{\subtitlepunct}{\addcolon\space}
\DeclareFieldFormat{yjams:titlecase}{\MakeSentenceCase*{#1}}
\DeclareFieldFormat{journaltitle}{#1\isdot}
\DeclareFieldFormat{booktitle}{#1}
\DeclareFieldFormat[article,periodical]{volume}{\mkbibbold{#1}}
\DeclareFieldFormat[article,periodical]{pages}{#1}

\DeclareFieldFormat{eprint:arxiv}{%
  arXiv\addcolon\space
  \ifhyperref
    {\hyper@linkurl{%
       \nolinkurl{#1}%
       \iffieldundef{eprintclass}
         {}
         {\addspace\texttt{\mkbibbrackets{\thefield{eprintclass}}}}}%
       {https://arxiv.org/\abx@arxivpath/#1}}
    {\nolinkurl{#1}%
     \iffieldundef{eprintclass}
       {}
       {\addspace\texttt{\mkbibbrackets{\thefield{eprintclass}}}}}}
\DeclareFieldAlias{eprint:arXiv}{eprint:arxiv}

\newcommand*{\yjams@ifstandalonepreprint}{%
  \ifboolexpr{
    not test {\iffieldundef{eprint}}
    and
    (test {\iffieldequalstr{eprinttype}{arxiv}}
     or test {\iffieldequalstr{eprinttype}{arXiv}}
     or test {\iffieldequalstr{eprinttype}{hexagon}}
     or test {\iffieldequalstr{eprinttype}{Hexagon}})
    and
    (test {\ifentrytype{online}}
     or test {\ifentrytype{misc}}
     or (test {\ifentrytype{article}}
         and test {\iffieldundef{journaltitle}}
         and test {\iffieldundef{journalsubtitle}}
         and test {\iffieldundef{journaltitleaddon}}
         and test {\iffieldundef{shortjournal}}
         and test {\iffieldundef{issn}}
         and test {\iffieldundef{volume}}
         and test {\iffieldundef{number}}
         and test {\iffieldundef{eid}}))}}

\renewbibmacro*{date}{%
  \yjams@ifstandalonepreprint
    {\iftoggle{bbx:eprint}
       {\usebibmacro{eprint}%
        \newunit}
       {}}
    {}%
  \printdate}

\letbibmacro{yjams:doi+eprint+url}{doi+eprint+url}
\renewbibmacro*{doi+eprint+url}{%
  \yjams@ifstandalonepreprint
    {\begingroup
     \togglefalse{bbx:eprint}%
     \usebibmacro{yjams:doi+eprint+url}%
     \endgroup}
    {\usebibmacro{yjams:doi+eprint+url}}}

\DeclareFieldFormat{eprint:hexagon}{%
  hexagon\addcolon\space
  \ifhyperref
    {\hyper@linkurl{%
       \nolinkurl{#1}%
       \iffieldundef{eprintclass}
         {}
         {\addspace\texttt{\mkbibbrackets{\thefield{eprintclass}}}}}%
       {https://hexagonmath.org/#1}}
    {\nolinkurl{#1}%
     \iffieldundef{eprintclass}
       {}
       {\addspace\texttt{\mkbibbrackets{\thefield{eprintclass}}}}}}
\DeclareFieldAlias{eprint:Hexagon}{eprint:hexagon}

\DeclareFieldFormat
  [article,periodical,book,mvbook,inbook,bookinbook,suppbook,
   collection,mvcollection,incollection,suppcollection,
   proceedings,mvproceedings,inproceedings,
   reference,mvreference,inreference]
  {number}{\bibstring{number}\addnbspace #1}

\DeclareFieldFormat
  [article,inbook,incollection,inproceedings,patent,thesis,unpublished]
  {title}{\mkbibemph{#1}}

\AtBeginBibliography{\sloppy}

\renewbibmacro*{name:given-family}[4]{%
  \usebibmacro{name:delim}{#2#3#1}%
  \usebibmacro{name:hook}{#2#3#1}%
  \mkbibcompletenamegivenfamily{%
    \ifdefvoid{#2}
      {}
      {\mkbibnamegiven{#2}\isdot\bibnamedelimd}%
    \ifdefvoid{#3}
      {}
      {\mkbibnameprefix{#3}\isdot
       \ifprefchar
         {}
         {\ifuseprefix{\bibnamedelimc}{\bibnamedelimd}}}%
    \mkbibnamefamily{#1}\isdot
    \ifdefvoid{#4}{}{\addcomma\bibnamedelimd\mkbibnamesuffix{#4}\isdot}}}

\newbibmacro*{yjams:editor+others}{%
  \ifboolexpr{
    test \ifuseeditor
    and
    not test {\ifnameundef{editor}}
  }
    {\printnames{editor}%
     \setunit{\addspace}%
     \printtext[parens]{\usebibmacro{editor+othersstrg}}%
     \clearname{editor}}
    {}}
\renewbibmacro*{editor+others}{\usebibmacro{yjams:editor+others}}

\newbibmacro*{yjams:language}{%
  \iflistundef{language}
    {}
    {\setunit{\addspace}%
     \printtext[parens]{\printlist{language}}}}

\renewbibmacro*{in:}{}

\renewbibmacro*{title}{%
  \ifboolexpr{
    test {\iffieldundef{title}}
    and
    test {\iffieldundef{subtitle}}
  }
    {}
    {\printtext[title]{%
       \printfield[yjams:titlecase]{title}%
       \setunit{\subtitlepunct}%
       \printfield[yjams:titlecase]{subtitle}}%
     \newunit}%
  \printfield{titleaddon}}

\renewbibmacro*{maintitle}{%
  \ifboolexpr{
    test {\iffieldundef{maintitle}}
    and
    test {\iffieldundef{mainsubtitle}}
  }
    {}
    {\printtext[maintitle]{%
       \printfield[yjams:titlecase]{maintitle}%
       \setunit{\subtitlepunct}%
       \printfield[yjams:titlecase]{mainsubtitle}}%
     \newunit}%
  \printfield{maintitleaddon}}

\renewbibmacro*{series+number}{%
  \iffieldundef{shortseries}
    {\printfield[noformat]{series}}
    {\printfield[noformat]{shortseries}}%
  \setunit*{\addcomma\space}%
  \printfield{number}%
  \newunit}

\renewbibmacro*{maintitle+title}{%
  \iffieldsequal{maintitle}{title}
    {\clearfield{maintitle}%
     \clearfield{mainsubtitle}%
     \clearfield{maintitleaddon}}
    {\iffieldundef{maintitle}
       {}
       {\usebibmacro{maintitle}%
        \newunit\newblock
        \iffieldundef{volume}
          {}
          {\printfield{volume}%
           \printfield{part}%
           \setunit{\subtitlepunct}}}}%
  \usebibmacro{title}%
  \newunit}

\renewbibmacro*{maintitle+booktitle}{%
  \iffieldundef{maintitle}
    {}
    {\usebibmacro{maintitle}%
     \newunit\newblock
     \iffieldundef{volume}
       {}
       {\printfield{volume}%
        \printfield{part}%
        \setunit{\subtitlepunct}}}%
  \usebibmacro{booktitle}%
  \newunit}

\renewbibmacro*{journal+issuetitle}{%
  \usebibmacro{journal}%
  \setunit*{\addspace}%
  \printfield{volume}%
  \yjams@ifstandalonepreprint
    {\newunit\usebibmacro{date}}
    {\setunit{\addspace}%
     \iffieldundef{year}
       {}
       {\printtext[parens]{\printfield{year}}}}%
  \newunit
  \printfield{number}%
  \setunit{\bibeidpunct}%
  \printfield{eid}%
  \ifboolexpr{
    test {\ifentrytype{article}}
    and
    not test {\iffieldundef{eid}}
    and
    test {\iffieldundef{pages}}
  }
    {\setunit*{\addcomma\space}%
     \printfield{pagetotal}}
    {}%
  \newunit}

\renewbibmacro*{note+pages}{%
  \ifentrytype{article}
    {\printfield{pages}%
     \usebibmacro{yjams:language}%
     \newunit
     \printfield{note}}
    {\printfield{note}%
     \setunit{\bibpagespunct}%
     \printfield{pages}}%
  \newunit}

\newbibmacro*{yjams:publisher+location}{%
  \printlist{publisher}%
  \setunit*{\addcomma\space}%
  \printlist{location}%
  \newunit}

\renewbibmacro*{publisher+location+date}{%
  \usebibmacro{yjams:publisher+location}%
  \usebibmacro{date}%
  \newunit}

\renewbibmacro*{institution+location+date}{%
  \printlist{institution}%
  \setunit*{\addcomma\space}%
  \printlist{location}%
  \setunit*{\addcomma\space}%
  \usebibmacro{date}%
  \newunit}

\newbibmacro*{yjams:container}{%
  \usebibmacro{maintitle+booktitle}%
  \ifboolexpr{
    test {\iffieldundef{venue}}
    and
    test {\iffieldundef{eventyear}}
  }
    {}
    {\setunit{\addspace}%
     \printtext[parens]{%
       \printfield{venue}%
       \setunit*{\addcomma\space}%
       \printeventdate}}%
  \ifnameundef{editor}
    {}
    {\setunit{\addspace}%
     \printtext[parens]{%
       \printnames{editor}%
       \setunit{\printdelim{editortypedelim}}%
       \usebibmacro{editorstrg}}}%
  \newunit}

\DeclareFieldFormat{mrnumber}{%
  \ifhyperref
    {\hyper@linkurl{MR\addnbspace #1}{https://mathscinet.ams.org/mathscinet-getitem?mr=#1}}
    {MR\addnbspace #1}}
\DeclareDataInheritance{*}{*}{\noinherit{mrnumber}}

\renewbibmacro*{addendum+pubstate}{%
  \printfield{addendum}%
  \newunit\newblock
  \printfield{pubstate}%
  \ifboolexpr{
    not togl {bbx:mr}
    or test {\iffieldundef{mrnumber}}
  }
    {}
    {\yjams@ifstandalonepreprint
       {}
       {\setunit{\addperiod\space}%
        \printfield{mrnumber}%
        \ifboolexpr{
          test {\iflistundef{pageref}}
          and (not togl {bbx:related} or test {\iffieldundef{related}})
        }
          {\nopunct}
          {}}}}

\newbibmacro*{yjams:finentry}{%
  \usebibmacro{doi+eprint+url}%
  \newunit\newblock
  \usebibmacro{addendum+pubstate}%
  \setunit{\bibpagerefpunct}\newblock
  \usebibmacro{pageref}%
  \newunit\newblock
  \iftoggle{bbx:related}
    {\usebibmacro{related:init}%
     \usebibmacro{related}}
    {}%
  \usebibmacro{finentry}}

\DeclareBibliographyDriver{article}{%
  \usebibmacro{bibindex}%
  \usebibmacro{begentry}%
  \usebibmacro{author/translator+others}%
  \setunit{\printdelim{nametitledelim}}\newblock
  \usebibmacro{title}%
  \newunit
  \ifentrytype{article}
    {}
    {\printlist{language}}%
  \newunit\newblock
  \usebibmacro{byauthor}%
  \newunit\newblock
  \usebibmacro{bytranslator+others}%
  \newunit\newblock
  \printfield{version}%
  \newunit\newblock
  \usebibmacro{in:}%
  \usebibmacro{journal+issuetitle}%
  \newunit
  \usebibmacro{byeditor+others}%
  \newunit
  \usebibmacro{note+pages}%
  \newunit\newblock
  \iftoggle{bbx:isbn}
    {\printfield{issn}}
    {}%
  \newunit\newblock
  \usebibmacro{yjams:finentry}}

\DeclareBibliographyDriver{book}{%
  \usebibmacro{bibindex}%
  \usebibmacro{begentry}%
  \usebibmacro{author/editor+others/translator+others}%
  \setunit{\printdelim{nametitledelim}}\newblock
  \usebibmacro{maintitle+title}%
  \newunit
  \usebibmacro{byauthor}%
  \newunit\newblock
  \usebibmacro{byeditor+others}%
  \newunit\newblock
  \printfield{edition}%
  \newunit
  \iffieldundef{maintitle}
    {\printfield{volume}%
     \printfield{part}}
    {}%
  \newunit
  \printfield{volumes}%
  \newunit\newblock
  \usebibmacro{series+number}%
  \newunit\newblock
  \usebibmacro{chapter+pages}%
  \newunit\newblock
  \usebibmacro{publisher+location+date}%
  \usebibmacro{yjams:language}%
  \newunit
  \printfield{note}%
  \newunit\newblock
  \usebibmacro{yjams:finentry}}

\DeclareBibliographyDriver{collection}{%
  \usebibmacro{bibindex}%
  \usebibmacro{begentry}%
  \usebibmacro{editor+others}%
  \setunit{\printdelim{nametitledelim}}\newblock
  \usebibmacro{maintitle+title}%
  \newunit
  \usebibmacro{byauthor}%
  \newunit\newblock
  \usebibmacro{byeditor+others}%
  \newunit\newblock
  \printfield{edition}%
  \newunit
  \iffieldundef{maintitle}
    {\printfield{volume}%
     \printfield{part}}
    {}%
  \newunit
  \printfield{volumes}%
  \newunit\newblock
  \usebibmacro{series+number}%
  \newunit\newblock
  \usebibmacro{chapter+pages}%
  \newunit\newblock
  \usebibmacro{publisher+location+date}%
  \usebibmacro{yjams:language}%
  \newunit
  \printfield{note}%
  \newunit
  \printfield{pagetotal}%
  \newunit\newblock
  \iftoggle{bbx:isbn}
    {\printfield{isbn}}
    {}%
  \newunit\newblock
  \usebibmacro{yjams:finentry}}

\DeclareBibliographyDriver{incollection}{%
  \usebibmacro{bibindex}%
  \usebibmacro{begentry}%
  \usebibmacro{author/translator+others}%
  \setunit{\printdelim{nametitledelim}}\newblock
  \usebibmacro{title}%
  \newunit\newblock
  \usebibmacro{yjams:container}%
  \newunit
  \iffieldundef{maintitle}
    {\printfield{volume}%
     \printfield{part}}
    {}%
  \newunit\newblock
  \usebibmacro{series+number}%
  \newunit\newblock
  \usebibmacro{yjams:publisher+location}%
  \printfield{edition}%
  \newunit
  \usebibmacro{date}%
  \newunit
  \printfield{note}%
  \newunit\newblock
  \usebibmacro{chapter+pages}%
  \usebibmacro{yjams:language}%
  \newunit\newblock
  \usebibmacro{yjams:finentry}}

\DeclareBibliographyDriver{inproceedings}{%
  \usebibmacro{bibindex}%
  \usebibmacro{begentry}%
  \usebibmacro{author/translator+others}%
  \setunit{\printdelim{nametitledelim}}\newblock
  \usebibmacro{title}%
  \newunit\newblock
  \usebibmacro{yjams:container}%
  \newunit
  \iffieldundef{maintitle}
    {\printfield{volume}%
     \printfield{part}}
    {}%
  \newunit\newblock
  \usebibmacro{series+number}%
  \newunit\newblock
  \printlist{organization}%
  \newunit
  \usebibmacro{publisher+location+date}%
  \newunit\newblock
  \printfield{note}%
  \newunit\newblock
  \usebibmacro{chapter+pages}%
  \usebibmacro{yjams:language}%
  \newunit\newblock
  \usebibmacro{yjams:finentry}}

\DeclareBibliographyDriver{booklet}{%
  \usebibmacro{bibindex}%
  \usebibmacro{begentry}%
  \usebibmacro{author/editor+others/translator+others}%
  \setunit{\printdelim{nametitledelim}}\newblock
  \usebibmacro{title}%
  \newunit
  \printlist{language}%
  \newunit\newblock
  \usebibmacro{byauthor}%
  \newunit\newblock
  \usebibmacro{byeditor+others}%
  \newunit\newblock
  \printfield{howpublished}%
  \newunit\newblock
  \printfield{type}%
  \newunit\newblock
  \usebibmacro{location+date}%
  \newunit
  \printfield{note}%
  \newunit\newblock
  \usebibmacro{chapter+pages}%
  \newunit
  \printfield{pagetotal}%
  \newunit\newblock
  \iftoggle{bbx:isbn}
    {\printfield{isbn}}
    {}%
  \newunit\newblock
  \usebibmacro{yjams:finentry}}

\bool_new:N \l__yjams_organization_heading_bool

\DeclareBibliographyDriver{manual}{%
  \usebibmacro{bibindex}%
  \usebibmacro{begentry}%
  \bool_set_false:N \l__yjams_organization_heading_bool
  \ifboolexpr{
    test {\ifnameundef{author}}
    and
    test {\ifnameundef{editor}}
    and
    not test {\iflistundef{organization}}
  }
    {\bool_set_true:N \l__yjams_organization_heading_bool
     \printlist{organization}%
     \setunit*{\addcomma\space}%
     \printlist{location}}
    {\usebibmacro{author/editor}}%
  \setunit{\printdelim{nametitledelim}}\newblock
  \usebibmacro{title}%
  \newunit
  \printlist{language}%
  \newunit\newblock
  \usebibmacro{byauthor}%
  \newunit\newblock
  \usebibmacro{byeditor}%
  \newunit\newblock
  \bool_if:NF \l__yjams_organization_heading_bool
    {\printlist{organization}%
     \newunit
     \printlist{location}%
     \newunit}%
  \printfield{edition}%
  \newunit\newblock
  \usebibmacro{series+number}%
  \newunit\newblock
  \printfield{type}%
  \newunit
  \printfield{version}%
  \newunit\newblock
  \printlist{publisher}%
  \newunit
  \usebibmacro{date}%
  \newunit
  \printfield{note}%
  \newunit\newblock
  \usebibmacro{chapter+pages}%
  \newunit
  \printfield{pagetotal}%
  \newunit\newblock
  \iftoggle{bbx:isbn}
    {\printfield{isbn}}
    {}%
  \newunit\newblock
  \usebibmacro{yjams:finentry}}

\DeclareBibliographyDriver{misc}{%
  \usebibmacro{bibindex}%
  \usebibmacro{begentry}%
  \usebibmacro{author/editor+others/translator+others}%
  \setunit{\printdelim{nametitledelim}}\newblock
  \usebibmacro{title}%
  \newunit
  \printlist{language}%
  \newunit\newblock
  \usebibmacro{byauthor}%
  \newunit\newblock
  \usebibmacro{byeditor+others}%
  \newunit\newblock
  \printfield{howpublished}%
  \newunit\newblock
  \printfield{type}%
  \newunit
  \printfield{version}%
  \newunit\newblock
  \usebibmacro{organization+location+date}%
  \newunit
  \printfield{note}%
  \newunit\newblock
  \usebibmacro{yjams:finentry}}

\DeclareBibliographyDriver{proceedings}{%
  \usebibmacro{bibindex}%
  \usebibmacro{begentry}%
  \bool_set_false:N \l__yjams_organization_heading_bool
  \ifnameundef{editor}
    {\bool_set_true:N \l__yjams_organization_heading_bool
     \printlist{organization}}
    {\usebibmacro{yjams:editor+others}}%
  \setunit{\printdelim{nametitledelim}}\newblock
  \usebibmacro{maintitle+title}%
  \newunit
  \printlist{language}%
  \newunit\newblock
  \usebibmacro{event+venue+date}%
  \newunit\newblock
  \usebibmacro{byeditor+others}%
  \newunit\newblock
  \iffieldundef{maintitle}
    {\printfield{volume}%
     \printfield{part}}
    {}%
  \newunit
  \printfield{volumes}%
  \newunit\newblock
  \usebibmacro{series+number}%
  \newunit\newblock
  \printlist{location}%
  \newunit
  \bool_if:NF \l__yjams_organization_heading_bool
    {\printlist{organization}%
     \newunit}%
  \printlist{publisher}%
  \newunit
  \usebibmacro{date}%
  \newunit
  \printfield{note}%
  \newunit\newblock
  \usebibmacro{chapter+pages}%
  \newunit
  \printfield{pagetotal}%
  \newunit\newblock
  \iftoggle{bbx:isbn}
    {\printfield{isbn}}
    {}%
  \newunit\newblock
  \usebibmacro{yjams:finentry}}

\DeclareBibliographyDriver{report}{%
  \usebibmacro{bibindex}%
  \usebibmacro{begentry}%
  \usebibmacro{author}%
  \setunit{\printdelim{nametitledelim}}\newblock
  \usebibmacro{title}%
  \newunit
  \printlist{language}%
  \newunit\newblock
  \usebibmacro{byauthor}%
  \newunit\newblock
  \printfield{type}%
  \setunit*{\addspace}%
  \printfield{number}%
  \newunit\newblock
  \printfield{version}%
  \newunit\newblock
  \usebibmacro{institution+location+date}%
  \newunit
  \printfield{note}%
  \newunit\newblock
  \usebibmacro{chapter+pages}%
  \newunit
  \printfield{pagetotal}%
  \newunit\newblock
  \iftoggle{bbx:isbn}
    {\printfield{isrn}}
    {}%
  \newunit\newblock
  \usebibmacro{yjams:finentry}}

\DeclareBibliographyDriver{thesis}{%
  \usebibmacro{bibindex}%
  \usebibmacro{begentry}%
  \usebibmacro{author}%
  \setunit{\printdelim{nametitledelim}}\newblock
  \usebibmacro{title}%
  \newunit
  \printlist{language}%
  \newunit\newblock
  \usebibmacro{byauthor}%
  \newunit\newblock
  \printfield{type}%
  \newunit
  \usebibmacro{institution+location+date}%
  \newunit
  \printfield{note}%
  \newunit\newblock
  \usebibmacro{chapter+pages}%
  \newunit
  \printfield{pagetotal}%
  \newunit\newblock
  \iftoggle{bbx:isbn}
    {\printfield{isbn}}
    {}%
  \newunit\newblock
  \usebibmacro{yjams:finentry}}

\DeclareBibliographyAlias{conference}{inproceedings}

\renewcommand*{\bibpagerefpunct}{\addperiod\space}
\renewbibmacro*{pageref}{%
  \iflistundef{pageref}
    {}
    {\printtext{%
       {\footnotesize
        \printlist[pageref][-\value{listtotal}]{pageref}}}%
     \nopunct}}

\renewcommand{\mkbibbrackets}[1]{\textup{[#1]}}
\renewcommand*{\yjamsalpha@bracketbreak}{]\addcomma\space[}

\PassOptionsToPackage{dvipsnames}{xcolor}

\usepackage{pgfplots}
\pgfplotsset{compat=1.17}
\usepackage{quiver}
\ExplSyntaxOff
\usetikzlibrary{babel,calc,positioning,arrows.meta,intersections}
\ExplSyntaxOn

\usepackage{amsmath}
\usepackage{mathtools}
\ior_new:N \l__yj_math_eqnlines_ior
\file_if_exist:nT {eqnlines.sty}
{
  \ior_open:Nn \l__yj_math_eqnlines_ior {eqnlines.sty}
  \ior_str_map_inline:Nn \l__yj_math_eqnlines_ior
  {
    \regex_extract_once:nnNT
    { \A \s* \\ProvidesPackage \s* \{eqnlines\} \s* \x{5B} (\d{4}) [-/] (\d{2}) [-/] (\d{2}) }
    {#1} \l_tmpa_seq
    {
      \int_compare:nNnT
      { \seq_item:Nn \l_tmpa_seq {2} \seq_item:Nn \l_tmpa_seq {3} \seq_item:Nn \l_tmpa_seq {4} }
      > {20260127}
      { \PassOptionsToPackage{matrix=false}{eqnlines} }
      \ior_map_break:
    }
  }
  \ior_close:N \l__yj_math_eqnlines_ior
}
\usepackage[
  defaults=classic,
  env=none,
  ang=false,
  eqref=false
]{eqnlines}
\allowdisplaybreaks
\usepackage{amssymb}
\usepackage{stmaryrd}
\SetSymbolFont{stmry}{bold}{U}{stmry}{m}{n}
\usepackage{dsfont}

\RenewDocumentCommand{\pmod}{m}
  { \allowbreak \mkern4mu ({\operator@font mod}\mkern6mu #1) }

\clist_map_inline:nn
{
  supp, id, Id, rank, End, Aut, im, sgn, Hom, Ob, Pow, nullity, Gal, Irr,
  Coh, Per,
  Alt, Tr, GL, Sym, Spec, coker, SO, Gr, SU, Rad, Map, Res, Ind, Cl, FS,
  Bij, SL, Frac, Li, Ai, Log, ind, sech, csch, disc, Sp, arsinh, artanh,
  lcm, Ann, Ker, Sub, dist, Int,
  colim, vol, Coker, tr,
  dom, ran, cl, sign, Ad, DT
}
{ \exp_args:Nc \DeclareMathOperator {#1} {#1} }

\cs_new_nopar:Npn \__yj_math_middle: { \middle }
\cs_new_protected:Npn \__yj_middle_bar:nn #1#2
{
  \cs_if_eq:NNTF \delimsize \__yj_math_middle:
    { \mathpalette \__yj_auto_middle_bar:nn { {#1}{#2} } }
    { \mathrel { \delimsize\vert } }
}
\cs_new_protected:Npn \__yj_auto_middle_bar:nn #1#2
  { \__yj_auto_middle_bar_aux:nnn {#1} #2 }
\cs_new_protected:Npn \__yj_auto_middle_bar_aux:nnn #1#2#3
{
  \hbox_set:Nn \l_tmpa_box { $\m@th#1#2#3$ }
  \hbox_set:Nn \l_tmpb_box { $\m@th#1\vcenter{\hbox{}}$ }
  \dim_set:Nn \l_tmpa_dim
    { \box_ht:N \l_tmpa_box - \box_ht:N \l_tmpb_box }
  \dim_set:Nn \l_tmpb_dim
    { \box_dp:N \l_tmpa_box + \box_ht:N \l_tmpb_box }
  \dim_compare:nNnT { \l_tmpa_dim } < { \l_tmpb_dim }
    { \dim_set_eq:NN \l_tmpa_dim \l_tmpb_dim }
  \dim_set:Nn \l_tmpb_dim
    { \l_tmpa_dim * \delimiterfactor / 500 }
  \dim_set:Nn \l_tmpa_dim
    { 2 \l_tmpa_dim - \delimitershortfall }
  \dim_compare:nNnT { \l_tmpb_dim } < { \l_tmpa_dim }
    { \dim_set_eq:NN \l_tmpb_dim \l_tmpa_dim }
  \hbox_set:Nn \l_tmpa_box { $\m@th#1\vert$ }
  \dim_set:Nn \l_tmpa_dim
    { \box_ht:N \l_tmpa_box + \box_dp:N \l_tmpa_box }
  \dim_compare:nNnTF { \l_tmpb_dim } > { \l_tmpa_dim }
    {
      \mathrel
        {
          \smash
            {
              \vcenter
                {
                  \hbox
                    {
                      \vrule
                        width \fontdimen 8 \textfont 3
                        height \l_tmpb_dim
                    }
                }
            }
        }
    }
    { \mathrel { \vert } }
}
\DeclarePairedDelimiterX\setc[2]{\{}{\}}{
  \,#1 \__yj_middle_bar:nn {#1}{#2} #2\,
}
\DeclarePairedDelimiterX\vargs[2]{(}{)}{
  #1 \__yj_middle_bar:nn {#1}{#2} #2
}

\DeclarePairedDelimiterX{\angvargs}[2]{\langle}{\rangle}{
  #1 \__yj_middle_bar:nn {#1}{#2} #2
}

\NewDocumentCommand{\cdbr}{m}{\mathopen{[\![}#1\mathclose{]\!]}}

\NewDocumentCommand{\dd}{}{\mathop{}\!d}

\usepackage{centernot}
\NewDocumentCommand{\ndiv}{O{}}{\mathrel{\centernot{#1\vert}}}

\usepackage{mleftright}

\cs_new_protected:Nn \__yj_math_cycle:nn
{
  \seq_set_split:Nnn \l_tmpa_seq { , } {#2}
  (
    \int_zero:N \l_tmpa_int
    \seq_map_inline:Nn \l_tmpa_seq
    {
      \int_incr:N \l_tmpa_int
      \int_compare:nNnF { \l_tmpa_int } = { 1 } {#1}
      ##1
    }
  )
}

\NewDocumentCommand{\cycle}{O{\;} m}
{ \__yj_math_cycle:nn {#1} {#2} }

\usepackage{newtxtext}
\defaultfontfeatures{}

\usepackage[varvw]{newtxmath}
\usepackage{anyfontsize}

\DeclareSymbolFont{largesymbolsCM}{OMX}{cmex}{m}{n}

\let\sum\relax
\DeclareMathSymbol{\sum}{\mathop}{largesymbolsCM}{"50}

\let\prod\relax
\DeclareMathSymbol{\prod}{\mathop}{largesymbolsCM}{"51}

\let\coprod\relax
\DeclareMathSymbol{\coprod}{\mathop}{largesymbolsCM}{"60}

\let\rtimes\relax
\DeclareMathSymbol{\rtimes}{\mathbin}{AMSb}{"6F}

\usepackage[cal=cm, bb=ams]{mathalfa}
\DeclareMathAlphabet{\eulerScr}{U}{eus}{m}{n}

\usepackage{array}
\usepackage{booktabs}
\usepackage{longtable}
\usepackage{tabularx}
\usepackage{float}

\IfPackageLoadedF{hyperref}
  { \PassOptionsToPackage{pdfusetitle}{hyperref} }
\usepackage{xr-hyper}
\usepackage{hyperref}
\tl_const:Nn \c__yjrefs_shade_tl { 85 }
\hypersetup{
  linkcolor  = YellowOrange!\c__yjrefs_shade_tl!black,
  citecolor  = Aquamarine!\c__yjrefs_shade_tl!black,
  urlcolor   = violet!\c__yjrefs_shade_tl!black,
  colorlinks = true,
}

\tl_new:N \g__yjrefs_pdf_title_source_tl
\tl_new:N \g__yjrefs_pdf_author_source_tl
\tl_new:N \l__yjrefs_pdf_title_tl
\tl_new:N \l__yjrefs_pdf_author_tl
\bool_new:N \g__yjrefs_custom_pdf_metadata_bool

\cs_new_protected:Npn \yjrefs_set_pdf_metadata_sources:nn #1#2
  {
    \tl_gset:Nn \g__yjrefs_pdf_title_source_tl { #1 }
    \tl_gset:Nn \g__yjrefs_pdf_author_source_tl { #2 }
    \bool_gset_true:N \g__yjrefs_custom_pdf_metadata_bool
  }

\cs_new_protected:Npn \__yjrefs_apply_pdf_metadata:
  {
    \bool_if:NT \g__yjrefs_custom_pdf_metadata_bool
      {
        \exp_args:NNV \tl_set:No
          \l__yjrefs_pdf_title_tl \g__yjrefs_pdf_title_source_tl
        \exp_args:NNV \tl_set:No
          \l__yjrefs_pdf_author_tl \g__yjrefs_pdf_author_source_tl
        \tl_remove_all:Nn \l__yjrefs_pdf_title_tl { $ }
        \tl_remove_all:Nn \l__yjrefs_pdf_author_tl { $ }
        \tl_if_empty:NT \@pdftitle
          {
            \hypersetup
              { pdftitle = { \tl_use:N \l__yjrefs_pdf_title_tl } }
          }
        \tl_if_empty:NT \@pdfauthor
          {
            \hypersetup
              { pdfauthor = { \tl_use:N \l__yjrefs_pdf_author_tl } }
          }
      }
  }

\AddToHook{begindocument/before}{\__yjrefs_apply_pdf_metadata:}

\usepackage{zref-clever}
\zcsetup{cap, nameinlink=tsingle, noabbrev}
\usepackage{bookmark}
\usepackage{xurl}

\DeclareUrlCommand\grantnumber{\urlstyle{same}}

\bool_new:N \g__yjthm_noparent_bool

\keys_define:nn { yj-theorems }
  {noparent .bool_gset:N = \g__yjthm_noparent_bool,
noparent .default:n   = true,
}

\usepackage{zref-clever}
\usepackage{keytheorems}

    \theoremstyle{plain}
    \bool_if:NTF \g__yjthm_noparent_bool
      { \newkeytheorem{theorem} }
      { \newkeytheorem{theorem}[parent=section] }
    \newkeytheorem{corollary}[sibling=theorem]
    \newkeytheorem{conjecture}[
      sibling=theorem,
      refname={conjecture,conjectures},
      Refname={Conjecture,Conjectures}
    ]
    \newkeytheorem{hypothesis}[
      sibling=theorem,
      refname={hypothesis,hypotheses},
      Refname={Hypothesis,Hypotheses}
    ]
    \newkeytheorem{lemma}[sibling=theorem]
    \newkeytheorem{property}[
      sibling=theorem,
      refname={property,properties},
      Refname={Property,Properties}
    ]
    \newkeytheorem{proposition}[sibling=theorem]
    \newkeytheorem{proposition*}[name=Proposition, numbered=false]
    \newkeytheorem{claim}[name=Claim, numbered=false]
    \newkeytheorem{fact}[
      sibling=theorem,
      refname={fact,facts},
      Refname={Fact,Facts}
    ]

    \theoremstyle{definition}
    \newkeytheorem{exercise}[
      sibling=theorem,
      refname={exercise,exercises},
      Refname={Exercise,Exercises}
    ]
    \newkeytheorem{exercise*}[name=Exercise, numbered=false]
    \newkeytheorem{example}[sibling=theorem]
    \newkeytheorem{example*}[name=Example, numbered=false]
    \newkeytheorem{definition}[sibling=theorem]
    \newkeytheorem{problem}[
      sibling=theorem,
      refname={problem,problems},
      Refname={Problem,Problems}
    ]

    \theoremstyle{remark}
    \newkeytheorem{remark}[sibling=theorem]
    \newkeytheorem{remark*}[name=Remark, numbered=false]
    \newkeytheorem{theorem*}[name=Theorem, numbered=false]
    \newkeytheorem{fact*}[name=Fact, numbered=false]
    \newkeytheorem{definition*}[name=Definition, numbered=false]
    \newkeytheorem{lemma*}[name=Lemma, numbered=false]

\keys_define:nn { keytheorems/thmuse }
  {
    number .code:n =
      { \setcounter{theorem}{ \int_eval:n { #1 - 1 } } },
  }

\cs_set_eq:NN \c@equation \c@theorem
\cs_set_eq:NN \c@figure \c@theorem

    \NewDocumentEnvironment{solution}{O{Solution}}
      { \begin{proof}[#1] }
      { \end{proof} }

\usepackage{comment}

\usepackage{enumitem}
\setlist[enumerate,1]{
  font=\normalfont,
  label=\textup{(\roman*)},
  listparindent=\parindent
}

\usepackage[protrusion=true]{microtype}

\AddToHook{begindocument/end}{%
  \lefthyphenmin=2\relax
  \righthyphenmin=2\relax
}

\usepackage[margin=1in]{geometry}

\cs_set:Npn \footnoterule
{
  \kern \dimexpr \footnotesep - 11.4pt \relax
  \hrule \@width 5pc \@height .4pt
  \kern \dimexpr 11pt - \footnotesep \relax
}

\AtBeginBibliography{
  \ifx\addresses\@empty\else
    \@endparpenalty\@M
  \fi
}

\ProvideDocumentCommand{\orcid}{m}{}

\yjrefs_set_pdf_metadata_sources:nn { \@title } { \authors }
\ExplSyntaxOff
\makeatother
\title[BV-algebras on stable graphs]{BV-algebras on stable graphs and the gluing identities of cohomological field theories}

\author[Wu-yen Chuang]{Wu-yen Chuang\orcid{0000-0003-3230-3252}}
\address{Department of Mathematics and TIMS, National Taiwan University, Taipei, Taiwan}
\email{wychuang@gmail.com}

\author[Yi-Jing Tseng]{Yi-Jing Tseng\orcid{0009-0008-8349-6772}}
\address{Department of Mathematics, National Taiwan University, Taipei, Taiwan}
\email{yjtseng.math@gmail.com}

\keywords{
  stable graphs,
  dualizing cocycles,
  graph complexes,
  Batalin--Vilkovisky algebras,
  quantum master equation
}
\subjclass[2020]{Primary 18G85; Secondary 18M85}

\begin{document}

\begin{abstract}
  Differential forms representing the cycle classes of a Chow-valued cohomological field theory need not satisfy the gluing identities exactly. For an ungraded state space over $\mathbb C$, we construct a differential graded Batalin--Vilkovisky algebra on stable graphs and correct these discrepancies on products of moduli spaces of stable curves. For representatives closed under $\dd$ and $\dd^c$, we solve the quantum master equation by induction on edges using the $\dd\dd^c$-lemma. The $\dd^c$-exact corrections are unique up to gauge transformations fixing the representatives.

  This extends to Gromov--Witten theory for smooth projective complex targets. For constant maps to the projective line, a choice of metric forces a nonzero one-edge correction.

  Interior markings yield Bousseau's refined tropical summands at arbitrary cycle rank. Logarithmic comparison and a genus-two Hodge relation recover elliptic plane counts recursively from refined rational counts and their fourth derivatives with respect to $\log q$, both evaluated at $q=1$.
\end{abstract}

\maketitle

\section{Introduction}

The gluing axioms of Kontsevich and Manin for a cohomological field theory $\Omega$ identify pullback along a boundary gluing map with contraction against the inverse pairing at the two new markings \cite[Definition~6.1]{kontsevich-1994-1d6669be}. For differential forms representing the classes of $\Omega$, the two sides may differ by a nonzero exact form. A primitive corrects the discrepancy at one node. At two nodes we must compare the corrections obtained by normalizing in either order.

Guillén Santos, Navarro, Pascual and Roig proved the formality of the modular operad of rational chains on the moduli spaces of stable curves. On a finite-type complex with an inner product, an algebra over the homology operad lifts to a homotopy algebra over the chains \cite[Corollaries~8.9.1 and~8.9.3]{guillensantos-2005-894f3d9e}. We ask for an explicit lift on stable graphs with prescribed representatives of the cohomology classes.

To each connected stable graph we assign forms on the product of its vertex moduli spaces, multilinear in the inputs and twisted by the determinant line of the edges. The prescribed forms give the coordinates on corollas, the connected graphs without edges. We seek a family $S$ satisfying the quantum master equation
\[
  DS+\hbar\Delta S+\frac12\{S,S\}=0.
\]
Here $\hbar$ is central of degree $0$, and $D$ combines the internal differential with expansion by gluing pullback. Expansion, sewing two legs of one graph by $\Delta$, and joining two graphs by the bracket each add one edge. Thus the equation determines the differential of the correction at $p$ edges from forms on graphs with fewer edges.

For a Chow-valued theory on a finite-dimensional ungraded complex vector space with a nondegenerate symmetric pairing, we start with symmetric $\dd$- and $\dd^c$-closed representatives of the cycle classes. By \zcref{chow-cohft-de-rham-qme} the corrections can be chosen $\dd^c$-exact. In codimension $q$ the correction on a graph with $p>0$ edges has form degree $2q-p$ and vanishes for $p\geq2q$. The choices form one quantum gauge orbit relative to the prescribed representatives. Allowing gauge transformations on the corollas as well makes the orbit independent of the representatives.

The key point is that the gluing identities hold in the quotient $\ker \dd^c/\operatorname{im}\dd^c$. The obstruction at each step is therefore a cocycle in $\operatorname{im}\dd^c$, which is acyclic by the $\dd\dd^c$ lemma. We formulate the extension and uniqueness arguments for a surjective morphism of coefficient systems with acyclic kernel in \zcref{acyclic-kernel-lift,acyclic-kernel-gauge,acyclic-kernel-corolla-gauge}.

For stable maps of class zero we can retain the image point in the target. The virtual class gives a solution in Chow cohomology, and the Chern forms of the obstruction bundle give the initial representatives for its de Rham lift. For $\mathbb P^1$ the morphism induced by the Poincaré pairing detects a nonzero loop contribution, and a change of metric forces a nonzero one-edge correction. For arbitrary curve classes we use the Gromov--Witten cohomological field theory \cite[Section~1.1]{holmes-2023-6c6e95a5}. Stabilization may contract a component of positive degree. Several nodes of the source curve can then give the same node of the stable curve, and the gluing identity sums over the corresponding degree splittings. The graded Novikov construction of \zcref{super-gw-de-rham-qme} allows odd cohomology. The forms in this construction live on products of moduli spaces of stable curves.

The distinction between pullback and sewing is already visible in logarithmic cohomological field theories \cite[Definition~6.1 and Proposition~6.4]{holmes-2023-6c6e95a5}. Gluing induces pullback on the moduli spaces, while sewing inserts the inverse pairing. The two operations cancel on each one-edge graph by \zcref{log-cohft-qme}. For logarithmic double ramification we use integer colors and one-dimensional state spaces on forests.

For Bousseau's local logarithmic invariants we keep one coordinate for each realizable trivalent refinement. At a four-valent vertex with pairwise nonparallel directions the three resolution tensors cannot all agree by \zcref{bousseau-channel-obstruction}. Sewing without point markings gives zero on a graph with two or more independent cycles. Retaining the marked bivalent vertices supplies the required codimension and recovers Bousseau's summands on rigid tropical curves by \zcref{bousseau-marked-enumeration}.

The master equation holds for arbitrary trivalent vertex series, so it cannot by itself determine the refined counts. The four-valent relation illustrates this distinction. Changing the series at multiplicity $3$ can preserve the master equation and violate the wall-crossing identity. To compare counts of different genera we use a logarithmic comparison theorem and evaluate a genus-two Hodge integral on the boundary, including both degree-zero contributions. The elliptic count enters through a separating node. One genus-one component maps to a point, leaving the other to carry the full degree. The remaining elliptic terms come from splittings into two positive degrees and therefore involve only smaller degrees.

Let $P_d(q)$ count irreducible rational tropical plane curves of degree $d>0$ through $3d-1$ general points with Block--Göttsche multiplicities and unordered equal-direction ends \cite[Definitions~3.5 and~3.7(2)]{block-2016-c0ce3693}. Write $R_d=P_d(1)$, let $E_d$ count elliptic plane curves of degree $d$ through $3d$ general points, and put $\theta=q\partial_q$. The recursion \eqref{plane-elliptic-reconstruction} reads
\[
  E_d=\frac{10}{3}(\theta^4P_d)(1)
  -\frac{(d-1)(d-2)(6d^2-15d+8)}{72}P_d(1)
  -\frac13\sum_{\substack{a+b=d\\a,b>0}}
  \binom{3d-1}{3a-1}a^3bR_aE_b.
\]
The classical recursion of Eguchi, Hori and Xiong \cite[eq.~(28)]{eguchi-1997-cbc9179a}, proved by Pandharipande \cite[eq.~(8) and Theorem~2]{pandharipande-1999-bce86e0a}, expresses $E_d$ in terms of rational counts and lower-degree elliptic counts. Formula \eqref{plane-elliptic-reconstruction} relates $E_d$ to $(\theta^4P_d)(1)$, with different weights for the splittings.

We construct the graph algebra in \zcref{graph-coefficients} and study the edge filtration in \zcref{master-equation}. After proving the de Rham lifting theorems in \zcref{de-rham-lifts}, we turn in \zcref{tropical-curves,plane-refinement-application} to Bousseau's tropical multiplicities and the reconstruction of elliptic plane curves.

\section{The BV-algebra of stable graphs}\label{graph-coefficients}

We construct the graph algebra of \zcref{dgbv-theorem} by separating pullback along contractions from sewing. The two orders of inserting distinct edges agree on coefficients and have opposite signs on the determinant line.

The signs of the graph operations come from the dualizing cocycle of Getzler and Kapranov \cite[Sections~4.8 and~5.1]{getzler-1998-03bbd8bd}. Barannikov relates algebras over the Feynman transform of a twisted modular operad to solutions of the quantum master equation \cite[Theorem~1]{barannikov-2007-f30a4999}. For nonconnected modular operads twisted by this cocycle, Kaufmann, Ward, and Zúñiga identify the bracket induced by self-gluing with the odd bracket joining two graphs \cite[Theorem~7.4]{kaufmann-2015-b20d6fb6}. Dotsenko, Shadrin, Vaintrob, and Vallette describe quantum homotopy cohomological field theories by a master equation on decorated stable graphs. Their functor multiplies the vertex labels by the Hodge polynomial and weights each graph by $\hbar^{b_1(G)}$ \cite[Propositions~2.17 and~2.40, Lemma~2.42 and Theorem~2.43]{dotsenko-2024-86ee8771}.

\subsection{Stable graphs and the dualizing cocycle}

Fix a field $k$ of characteristic $0$, a set $\mathsf{Col}$, and an involution $c\mapsto c^\dagger$ of $\mathsf{Col}$.

\begin{definition}
  A \emph{stable colored graph} is a tuple $G=(V(G),F(G),\iota,\partial,g,\kappa)$ with the following data and conditions.
  \begin{enumerate}
    \item The sets $V(G)$ and $F(G)$ of vertices and flags are finite, and $\iota$ is an involution of $F(G)$.
    \item The two-element orbits of $\iota$ form the internal-edge set $E(G)$, and the fixed points form the leg set $L(G)$.
    \item The incidence map is $\partial\colon F(G)\to V(G)$, and the vertex-genus function is $g\colon V(G)\to\mathbb Z_{\geq0}$.
    \item The coloring $\kappa\colon F(G)\to\mathsf{Col}$ satisfies $\kappa(\iota h)=\kappa(h)^\dagger$ for every flag on an internal edge.
    \item Every vertex satisfies $2g(v)-2+\#\partial^{-1}(v)>0$.
  \end{enumerate}
\end{definition}

Colors are assigned to every flag. Consequently, cutting an edge retains the complementary colors on the two resulting legs. Let $\pi_0(G)$ be the set of connected components and $b_1(G)$ the cycle rank. Put $b_0(G)=\#\pi_0(G)$. The total genus of a connected graph is $g(G)=b_1(G)+\sum_{v\in V(G)}g(v)$.

For $S\subseteq E(G)$, the contraction $c_S\colon G\to G/S$ replaces each connected component $C$ of the subgraph spanned by $S$ with one vertex of genus $b_1(C)+\sum_{v\in V(C)}g(v)$. For a single edge $e$ we write $G/e=G/\{e\}$ and $c_e=c_{\{e\}}$. The remaining flags, incidences, and colors descend tautologically. This simultaneous definition is independent of an ordering of $S$.

If $S,T\subseteq E(G)$ are disjoint, write $\overline{T}$ for the residual edge set in $G/S$ and $\overline{S}$ for the residual edge set in $G/T$. Under the canonical identification of the output graphs, the contraction morphisms satisfy
\[
  c_{\overline{T}}\circ c_S
  =
  c_{\overline{S}}\circ c_T
  =
  c_{S\cup T}.
\]

Contraction preserves total genus. Pairing two legs on one connected graph increases its total genus by $1$, while pairing one leg from each of two connected graphs produces a connected graph whose genus is the sum of the two input genera.

Contracting an edge with distinct endpoints decreases both $\#E$ and $\#V$ by $1$, so it preserves $b_1$ and adds the two vertex genera. Contracting a loop decreases $b_1$ by $1$ and increases the genus of its incident vertex by $1$. Pairing two legs does not change any vertex valence. It either adds one cycle to a connected graph or joins two connected components without creating a cycle.

Let $\mathsf G$ be the symmetric monoidal category whose objects are finite disjoint unions of stable colored graphs and whose morphisms are simultaneous contractions followed by isomorphisms, with composition given by the contraction rule above and relabelling. Its monoidal product is disjoint union. For $e\in E(G)$, the graph $\operatorname{cut}_eG$ is obtained by turning the two flags of $e$ into legs. Even when cutting disconnects $G$, the resulting disjoint union is a single object of $\mathsf G$. The connected component containing $e$ remains connected or splits into two according as $e$ is nonseparating or separating, and every other component is unchanged.

Conversely, let $p=\{i,j\}$ be an unordered pair of legs with $\kappa(j)=\kappa(i)^\dagger$. To form $\xi_pG$, replace the two fixed points $i,j$ of the flag involution by the transposition $(i,j)$, leaving all other data unchanged. Cutting the new edge recovers $G$. Sewing acts on objects and is not a morphism of $\mathsf G$. Its action on coefficients must therefore be given separately. A connected graph without internal edges is called a corolla.

Place the determinant line $\mathfrak K(G)=\bigwedge^{\#E(G)}k^{E(G)}$ in cohomological degree $\#E(G)$, with empty wedge $1\in k$. For a contraction $c_S$, the decomposition $E(G)=S\sqcup E(G/S)$ gives a graded isomorphism $\mathfrak K(G)\cong\bigwedge^{\#S}k^S\otimes\mathfrak K(G/S)$, with the first factor in degree $\#S$. For $e\in E(G)$, both $G/e$ and $\operatorname{cut}_eG$ have edge set $E(G)\setminus\{e\}$. Identifying their determinant lines and writing $e$ for the basis vector indexed by the edge, define
\[
  \varepsilon_e\colon\mathfrak K(G/e)\longrightarrow\mathfrak K(G),
  \qquad
  \varepsilon_e(\omega)=e\wedge\omega.
\]
This is a degree-$1$ map. For distinct edges $e$ and $f$, the two induced maps from $\mathfrak K(G/\{e,f\})$ to $\mathfrak K(G)$ satisfy
\[
  \varepsilon_e\varepsilon_f=-\varepsilon_f\varepsilon_e.
\]
If $\phi\colon G\to G'$ is an isomorphism, let $\phi^*\colon\mathfrak K(G')\to\mathfrak K(G)$ be the determinant pullback and let $\phi/e\colon G/e\to G'/\phi(e)$ be the induced isomorphism. Naturality of edge insertion is the identity $\phi^*\varepsilon_{\phi(e)}=\varepsilon_e(\phi/e)^*$. The determinant functor is symmetric monoidal, so disjoint union also gives a canonical graded isomorphism $\mathfrak K(G_1)\otimes\mathfrak K(G_2)\cong\mathfrak K(G_1\sqcup G_2)$.

The assignment $G\mapsto\mathfrak K(G)$ is the cohomological version of the dualizing cocycle of \cite[Section~4.8]{getzler-1998-03bbd8bd}. We tensor it with the values of the functor $R$ below.

\subsection{Contraction coefficients and sewing maps}

Lazarev and Voronov describe graph cohomology by sheaves on spaces of metric graphs \cite[Section~3]{lazarev-2008-c2bd3201}. For stable metric graphs, Yu relates the Feynman transform of a twisted modular operad to Verdier duality \cite[Theorem~3.1.1]{yu-2021-94e63897}. We use coefficients on the combinatorial graphs themselves, with separate maps for contraction and sewing.

Let $R\colon\mathsf G^{\mathrm{op}}\to\mathbf{Ch}_k^\bullet$ be a strong symmetric monoidal functor to cochain complexes over $k$. A contraction $c\colon\widetilde G\to G$ therefore gives a degree-zero chain map $c^*=R(c)\colon R(G)\to R(\widetilde G)$, and the monoidal structure gives coherent isomorphisms $R(G_1\sqcup G_2)\cong R(G_1)\otimes R(G_2)$ and $R(\varnothing)\cong k$.

For every unordered complementary-colored leg pair $p$ on a possibly disconnected graph $G$, suppose that a degree-zero chain map $\mu_p\colon R(G)\to R(\xi_pG)$ is given. We impose the following conditions.

\begin{enumerate}[label=(\roman*),leftmargin=*]
  \item If $\phi\colon G\to G'$ is a graph isomorphism and $\phi_p\colon\xi_pG\to\xi_{\phi(p)}G'$ is the induced isomorphism, then
    \[
      R(\phi_p)\mu_{\phi(p)}=\mu_pR(\phi).
    \]
  \item If $p$ and $q$ are disjoint leg pairs, then after the canonical identification of the two output graphs,
    \[
      \mu_{\overline{q}}\mu_p=\mu_{\overline{p}}\mu_q,
    \]
    where a bar denotes the residual pair after the other sewing.
  \item If $c\colon\widetilde G\to G$ is a contraction, $\widetilde p$ is the corresponding leg pair on $\widetilde G$, and $c_p\colon\xi_{\widetilde p}\widetilde G\to\xi_pG$ is the induced contraction, then
    \[
      c_p^*\mu_p=\mu_{\widetilde p}c^*.
    \]
  \item Let $G_0$ be the union of the one or two connected components containing the legs of $p$, and write $G=G_0\sqcup G_1$. Under the monoidal identifications,
    \[
      \mu_p^G=\mu_p^{G_0}\otimes\operatorname{id}_{R(G_1)}.
    \]
\end{enumerate}

The conditions involve only the coefficient complexes. The determinant line supplies the sign and degree of edge insertion.

Covariant splitting maps give contravariant coefficients by duality. For a complex $C$, write $C^\vee=\operatorname{Hom}_k(C,k)$.

Let $H\colon\mathsf G\to\mathbf{Ch}_k^\bullet$ be a strong symmetric monoidal functor whose values are bounded complexes of finite-dimensional vector spaces. Write $c_*=H(c)$ for each contraction $c$. Suppose that every complementary leg pair $p$ on $G$ has a degree-zero chain map $\delta_{p,*}\colon H(\xi_pG)\longrightarrow H(G)$ that is equivariant and local, and suppose that
\begin{align*}
  \delta_{p,*}\delta_{\overline{q},*}
  &=
  \delta_{q,*}\delta_{\overline{p},*},
  \\
  c_*\delta_{\widetilde p,*}
  &=
  \delta_{p,*}c_{p,*}
\end{align*}
for disjoint pairs $p,q$ and every contraction $c\colon\widetilde G\to G$, with $c_p$ the induced contraction after sewing. Then the formulas
\[
  R(G)=H(G)^\vee,
  \qquad
  c^*=(c_*)^\vee,
  \qquad
  \mu_p=-(\delta_{p,*})^\vee
\]
define a contravariant strong symmetric monoidal coefficient functor satisfying conditions \textup{(i)}--\textup{(iv)} above.

Boundedness leaves only finitely many summands in each total degree of $H(G_1)\otimes H(G_2)$, and each summand is finite-dimensional. The tensor pairing with the Koszul sign therefore gives natural monoidal identifications
\[
  \mleft(H(G_1)\otimes H(G_2)\mright)^\vee
  \cong
  H(G_1)^\vee\otimes H(G_2)^\vee.
\]
Duality reverses each composite. The two minus signs cancel in the two-sewing identity, while the same single minus sign occurs on both sides of the mixed identity. Equivariance and locality dualize similarly.

This duality gives no canonical image of a homology class in the dual space. To obtain a solution of the quantum master equation from virtual classes one still needs a perfect pairing, an integration functional against a complementary theory, or another specified map from the relevant virtual homology classes to $H(G)^\vee$.

\subsection{The completed graph algebra}\label{completed-algebra}

We take a product over graph types in each degree. This allows infinite sums of connected graphs, while the product at a fixed graph involves only the decompositions of its finite set of components.

For a stable colored graph $G$, give $V_R(G)=\mathfrak K(G)\otimes R(G)$ the tensor product grading. An isomorphism $\phi\colon G\to G'$ induces $\phi^*\colon V_R(G')\to V_R(G)$ by pullback on both factors.

For every $d\in\mathbb Z$, define
\[
  \widehat{\mathcal A}_R^d
  =
  \prod_{[G]}
  \mleft(V_R(G)^d\mright)^{\operatorname{Aut}(G)},
\]
where the product runs over all isomorphism classes of possibly disconnected stable colored graphs, including the empty graph. Set $\widehat{\mathcal A}_R=\bigoplus_{d\in\mathbb Z}\widehat{\mathcal A}_R^d$. Thus a homogeneous element is an equivariant family $a=(a_G)_G$ with $a_G\in V_R(G)^d$, and no completion across cohomological degrees is imposed. All products, formal power series and inverse limits below are taken degreewise. Since automorphism groups are finite and $k$ has characteristic $0$, the natural map from invariants to coinvariants is an isomorphism in every degree, with inverse given by averaging.

The monoidal structures of $\mathfrak K$ and $R$ give an isomorphism $\operatorname{mon}_{G_1,G_2}\colon V_R(G_1)\otimes V_R(G_2)\to V_R(G_1\sqcup G_2)$. For an ordered decomposition $I\sqcup J=\pi_0(H)$, let $H_I$ and $H_J$ be the corresponding subgraphs. For $a,b\in\widehat{\mathcal A}_R$, define
\[
  (ab)_H
  =
  \sum_{I\sqcup J=\pi_0(H)}
  \operatorname{mon}_{H_I,H_J}\mleft(a_{H_I}\otimes b_{H_J}\mright).
\]
The sum is finite and invariant under $\operatorname{Aut}(H)$. The unit has value $1$ at the empty graph and $0$ elsewhere. Each connected component of $H$ occurs entirely in one input factor; this product neither contracts edges nor sews legs.

\begin{proposition}\label{completed-algebra-proposition}
  The disjoint-union product makes $\widehat{\mathcal A}_R$ a graded-commutative algebra. For $p\geq0$, set
  \[
    F^p\widehat{\mathcal A}_R
    =
    \setc*{a\in\widehat{\mathcal A}_R}{a_G=0\text{ whenever }b_0(G)<p}.
  \]
  For $p,q\geq0$ we have $F^pF^q\subseteq F^{p+q}$, and there is a canonical degreewise isomorphism
  \[
    \widehat{\mathcal A}_R
    \cong
    \varprojlim_p
    \widehat{\mathcal A}_R/F^p\widehat{\mathcal A}_R.
  \]
\end{proposition}

\begin{proof}
  Associativity and graded commutativity follow from the coherence and symmetry of the two monoidal structures. A product coordinate on a graph with fewer than $p+q$ connected components has no decomposition with at least $p$ components on the first side and at least $q$ on the second. The inverse limit recovers exactly one coordinate for every finite number of connected components.
\end{proof}

Let $\widehat{\mathcal C}_R\subseteq\widehat{\mathcal A}_R$ be the graded subspace of families supported on connected graphs. For $S\in\widehat{\mathcal C}_R^0$, the component filtration defines $\exp(S)\in\widehat{\mathcal A}_R^0$, since only the term $S^m/m!$ contributes on a graph with $m$ components.

\subsection{The differential and the BV operator}

We define both operators at the output graph. Each sum runs over its finite set of edges.

For a graph $H$, let $d_R$ denote the differential on $R(H)$. For a homogeneous pure coordinate $a_H=\omega\otimes r$, define $(D_{\mathrm{int}}a)_H=(-1)^{\#E(H)}\omega\otimes d_Rr$ and extend linearly. This operation leaves $H$ and the determinant factor unchanged and differentiates only $R(H)$. Define the other two operators by
\begin{align*}
  (D_{\mathrm{exp}}a)_H
  &=
  \sum_{e\in E(H)}
  (\varepsilon_e\otimes c_e^*)a_{H/e},\\
  (\Delta a)_H
  &=
  \sum_{e\in E(H)}
  (\varepsilon_e\otimes\mu_e)a_{\operatorname{cut}_eH}.
\end{align*}
In the last line, $\mu_e$ sews the complementary leg pair created by cutting $e$. Set $D=D_{\mathrm{int}}+D_{\mathrm{exp}}$. All three operators have cohomological degree $1$. Contraction preserves the number of connected components, while sewing decreases it by at most $1$, so
\[
  D(F^p)\subseteq F^p,
  \qquad
  \Delta(F^p)\subseteq F^{p-1}
  \quad(p\geq1).
\]
Both operators are therefore continuous for the component filtration, and $\Delta$ has filtration degree $-1$.

Equivariance of the coefficient maps and naturality of determinant insertion show that the edge sums preserve equivariant families and define endomorphisms of $\widehat{\mathcal A}_R$.

For a homogeneous element $a$, let $L_a$ denote left multiplication by $a$, and use graded commutators of endomorphisms.

\begin{theorem}\label{dgbv-theorem}
  The operators $D$ and $\Delta$ satisfy
  \[
    D^2=0,
    \qquad
    \Delta^2=0,
    \qquad
    D\Delta+\Delta D=0.
  \]
  The operator $D$ is a continuous derivation, and $\Delta$ is a continuous differential operator of order at most $2$. For homogeneous $a,b$, the formula
  \[
    \{a,b\}
    =
    (-1)^{|a|}
    \mleft(
      \Delta(ab)-\Delta(a)b-(-1)^{|a|}a\Delta(b)
    \mright)
  \]
  defines an odd Poisson bracket of degree $1$, and $D$ is compatible with this bracket. Hence $(\widehat{\mathcal A}_R,D,\Delta)$ is a complete component-filtered dg BV-algebra whose BV operator has filtration degree $-1$.
\end{theorem}

\begin{proof}
  The internal differential squares to zero. For two distinct edges $e,f\in E(H)$, functoriality identifies the two coefficient maps from $R(H/\{e,f\})$ to $R(H)$. The determinant insertions occur in opposite orders. Grouping the terms by unordered edge pairs gives
  \[
    (D_{\mathrm{exp}}^2a)_H
    =
    \sum_{\{e,f\}\subseteq E(H)}
    \mleft((
        \varepsilon_e\varepsilon_f
        +
        \varepsilon_f\varepsilon_e
      )
    \otimes c_{\{e,f\}}^*\mright)a_{H/\{e,f\}}
    =0.
  \]
  If $H$ has $m$ edges, the internal differential on the output has sign $(-1)^m$, while the internal differential on $H/e$ has sign $(-1)^{m-1}$. Since every $c_e^*$ is a chain map, $D_{\mathrm{int}}D_{\mathrm{exp}}+D_{\mathrm{exp}}D_{\mathrm{int}}=0$. Thus $D^2=0$.

  Every term of $(\Delta^2a)_H$ is indexed by two distinct edges of $H$. Cutting both edges gives the same coefficient complex in either order, and disjoint-sewing coherence identifies the two composites of sewing maps. The corresponding determinant maps are negatives of one another. Hence $\Delta^2=0$ by the same unordered-pair cancellation.

  The internal differential anticommutes with $\Delta$ because each sewing map is a chain map and the cut graph has one fewer edge. A term of $D_{\mathrm{exp}}\Delta+\Delta D_{\mathrm{exp}}$ is again indexed by two distinct output edges. Compatibility of sewing with contractions identifies the coefficient maps obtained by expanding one edge and sewing the other in either order, while the determinant insertions anticommute. This proves $D\Delta+\Delta D=0$.

  For the product coordinate at $H$, every contracted edge lies in exactly one connected component. The monoidality of $R$ and $\mathfrak K$ therefore gives the graded Leibniz rule for $D_{\mathrm{exp}}$; the same rule for $D_{\mathrm{int}}$ is the tensor-product differential. Thus $D$ is a derivation.

  A summand of $\Delta$ pairs two legs. The two legs lie either in one connected factor or in two connected factors, and locality makes the sewing map the identity on every other factor. Consequently,
  \[
    [[[\Delta,L_a],L_b],L_c]=0
  \]
  for all homogeneous $a,b,c$, so $\Delta$ has order at most $2$. It also satisfies $\Delta(1)=0$.

  The standard graded-commutator calculation for an odd square-zero second-order operator now gives
  \[
    \{a,b\}
    =
    -(-1)^{(|a|+1)(|b|+1)}\{b,a\}
  \]
  together with the odd Jacobi identity and the biderivation identity
  \[
    \{a,bc\}
    =
    \{a,b\}c
    +
    (-1)^{(|a|+1)|b|}b\{a,c\}.
  \]
  Finally, $D\Delta+\Delta D=0$ and the derivation property of $D$ imply
  \[
    D\{a,b\}
    =
    \{Da,b\}
    +
    (-1)^{|a|+1}\{a,Db\}.
  \]
  Completeness and continuity were established in \zcref{completed-algebra-proposition} and above.
\end{proof}

The cancellation proving $D_{\mathrm{exp}}^2=0$ is the cohomological counterpart of the proof for the Feynman-transform differential \cite[Theorem~5.2]{getzler-1998-03bbd8bd}. The other two cancellations use the same determinant mechanism together with the additional sewing hypotheses.

Take $R(G)=k$ in degree $0$, let every contraction map be the identity of $k$, and let every sewing map be the identity of $k$. Then $\prod_{[G]}\mathfrak K(G)^{\operatorname{Aut}(G)}$ is a complete component-filtered dg BV-algebra, with the product interpreted degreewise, and its operators are
\begin{align*}
  (Da)_H
  &=
  \sum_{e\in E(H)}e\wedge a_{H/e},\\
  (\Delta a)_H
  &=
  \sum_{e\in E(H)}e\wedge a_{\operatorname{cut}_eH}.
\end{align*}

The coefficient and sewing hypotheses hold strictly, so \zcref{dgbv-theorem} applies.

For constant coefficients the determinant line has degree $\#E(G)$. Thus a degree-zero element of this graph complex is supported on graphs without edges.

\section{The quantum master equation and the edge filtration}\label{master-equation}

We first express the master equation at a connected graph. For a logarithmic cohomological field theory the equation reduces to the gluing identities at a single node. We then consider the extension problem when these identities hold only after passing to a quotient of the coefficients.

\subsection{The equation on a connected graph}

The operator $D$ preserves $\widehat{\mathcal C}_R$. If an input is supported on connected graphs, a term of $\Delta$ is connected precisely when the sewn legs belong to the same connected graph. The restriction of $\Delta$ to $\widehat{\mathcal C}_R$ is therefore the self-gluing operator. For two connected inputs, the derived bracket is supported on connected graphs and pairs one leg from each input. It is the cross-gluing operation with the Koszul and determinant signs fixed by \zcref{dgbv-theorem}.

For a separating edge $e$ of a connected graph $H$, write $\operatorname{cut}_eH=H_e'\sqcup H_e''$. For any two graphs $G_1,G_2$ the monoidal identification of \zcref{completed-algebra} is given on homogeneous tensors by
\[
  \operatorname{mon}_{G_1,G_2}
  ((\omega_1\otimes a_1)\otimes(\omega_2\otimes a_2))
  =(-1)^{|a_1|\#E(G_2)}
  (\omega_1\wedge\omega_2)\otimes(a_1\boxtimes a_2).
\]
Here $\omega_i\in\mathfrak K(G_i)$, $a_i\in R(G_i)$, and $\boxtimes$ denotes the structure map of $R$. The sign comes from moving $a_1$ past $\omega_2$. For $G_1=H_e'$ and $G_2=H_e''$ this gives a decoration of the disjoint union, independent of the order for inputs of total degree zero. The subsequent maps $\mu_e$ and $\varepsilon_e$ sew the legs and insert the edge in the determinant line.

\begin{proposition}\label{coefficientwise-qme}
  Let $S\in\widehat{\mathcal C}_R\cdbr{\hbar}$ be homogeneous of degree $0$. For every connected graph $H$, the three terms in the quantum master equation have coordinates
  \begin{align*}
    (DS)_H
    &=
    (D_{\mathrm{int}}S)_H
    +
    \sum_{e\in E(H)}
    (\varepsilon_e\otimes c_e^*)S_{H/e},\\
    (\hbar\Delta S)_H
    &=
    \hbar
    \sum_{\substack{e\in E(H)\\ e\text{ nonseparating}}}
    (\varepsilon_e\otimes\mu_e)S_{\operatorname{cut}_eH},\\
    \left(\frac12\{S,S\}\right)_H
    &=
    \sum_{\substack{e\in E(H)\\ e\text{ separating}}}
    (\varepsilon_e\otimes\mu_e)
    \operatorname{mon}_{H_e',H_e''}
    \mleft(S_{H_e'}\otimes S_{H_e''}\mright).
  \end{align*}
  Consequently, $S$ satisfies
  \[
    DS+\hbar\Delta S+\frac12\{S,S\}=0
  \]
  if and only if the sum of the three displayed coordinates vanishes for every connected $H$.
\end{proposition}

\begin{proof}
  The first identity is the definition of $D$. Since $S$ has only connected coordinates, $\Delta S$ can produce $H$ only when cutting the sewn edge leaves a connected graph. The bracket term glues two connected factors and therefore corresponds exactly to separating edges. Each separating edge occurs twice in $\{S,S\}$, once for each order of its two components; the factor $1/2$ removes this duplication. These cases exhaust $E(H)$.
\end{proof}

\subsection{Logarithmic cohomological field theories}

We use logarithmic gluing to define contraction pullbacks on products of moduli spaces. The two legs of a cut edge carry dual state spaces.

To each color $c\in\mathsf{Col}$ assign a finite-dimensional $k$-vector space $V_c$ in degree $0$. Fix a family $\eta=(\eta_c)_{c\in\mathsf{Col}}$ of perfect pairings
\[
  \eta_c\colon
  V_c\otimes V_{c^\dagger}
  \longrightarrow k
\]
such that $\eta_{c^\dagger}(y,x)=\eta_c(x,y)$. Let $C_c\in V_c\otimes V_{c^\dagger}$ be the coevaluation tensor. The symmetry condition identifies $C_{c^\dagger}$ with the image of $C_c$ under the tensor swap.

Write $\mathbb M^{\mathrm{st}}_{g,I}$ for the stack of stable logarithmic pointed curves with marking set $I$. The markings are logarithmic sections. The underlying algebraic stack is $\overline{\mathcal M}_{g,I}$, and the log structure records the markings as well as the nodes \cite[Section~3]{holmes-2023-6c6e95a5}. For a dominable log stack $Y$ we use the rational logarithmic Chow ring
\[
  \operatorname{LogCH}^*(Y)
  =\varinjlim_{\widetilde Y\to Y}
  \operatorname{CH}_{\mathrm{OP}}^*(\widetilde Y)_{\mathbb Q}.
\]
Here $\operatorname{CH}_{\mathrm{OP}}^*$ denotes the operational Chow ring with finite-type stacks stratified by global quotients as test objects \cite[Section~2.3.1]{holmes-2023-6c6e95a5}. The colimit runs over logarithmic modifications $\widetilde Y\to Y$ whose sources are finite-type algebraic stacks with log structure. The transition maps are operational pullbacks along further modifications \cite[Definitions~2.8 and~2.9]{holmes-2023-6c6e95a5}. Dominability means that at least one such modification exists.

For any graph $G$, define
\[
  \mathbb M^{\mathrm{st}}_G
  =
  \prod_{v\in V(G)}\mathbb M^{\mathrm{st}}_{g(v),\partial^{-1}(v)}.
\]
For connected $G$, set
\[
  R_\eta(G)
  =
  \operatorname{Hom}_k\mleft(
    \bigotimes_{l\in L(G)}V_{\kappa(l)},
    \operatorname{LogCH}^*(\mathbb M^{\mathrm{st}}_G)\otimes_{\mathbb Q}k
  \mright),
\]
with the whole vector space in coefficient degree $0$ and zero differential. For a disconnected graph, define $R_\eta$ as the tensor product of the connected coefficient spaces, and set $R_\eta(\varnothing)=k$. This definition does not assert a K\"unneth isomorphism for logarithmic Chow.

The logarithmic gluing maps give, for every contraction $c_S\colon G\to G/S$, a map $\gamma_S\colon\mathbb M^{\mathrm{st}}_G\to\mathbb M^{\mathrm{st}}_{G/S}$, and logarithmic Chow is contravariant for these maps \cite[Definitions~2.13 and~5.6 and Theorem~5.14]{holmes-2023-6c6e95a5}. Since contraction preserves the external legs, define $c_S^*F=\gamma_S^*\circ F$ on a connected component and extend tensorwise.

For a complementary leg pair $p$ on the union $G_0$ of its affected components, the vertex factors and all incident flags are unchanged by replacing the two legs with an edge. The exterior product sends a coefficient on $G_0$ to a multilinear map on its leg spaces with values in $\operatorname{LogCH}^*(\mathbb M^{\mathrm{st}}_{G_0})\otimes_{\mathbb Q}k$. If the two colors are $c$ and $c^\dagger$, define $\mu_p$ by precomposing with insertion of $C_c$ in the two positions indexed by $p$, multiplying by $-1$, and taking the identity on every unaffected component. The symmetry of the pairings makes this independent of an ordering of $p$.

\begin{proposition}\label{log-pointed-coefficients}
  The assignment $R_\eta$, with the contraction and sewing maps above, satisfies the coefficient and sewing hypotheses of \zcref{graph-coefficients}. Hence it defines the complete component-filtered dg BV-algebra $\widehat{\mathcal A}_{R_\eta}$.
\end{proposition}

\begin{proof}
  Strong monoidality and locality follow from the tensorwise definition on connected components. Relabeling vertex factors, markings, and state-space inputs gives graph-isomorphism equivariance. Gluing the marked pairs indexed by two disjoint edge sets in either order gives canonically isomorphic logarithmic pointed curves, so the induced pullbacks agree.

  Two disjoint sewings insert the corresponding coevaluation tensors in disjoint tensor positions. The insertions commute, and the same conclusion for cross-component sewing follows from associativity and symmetry of the exterior product. A contraction pullback acts on the logarithmic Chow output, while sewing acts on the state-space input. These operations commute; for cross-component sewing this also uses naturality of the exterior product under pullback. Thus the disjoint-sewing and contraction--sewing identities hold.
\end{proof}

Now take a single self-dual color with state space $V$ and perfect symmetric pairing $\eta\colon V\otimes V\to k$. Let $C_\eta\in V\otimes V$ be its coevaluation tensor.

A logarithmic cohomological field theory for $(V,\eta)$ is a family equivariant under permutations of markings and inputs $\Omega=(\Omega_{g,n})_{g,n}$, defined for $2g-2+n>0$,

\[
  \Omega_{g,n}\colon
  V^{\otimes n}\longrightarrow
  \operatorname{LogCH}^*(\mathbb M^{\mathrm{st}}_{g,n})\otimes_{\mathbb Q}k
\]
satisfying separating and nonseparating gluing identities obtained by inserting $C_\eta$ at the two new markings \cite[Definition~6.1]{holmes-2023-6c6e95a5}. By symmetry, write $\Omega_{g,I}$ for the same map with markings relabeled by a finite set $I$. Thus $\Omega$ is a family of multilinear maps. The associated element $S$ is the family of their genus-weighted values in the product over connected graph types, extended by zero away from corollas. In these invariant coordinates each corolla isomorphism class occurs once, without a factorial.

\begin{theorem}\label{log-cohft-qme}
  Let $\Omega$ be a logarithmic cohomological field theory for $(V,\eta)$. In the coefficient system of \zcref{log-pointed-coefficients}, define $S\in\widehat{\mathcal C}_{R_\eta}\cdbr{\hbar}$ by its coordinates

  \[
    S_C
    =
    \hbar^{g(C)}\Omega_{g(C),L(C)}
    \quad\text{for every corolla }C,
    \qquad
    S_G=0
    \quad\text{if }E(G)\neq\varnothing.
  \]
  Then $S$ has degree $0$ and satisfies
  \[
    DS+\hbar\Delta S+\frac12\{S,S\}=0.
  \]
\end{theorem}

\begin{proof}
  The coefficient differential is zero, and no graph operation contributes to a corolla coordinate. Let $H$ be connected with one edge $e$. If $e$ is nonseparating, the contraction term is the logarithmic gluing pullback of $\Omega_{g(H),L(H)}$. The sewing term is the negative inverse-metric contraction of $\Omega_{g(H)-1,L(\operatorname{cut}_eH)}$, and the external factor $\hbar$ makes both terms have coefficient $\hbar^{g(H)}$. The loop axiom identifies their coefficient classes, so their sum vanishes.

  If $e$ is separating, the two cut corollas have genera adding to $g(H)$. The contraction term is the gluing pullback of the genus-$g(H)$ class, while the bracket term is the negative inverse-metric contraction of the exterior product of the two cut classes. The separating axiom again gives cancellation with the same power of $\hbar$. For a connected graph with at least two edges, every contraction source and every connected nonseparating cut source has an edge, while a separating cut has at least one component with an edge. All relevant coordinates of $S$ vanish.
\end{proof}

Every ordinary Chow-valued cohomological field theory pulls back to a logarithmic one \cite[Proposition~6.4]{holmes-2023-6c6e95a5}. In particular, the cohomological field theory of a point gives a nonzero solution supported on corollas in the algebra of all stable graphs.

Let $\mathbb E_{g,I}$ be the Hodge bundle on $\overline{\mathcal M}_{g,I}$ and write $\lambda_j=c_j(\mathbb E_{g,I})$ also for its pullbacks. After extending scalars to $k(t)$ with $t$ of BV degree $0$, multiplying each $\Omega_{g,n}$ by $c_{-t}(\mathbb E_{g,n})=\sum_{j=0}^g(-t)^j\lambda_j$ gives another logarithmic cohomological field theory and hence a solution of the quantum master equation supported on corollas.

Under separating gluing, the Hodge bundle pulls back to the direct sum of the two component Hodge bundles. Under nonseparating gluing, the quotient of the pulled-back genus-$g$ Hodge bundle by the genus-$(g-1)$ Hodge bundle is a trivial line. The signed total Chern polynomial therefore satisfies both gluing identities, and \zcref{log-cohft-qme} applies after scalar extension.

\subsection{Forests and logarithmic double ramification}

For the coefficient systems $R$ in this subsection, set $R^{\mathrm{for}}(G)=R(G)$ on connected graphs with $b_1(G)=0$ and $R^{\mathrm{for}}(G)=0$ on other connected graphs, and extend tensorwise to disconnected graphs. A contraction of a forest remains a forest, cross-gluing two forest components remains a forest, and self-gluing a forest component has zero target because it creates a cycle. Every compatibility diagram that leaves the forest locus has both composites in a zero coefficient space. Thus $R^{\mathrm{for}}$, in particular $R_\eta^{\mathrm{for}}$, satisfies the coefficient and sewing axioms.

\begin{corollary}
  Let $\Omega=(\Omega_{g,n})_{2g-2+n>0}$ be a symmetric family of maps $V^{\otimes n}\to\operatorname{LogCH}^*(\mathbb M^{\mathrm{st}}_{g,n})\otimes_{\mathbb Q}k$ satisfying the separating gluing axiom. Let $S$ be supported on corollas, with $S_C=\hbar^{g(C)}\Omega_{g(C),L(C)}$ as in \zcref{log-cohft-qme}. Then $S$ satisfies
  \[
    DS+\frac12\{S,S\}=0
  \]
  in $\widehat{\mathcal A}_{R_\eta^{\mathrm{for}}}\cdbr{\hbar}$.
\end{corollary}

\begin{proof}
  The forest quotient retains every corolla, regardless of its genus. The only connected one-edge outputs it retains have a separating edge, so their coordinate identity is the separating axiom. A nonseparating sewing creates a cycle. The same support argument as in \zcref{log-cohft-qme} removes every connected output with at least two edges.
\end{proof}

For the logarithmic double-ramification theory we distribute the infinite state space over the colors of the graph. Take $\mathsf{Col}=\mathbb Z$ with $a^\dagger=-a$ and the one-dimensional sectors $V_a=k$ paired with $V_{-a}$. For a colored graph $G$, define
\[
  b_G(v)
  =
  \sum_{h\in\partial^{-1}(v)}\kappa(h).
\]
For connected $G$, set
\[
  R_{\mathrm{DR}}(G)
  =
  \begin{cases}
    \operatorname{LogCH}^*(\mathbb M^{\mathrm{st}}_G)\otimes_{\mathbb Q}k,
    & b_G(v)=0\text{ for every }v,\\
    0,
    & \text{otherwise},
  \end{cases}
\]
and extend tensorwise to disconnected graphs.

If the source of $c_S\colon G\to G/S$ satisfies $b_G(v)=0$ at every vertex, define $c_S^*$ by logarithmic gluing pullback. Otherwise its coefficient space is zero and $c_S^*$ is the unique map into it. Sewing preserves every vertex imbalance. On one connected component satisfying the balance equations define sewing to be $-\operatorname{id}$, and for two such components use minus the logarithmic-Chow exterior product.

The assignment $R_{\mathrm{DR}}$ satisfies the coefficient and sewing hypotheses of \zcref{graph-coefficients}.

Contracting a nonloop edge adds the balance equations at its endpoints. Contracting a loop removes two opposite colors at the same vertex. Hence the condition $b_G(v)=0$ is preserved by contraction and the nonzero contraction maps are functorial gluing pullbacks. If the condition fails on the source graph, every composite into its zero coefficient space vanishes.

Sewing replaces two complementary legs by the corresponding edge flags and therefore leaves the balance equations unchanged. The sewing identities follow from the identity map on one component, associativity and symmetry of the exterior product across components, and naturality of that product under gluing pullback. Graph-isomorphism equivariance and locality are immediate.

We now restrict $R_{\mathrm{DR}}$ to forests by the same construction.

Define a connected family $S$ as follows. For a corolla $C$ with $\sum_{l\in L(C)}\kappa(l)=0$, let
\[
  S_C
  =
  \hbar^{g(C)}
  \operatorname{LogDR}_{g(C),L(C)}
  \mleft((\kappa(l))_{l\in L(C)}\mright),
\]
and set $S_G=0$ on all other graphs. Here $\operatorname{LogDR}$ denotes the logarithmic double-ramification class of \cite[Definition~7.9 and Theorem~7.10]{holmes-2023-6c6e95a5}.

\begin{theorem}
  The family $S$ satisfies
  \[
    DS+\frac12\{S,S\}=0
  \]
  in $\widehat{\mathcal A}_{R_{\mathrm{DR}}^{\mathrm{for}}}\cdbr{\hbar}$.
\end{theorem}

\begin{proof}
  An unbalanced output has zero coefficient space. Let $T$ be a balanced connected one-edge forest and $e$ its separating edge. If removing $e$ gives components $T_1$ and $T_2$, vertex balance on $T_1$ forces the color of the new leg to be $-\sum_{l\in L(T_1)\cap L(T)}\kappa(l)$. The leg on $T_2$ has the opposite color.
  Thus fixed external colors determine the internal edge color uniquely. The coefficientwise one-edge identity is exactly the separating gluing axiom for the logarithmic double-ramification classes, with no infinite sum. The forest quotient removes the loop term, and corolla support makes every coordinate with at least two edges vanish.
\end{proof}

The same corolla classes cannot solve the full quantum master equation for $R_{\mathrm{DR}}$. Consider a single genus-zero vertex with a leg of color $0$ and a loop $e$ whose flags have colors $1$ and $-1$. On cutting $e$, the unit axiom gives $\operatorname{LogDR}_{0,3}(0,1,-1)=1$, whereas $c_e^*\operatorname{LogDR}_{1,1}(0)$ has Chow codimension one \cite[Definitions~4.5, 6.1 and~7.9 and Theorem~7.10]{holmes-2023-6c6e95a5}. Thus the codimension-zero part of the one-edge equation, after removing the determinant generator, is $-\hbar$. Corrections on graphs with at least one edge cannot change it since the internal differential vanishes.

\subsection{Extension in the edge filtration}

In the preceding examples the gluing identities hold in the coefficient spaces themselves. Suppose instead that we have chosen closed representatives of the corolla classes and that the one-edge identities hold only in cohomology. We ask when these representatives extend to a solution on all connected graphs.

Put $\delta_\hbar=D+\hbar\Delta$. For $S\in\widehat{\mathcal C}_R^0\cdbr{\hbar}$, write
\[
  \mathcal F_\hbar(S)
  =
  \delta_\hbar S+\frac12\{S,S\}.
\]
Fix $p\geq1$. Let $S_{<p}\in\widehat{\mathcal C}_R^0\cdbr{\hbar}$ vanish on graphs with at least $p$ edges, and suppose that $\mathcal F_\hbar(S_{<p})_G=0$ whenever $G$ is connected and $\#E(G)<p$. For every connected $p$-edge graph $H$, set
\[
  b_H
  =
  \mathcal F_\hbar(S_{<p})_H.
\]

\begin{proposition}\label{edge-extension-obstruction}
  Each $b_H$ is $D_{\mathrm{int}}$-closed. There is a family $s\in\widehat{\mathcal C}_R^0\cdbr{\hbar}$ supported on graphs with exactly $p$ edges such that $S_{<p}+s$ satisfies the quantum master equation on every connected graph with at most $p$ edges if and only if
  \[
    [b_H]=0
    \quad\text{in}\quad
    H^1\mleft(
      V_R(H)^{\operatorname{Aut}(H)},D_{\mathrm{int}}
    \mright)\cdbr{\hbar}
    \cong
    \mleft(
      \mathfrak K(H)\otimes H^{1-p}(R(H))
    \mright)^{\operatorname{Aut}(H)}\cdbr{\hbar}
  \]
  for every such $H$. When nonempty, the set of corrections is a torsor under the product, over connected $p$-edge isomorphism classes $[H]$, of $Z^0(V_R(H)^{\operatorname{Aut}(H)},D_{\mathrm{int}})\cdbr{\hbar}$. Modulo corrections of the form $D_{\mathrm{int}}t_H$ with $t_H\in(V_R(H)^{-1})^{\operatorname{Aut}(H)}\cdbr{\hbar}$, the factors in this product become the corresponding $H^0$ groups.
\end{proposition}

\begin{proof}
  The BV identities give
  \[
    \mleft(\delta_\hbar+\{S_{<p},-\}\mright)
    \mathcal F_\hbar(S_{<p})
    =0.
  \]
  At a $p$-edge output, every term other than $D_{\mathrm{int}}b_H$ uses a curvature coordinate with fewer than $p$ edges and therefore vanishes. Hence $D_{\mathrm{int}}b_H=0$.

  Adding a coordinate $s_H$ on a $p$-edge graph changes the curvature at $H$ only by $D_{\mathrm{int}}s_H$: expansion, sewing, and the bracket create a further edge. Thus extension to graphs with at most $p$ edges is equivalent to $D_{\mathrm{int}}s_H=-b_H$ for every $H$. This proves the obstruction criterion. Two solutions before passage to the quotient differ by a degree-zero cocycle, while quotienting by degree-zero exact differences gives the final assertion.
\end{proof}

\begin{proposition}\label{acyclic-kernel-lift}
  Let $q\colon R\to\overline R$ be a monoidal natural transformation of coefficient systems whose components $q_G$ are surjective chain maps commuting with contractions and sewings. Assume that $\ker q_G$ is acyclic for the internal differential on every connected graph $G$. On graph coordinates we use $(q(S))_G=(\operatorname{id}_{\mathfrak K(G)}\otimes q_G)(S_G)$ coefficientwise in $\hbar$. Let $\overline S$ be a degree-zero solution of the quantum master equation for $\overline R$ supported on corollas, and choose $\operatorname{Aut}(C)$-invariant closed lifts $S_C\in R(C)\cdbr{\hbar}$ of total degree $0$ for all its corolla coordinates. Then there is a degree-zero connected solution $S$ for $R$ with these corolla coordinates and
  \[
    (q(S))_G=0
    \qquad
    \text{for every connected $G$ with $E(G)\neq\varnothing$}.
  \]
  The coordinates on graphs with edges need not be unique. For $p>0$, once the coordinates on graphs with fewer than $p$ edges are fixed, two choices differ by a degree-zero cocycle in $(\mathfrak K(H)\otimes\ker q_H)^{\operatorname{Aut}(H)}\cdbr{\hbar}$ on every connected $p$-edge graph $H$.
\end{proposition}

\begin{proof}
  Suppose the construction is complete on graphs with fewer than $p$ edges. For a connected $p$-edge graph $H$, let $b_H$ be the residual in \zcref{edge-extension-obstruction}. Since $q$ intertwines the dg BV operations and the image family is $\overline S$, one has $(\operatorname{id}_{\mathfrak K(H)}\otimes q_H)(b_H)=0$. Thus $b_H$ is a closed element of
  \[
    \mleft(
      \mathfrak K(H)\otimes\ker q_H
    \mright)^{\operatorname{Aut}(H)}\cdbr{\hbar}.
  \]
  Tensoring the acyclic complex $\ker q_H$ with the determinant line preserves acyclicity, including the induced automorphism action. Taking invariants under the finite group $\operatorname{Aut}(H)$ is exact in characteristic $0$, so this invariant subcomplex is acyclic. Choose a degree-zero element
  \[
    s_H
    \in
    \mleft(
      \mathfrak K(H)\otimes\ker q_H
    \mright)^{\operatorname{Aut}(H)}\cdbr{\hbar}
  \]
  with $D_{\mathrm{int}}s_H=-b_H$. The proposition follows by induction on $p$ in the product over graph types. Two choices of $s_H$ differ by a degree-zero cocycle in this invariant subcomplex.
\end{proof}

\subsection{Gauge equivalence of lifts}

For complete filtered $L_\infty$-algebras, a filtered morphism whose linear term is a quasi-isomorphism on each filtration level induces a weak equivalence of Maurer--Cartan simplicial sets \cite[Theorem~2.2]{dolgushev-2015-df754c67}. For two lifts of the same quotient solution agreeing on graphs with fewer than $p$ edges, the difference at order $p$ is an internal cocycle in the kernel. Acyclicity gives a primitive and hence a gauge transformation fixing the coordinates on graphs with fewer edges.

\begin{proposition}\label{acyclic-kernel-gauge}
  Let $q\colon R\to\overline R$ be a monoidal natural transformation of coefficient systems with surjective chain maps intertwining contractions and sewings. Suppose that $\ker q_G$ is acyclic for the internal differential on each connected graph $G$. Let $\overline S$ be a degree-zero solution of the quantum master equation for $\overline R$ supported on corollas. Suppose that $S$ and $S'$ are degree-zero connected solutions for $R$ with the same invariant closed corolla lifts and $q(S)=q(S')=\overline S$. Thus on every connected graph $G$ with at least one edge, both coordinates lie in
  \[
    \mleft(
      \mathfrak K(G)\otimes\ker q_G
    \mright)^{\operatorname{Aut}(G)}\cdbr{\hbar}.
  \]
  With $\delta_\hbar=D+\hbar\Delta$, $S$ and $S'$ are related by a coordinatewise finite sequence of quantum gauge flows
  \[
    \frac{\partial S_t}{\partial t}
    =
    \delta_\hbar B+\{S_t,B\},
  \]
  whose degree-$-1$ generators are supported on connected graphs with at least one edge and have coordinates in $(\mathfrak K(G)\otimes\ker q_G)^{\operatorname{Aut}(G)}\cdbr{\hbar}$. Thus these lifts form one quantum gauge orbit relative to the prescribed corolla coordinates and quotient solution.
\end{proposition}

\begin{proof}
  For a fixed generator $B$ and initial value $S_0=S$, the dg BV identities give
  \begin{align*}
    \frac{\partial}{\partial t}\mathcal F_\hbar(S_t)
    &=
    \delta_\hbar\mleft(\delta_\hbar B+\{S_t,B\}\mright)
    +
    \{S_t,\delta_\hbar B+\{S_t,B\}\}\\
    &=
    \{\mathcal F_\hbar(S_t),B\}.
  \end{align*}
  Since bracketing with a generator on $p$-edge graphs raises the number of edges by $p+1$, successive integration in $t$ gives a polynomial at each graph. Hence every such flow preserves the quantum master equation.

  Suppose that $S$ and $S'$ agree on connected graphs with fewer than $p$ edges. On a connected $p$-edge graph $H$, subtracting their quantum master equations gives
  \[
    D_{\mathrm{int}}\mleft(S'_H-S_H\mright)=0.
  \]
  The difference lies in the invariant subcomplex $(\mathfrak K(H)\otimes\ker q_H)^{\operatorname{Aut}(H)}\cdbr{\hbar}$. As in the proof of \zcref{acyclic-kernel-lift}, tensoring with the determinant line and then taking finite-group invariants preserves acyclicity. Hence this subcomplex contains a degree-$-1$ element $B_H$ satisfying
  \[
    D_{\mathrm{int}}B_H=S'_H-S_H.
  \]
  Let $B_p$ collect these elements. The $p$-edge coordinate of its gauge vector field is $D_{\mathrm{int}}B_p$; expansion, sewing, and bracket terms create at least one further edge. The time-one flow generated by $B_p$ therefore makes the two solutions agree on graphs with at most $p$ edges without changing the coordinates on graphs with fewer edges.

  Repeating this construction for $p=1,2,\ldots$ gives the claimed sequence. At a fixed output graph, only the stages up to its edge number act, so the sequence is coordinatewise finite. Since every coordinate of $B_p$ lies in the determinant-twisted kernel of $q$ and $q$ intertwines the dg BV operations, the quotient solution remains $\overline S$ throughout.
\end{proof}

\begin{corollary}\label{acyclic-kernel-corolla-gauge}
  Let $q\colon R\to\overline R$ be a monoidal natural transformation of coefficient systems with surjective chain maps intertwining contractions and sewings. Suppose that $\ker q_G$ is acyclic for the internal differential on each connected graph $G$. Let $S$ and $S'$ be degree-zero connected solutions of the quantum master equation for $R$ with common image $\overline S$ supported on corollas. Thus on every connected graph $G$ with an edge, both coordinates lie in $(\mathfrak K(G)\otimes\ker q_G)^{\operatorname{Aut}(G)}\cdbr{\hbar}$. Their corolla coordinates may differ, but $S'_C-S_C$ lies in $(\ker q_C)^{\operatorname{Aut}(C)}\cdbr{\hbar}$ for every corolla $C$. Then $S$ and $S'$ are quantum-gauge equivalent by kernel-valued generators that may also have corolla support.
\end{corollary}

\begin{proof}
  The corolla difference is closed because the quantum master equation there is the internal cocycle equation. Acyclicity and averaging give degree-$-1$ elements $B_C\in(\ker q_C)^{\operatorname{Aut}(C)}\cdbr{\hbar}$ with
  \[
    D_{\mathrm{int}}B_C
    =
    S'_C-S_C.
  \]
  Let $B_0$ collect them. On corollas, the gauge vector field generated by $B_0$ is exactly $D_{\mathrm{int}}B_0$; expansion, sewing, and bracket terms create an edge. Its time-one flow therefore makes the corolla coordinates agree. Repeated bracket terms increase edge number, so the flow is coordinatewise finite, and it preserves the quotient because $B_0$ lies in the kernel. Apply \zcref{acyclic-kernel-gauge} to the remaining difference on graphs with edges.
\end{proof}

\section{De Rham lifts of cohomological field theories}\label{de-rham-lifts}

We adapt the formality argument of Deligne, Griffiths, Morgan and Sullivan \cite[Section~6]{deligne-1975-969a9088}, passing from $\dd^c$-closed forms to their classes modulo $\dd^c$-exact forms. For constant maps we can compute both the virtual class and the effect of changing its representative.

\subsection{The virtual class of constant maps}

Work over $\mathbb C$, set $k=\mathbb Q$, and let $X$ be a connected smooth projective variety of complex dimension $d$ with log structure $\mathcal O_X^\times\hookrightarrow\mathcal O_X$. For a connected stable graph $G$, put
\[
  \overline{\mathcal M}_G
  =
  \prod_{v\in V(G)}
  \overline{\mathcal M}_{g(v),\partial^{-1}(v)},
  \qquad
  B_G
  =
  X\times\overline{\mathcal M}_G.
\]
Write $A^*(B_G)_{\mathbb Q}$ for ordinary rational operational Chow cohomology. Set $R_{X,0}(G)=A^*(B_G)_{\mathbb Q}$ and give a class $\alpha\in A^q(B_G)_{\mathbb Q}$ coefficient degree
\[
  \lvert\alpha\rvert_{R_{X,0}(G)}
  =
  2q-2d g(G),
\]
and let the internal differential vanish. For a disconnected graph, define $R_{X,0}$ as the tensor product of its connected coefficient spaces, and set $R_{X,0}(\varnothing)=\mathbb Q$. Thus every connected coefficient degree is even, and the tensor symmetry agrees with the signless exterior product on Chow groups.

A contraction $c_S\colon G\to G/S$ of a connected graph induces the usual gluing map $\gamma_S\colon\overline{\mathcal M}_G\to\overline{\mathcal M}_{G/S}$. Define
\[
  c_S^*
  =
  (\operatorname{id}_X\times\gamma_S)^*
  \colon
  R_{X,0}(G/S)
  \longrightarrow
  R_{X,0}(G),
\]
and extend componentwise. The map has degree $0$ because contraction preserves total genus and operational pullback preserves codimension.

Let $e_X=c_d(T_X)$ and pull classes on $X$ back to $B_G$ by projection. If a complementary pair $p$ lies on a connected graph $G$, the stacks $B_G$ and $B_{\xi_pG}$ are canonically identical: the vertex factors are unchanged when the paired legs become half-edges. On the affected factor define
\[
  \mu_p(\alpha)
  =
  -e_X\alpha.
\]
For connected graphs $G_1,\ldots,G_r$, let
\[
  j_r\colon X\times\prod_{i=1}^r\overline{\mathcal M}_{G_i}
  \longrightarrow\prod_{i=1}^r B_{G_i}
\]
repeat the target coordinate and preserve each curve coordinate. If the two legs lie on distinct components $G_1$ and $G_2$, define
\[
  \mu_p(\alpha\otimes\beta)
  =
  -j_2^*(\alpha\boxtimes\beta).
\]
Every unaffected connected factor receives the identity. Self-sewing raises codimension by $d$ and genus by $1$, while cross-component sewing preserves both the sum of codimensions and the sum of genera. Both maps therefore have degree $0$.

\begin{proposition}\label{constant-map-coefficients}
  The assignment $R_{X,0}$, with the contraction and sewing maps above, satisfies the coefficient and sewing hypotheses of \zcref{graph-coefficients}. Hence it defines a complete component-filtered dg BV-algebra on all stable graphs.
\end{proposition}

\begin{proof}
  Relabeling flags acts by pullback and commutes with curve gluing, the target diagonal, and $e_X$, which proves equivariance. Simultaneous gluing of marked pairs gives the contraction functor, while the tensor definition on disconnected graphs gives strong monoidality and locality.

  Consider one connected block of $s$ sewings that joins $r$ initially connected components. Every ordering contains $r-1$ cross-component sewings and $s-r+1$ self-sewings. Its coefficient map is
  \[
    \alpha_1\otimes\cdots\otimes\alpha_r
    \longmapsto
    (-1)^s e_X^{s-r+1}
    j_r^*
    (\alpha_1\boxtimes\cdots\boxtimes\alpha_r),
  \]
  which depends only on the sewn pairs, so all disjoint-sewing orders agree. A contraction acts on the curve factors, and its square with $j_r$ is Cartesian. Naturality of operational pullback, together with the identity $c^*(e_X\alpha)=e_Xc^*\alpha$, proves the contraction--sewing compatibility.
\end{proof}

Write $\mathbb E_C=\mathbb E_{g(C),L(C)}$ for the Hodge bundle of a corolla $C$. For $2g-2+n>0$, the moduli stack of stable maps in class zero satisfies
\[
  \overline{\mathcal M}_{g,n}(X,0)
  \cong
  X\times\overline{\mathcal M}_{g,n},
  \qquad
  [\overline{\mathcal M}_{g,n}(X,0)]^{\mathrm{vir}}
  =
  c_{dg}(T_X\boxtimes \mathbb E_{g,n}^\vee)
  \cap[X\times\overline{\mathcal M}_{g,n}]
\]
by the constant-map formula \cite[eq.~(1)]{faber-2000-263518d2}. For a corolla $C$, let
\[
  \Omega_C
  =
  c_{d g(C)}(T_X\boxtimes \mathbb E_C^\vee)
  \in
  A^{d g(C)}(B_C)_{\mathbb Q}.
\]

\begin{theorem}\label{constant-map-qme}
  In the coefficient system of \zcref{constant-map-coefficients}, define a connected family by
  \[
    S_C
    =
    \hbar^{g(C)}\Omega_C
    \quad\text{for every corolla }C,
    \qquad
    S_G=0
    \quad\text{if }E(G)\neq\varnothing.
  \]
  Then $S$ has degree $0$ and satisfies the quantum master equation.
\end{theorem}

\begin{proof}
  The grading of $R_{X,0}$ gives $\lvert\Omega_C\rvert=2d g(C)-2d g(C)=0$. Let $H$ be a connected graph with one edge $e$. If $e$ is separating, write $\operatorname{cut}_eH=H'_e\sqcup H''_e$. The Hodge bundle restricts to the direct sum of the two component Hodge bundles. If $e$ is nonseparating, the pulled-back Hodge bundle fits into an exact sequence with the lower-genus Hodge bundle and a trivial line. Hence
  \begin{align*}
    c_e^*\Omega_{H/e}
    &=
    j_2^*(\Omega_{H'_e}\boxtimes\Omega_{H''_e})
    &&\text{if $e$ is separating},\\
    c_e^*\Omega_{H/e}
    &=
    e_X\Omega_{\operatorname{cut}_eH}
    &&\text{if $e$ is nonseparating}.
  \end{align*}
  The first identity cancels contraction against the negative diagonal sewing, while the second cancels contraction against multiplication by $-e_X$. In the nonseparating case, the external factor $\hbar$ compensates for the genus drop after cutting. Every coordinate with at least two edges vanishes by corolla support, so \zcref{coefficientwise-qme} applies.
\end{proof}

For a connected graph $G$, let $\mathbb E_v$ be the pullback of the Hodge bundle from the factor of $\overline{\mathcal M}_G$ indexed by $v$. Iterating the two restrictions gives the pullback of the top Chern class representing the virtual class:
\[
  c_{E(G)}^*
  c_{d g(G)}(T_X\boxtimes \mathbb E_{g(G),L(G)}^\vee)
  =
  e_X^{b_1(G)}
  \prod_{v\in V(G)}
  c_{d g(v)}(T_X\boxtimes \mathbb E_v^\vee).
\]
Here $c_{E(G)}$ contracts all internal edges. The Euler class accounts for the excess in this boundary pullback in ordinary Chow cohomology.

\subsection{Chern forms and the lifting problem}

The constant-map construction also has a differential-form realization. For this model, take $k=\mathbb C$. For connected $G$, use the compact Kähler orbifold underlying $B_G$ and define
\[
  R_{X,0}^{\mathrm{dR}}(G)^m
  =
  \Omega^{m+2d g(G)}(B_G;\mathbb C).
\]
Choose a Hermitian metric on $T_X$, let $\nabla$ be its Chern connection, and let $e_X^\nabla$ be the top Chern form. Use the de Rham differential internally, $c_S^*=(\operatorname{id}_X\times\gamma_S)^*$ for contractions, multiplication by $-e_X^\nabla$ for self-sewing, and the exterior product followed by negative diagonal pullback for cross-component sewing. Extend the assignment tensorwise to disconnected graphs.

The maps above make $R_{X,0}^{\mathrm{dR}}$ a strong symmetric-monoidal dg coefficient system on all stable graphs.

The shift $2d g(G)$ is even, so the exterior product has the required Koszul symmetry. Pullback commutes with the de Rham differential, and $e_X^\nabla$ is closed. Self-sewing raises the form degree and the shift by $2d$, while cross-component sewing preserves their sums. Thus every structural map has degree $0$.

A connected block of $s$ sewings joining $r$ initial components sends
\[
  \alpha_1\otimes\cdots\otimes\alpha_r
  \longmapsto
  (-1)^s(e_X^\nabla)^{s-r+1}
  j_r^*
  (\alpha_1\boxtimes\cdots\boxtimes\alpha_r).
\]
This expression depends only on the sewn pairs. Curve-gluing pullback commutes with the target diagonal and with multiplication by $e_X^\nabla$, which proves the mixed identities. Relabeling flags preserves these maps, and the tensor construction gives strong monoidality and locality.

Write $\dd^c=i(\overline{\partial}-\partial)$ on orbifold forms. For connected $G$, set
\[
  K_{\dd^c}(G)^m
  =
  \ker\mleft(
    \dd^c\colon R_{X,0}^{\mathrm{dR}}(G)^m
    \longrightarrow
    R_{X,0}^{\mathrm{dR}}(G)^{m+1}
  \mright)
\]
and
\[
  H_{\dd^c}(G)^m
  =
  K_{\dd^c}(G)^m
  /
  \dd^cR_{X,0}^{\mathrm{dR}}(G)^{m-1}.
\]
Extend both assignments tensorwise to disconnected graphs.

The $\partial\overline{\partial}$-lemma for compact Kähler orbifolds is proved in \cite[Lemma~5.4]{bazzoni-2017-0c212908}. In the real notation above it gives the following coefficientwise form of the $\dd\dd^c$ lemma.

\begin{proposition}\label{constant-map-ddc-quotient}
  The internal differential preserves $K_{\dd^c}$ and induces the zero differential on $H_{\dd^c}$. The inclusion and quotient maps
  \[
    R_{X,0}^{\mathrm{dR}}
    \longleftarrow
    K_{\dd^c}
    \xrightarrow{\pi}
    H_{\dd^c}
  \]
  are quasi-isomorphisms of coefficient systems. Moreover,
  \[
    \ker \pi_G
    =
    \dd^cR_{X,0}^{\mathrm{dR}}(G)
  \]
  is acyclic for the internal differential on every connected graph.
\end{proposition}

\begin{proof}
  The relation $\dd\dd^c+\dd^c\dd=0$ gives $\dd K_{\dd^c}\subseteq K_{\dd^c}$. If $\alpha\in K_{\dd^c}$, then $\dd\alpha$ is $\dd$-exact and $\dd^c$-closed. The $\dd\dd^c$ lemma gives $\dd\alpha=\dd\dd^c\gamma$, so $\pi_G(\dd\alpha)=0$.

  If $\dd\beta=0$, write $\dd^c\beta=\dd\dd^c\xi$ by the same lemma. Then $\beta+\dd\xi$ is $\dd^c$-closed. A $\dd$-exact form in $K_{\dd^c}$ is $\dd\dd^c\gamma$ and has primitive $\dd^c\gamma$ in $K_{\dd^c}$. This proves the assertion for the inclusion. For the quotient, $\alpha-\dd^c\gamma$ in the preceding calculation is a closed representative of $\pi_G(\alpha)$. Finally, if $\dd\alpha=0$ and $\alpha\in\operatorname{im}\dd^c$, then $\alpha=\dd\dd^c\gamma$ and the primitive $\dd^c\gamma$ belongs to $\operatorname{im}\dd^c$ itself. Thus the kernel is acyclic and the quotient map is a quasi-isomorphism.

  Holomorphic pullback commutes with $\dd^c$. The Chern form $e_X^\nabla$ has type $(d,d)$ and is both $\dd$-closed and $\dd^c$-closed. The Leibniz rule therefore shows that every contraction and sewing preserves $K_{\dd^c}$ and descends modulo $\operatorname{im}\dd^c$. Hence both maps intertwine the full coefficient-system structure.
\end{proof}

Choose automorphism-invariant Hermitian metrics on $T_X\boxtimes \mathbb E_C^\vee$ for every corolla $C$, and write $\omega_C$ for the top Chern form of the associated Chern connection.

\begin{theorem}\label{constant-map-de-rham-qme}
  There is a degree-zero connected solution $S$ of the quantum master equation for $R_{X,0}^{\mathrm{dR}}$ whose corolla coordinates are
  \[
    S_C
    =
    \hbar^{g(C)}\omega_C.
  \]
  If $G$ is connected with $p>0$ internal edges, then $S_G$ may be chosen $\dd^c$-exact of ordinary form degree $2d g(G)-p$. In particular, it vanishes when $p\geq2d g(G)$. These coordinates depend on choices of primitives.
\end{theorem}

\begin{proof}
  Each $\omega_C$ is $\dd$-closed and $\dd^c$-closed. Under the isomorphism from $H_{\dd^c}(C)$ to de Rham cohomology, its image is the cycle class of $\Omega_C$ in \zcref{constant-map-qme}. The separating and nonseparating identities in that proof therefore show that the family supported on corollas with values $\hbar^{g(C)}\pi_C(\omega_C)$ satisfies the quantum master equation for $H_{\dd^c}$.

  Apply \zcref{acyclic-kernel-lift} to $\pi\colon K_{\dd^c}\to H_{\dd^c}$ and include the resulting family in $R_{X,0}^{\mathrm{dR}}$. Every coefficient in $\hbar$ of a coordinate on a graph with at least one edge lies in the invariant subspace of $\mathfrak K(G)\otimes\ker \pi_G$, and its form factor lies in $\ker \pi_G=\operatorname{im}\dd^c$. A $p$-edge determinant has degree $p$, so a total degree-zero coordinate has coefficient degree $-p$ and ordinary form degree $2d g(G)-p$. Negative form degrees vanish. At $p=2d g(G)>0$, the form factor lies in $\operatorname{im}\dd^c\cap\Omega^0(B_G)=0$, which gives the remaining boundary case.
\end{proof}

The forms on graphs with at least one edge depend on the chosen primitives, but \zcref{acyclic-kernel-gauge} puts every such choice in the same quantum gauge orbit relative to the corolla Chern forms.

Let $t_{\mathrm{dR}}$ be a central even variable of coefficient degree $-2$. For each corolla $C$, let $\nabla_C$ be the Chern connection of an automorphism-invariant Hermitian metric on $\mathbb E_C$. Pull its Chern forms back to $B_C$ and prescribe the corolla coordinates
\[
  S_C
  =
  \hbar^{g(C)}\sum_{j=0}^{g(C)}
  (-1)^jc_j^{\nabla_C}(\mathbb E_C)t_{\mathrm{dR}}^j\omega_C.
\]
These coordinates extend to a connected solution of the quantum master equation whose value on each connected graph $G$ is a polynomial in $t_{\mathrm{dR}}$ of degree at most $g(G)$.

Every summand has coefficient degree $0$. The Hodge bundle restricts to the direct sum of the component bundles under separating gluing and differs from the lower-genus bundle by a trivial line under nonseparating gluing. Thus the image in $H_{\dd^c}$ satisfies the same two gluing identities. The argument of \zcref{constant-map-de-rham-qme} applies. Choose the primitives separately at each power of $t_{\mathrm{dR}}$, taking zero above the genus of the output. The bound $j\leq g(C)$ and additivity of genus under separating gluing keep every coordinate polynomial in $t_{\mathrm{dR}}$.

\subsection{The loop boundary for the projective line}

For $X=\mathbb P^1$ and $k=\mathbb Q$ we compare the constant-map classes with the classes obtained by inserting the inverse Poincar\'e pairing. Let $h=c_1(\mathcal O_{\mathbb P^1}(1))$ and
\[
  A
  =
  A^*(\mathbb P^1)_{\mathbb Q}
  =
  \mathbb Q[h]/(h^2),
  \qquad
  \int_{\mathbb P^1}h=1.
\]
In $A$ and $A^*(\overline{\mathcal M}_G)_{\mathbb Q}$, codimension $q$ has degree $2q$ and the differential is zero. The pairing $\eta(a,b)=\int_{\mathbb P^1}ab$ has inverse tensor
\[
  C_\eta
  =
  1\otimes h+h\otimes1,
\]
which is also the diagonal class. In particular, pulling the diagonal back along itself gives $e_{\mathbb P^1}=2h$.

For a connected graph $G$, define
\[
  R_\eta^{\mathrm{gr}}(G)
  =
  \operatorname{Hom}_{\mathbb Q}
  \mleft(
    A^{\otimes L(G)},
    A^*(\overline{\mathcal M}_G)_{\mathbb Q}
  \mright).
\]
If $F$ has degree $r$ as a homogeneous map between these graded spaces, assign it coefficient degree $r-2(g(G)-1)$. Use curve-gluing pullback for contractions and insertion of $-C_\eta$ for sewing, and extend tensorwise to disconnected graphs.

Let $p_G\colon B_G\to\overline{\mathcal M}_G$ and $\operatorname{pr}_X\colon B_G\to X$ be the projections. For connected $G$ with legs labelled $1,\ldots,n$, define $\Phi_G\colon R_{\mathbb P^1,0}(G)\to R_\eta^{\mathrm{gr}}(G)$ by
\[
  \Phi_G(\alpha)(a_1,\ldots,a_n)
  =
  (p_G)_*
  \mleft(
    \alpha
    \prod_{i=1}^n\operatorname{pr}_X^*a_i
  \mright),
\]
and extend tensorwise, with $\Phi_\varnothing=\operatorname{id}_{\mathbb Q}$.

\begin{proposition}
  The assignment $R_\eta^{\mathrm{gr}}$ satisfies the coefficient and sewing hypotheses of \zcref{graph-coefficients}. The maps $\operatorname{id}_{\mathfrak K(G)}\otimes\Phi_G$ assemble into a continuous unital dg BV morphism
  \[
    \widehat\Phi\colon
    \widehat{\mathcal A}_{R_{\mathbb P^1,0}}
    \longrightarrow
    \widehat{\mathcal A}_{R_\eta^{\mathrm{gr}}}.
  \]
\end{proposition}

\begin{proof}
  The tensor $C_\eta$ has degree $2$. Self-sewing raises the Hom degree by $2$ and the graph genus by $1$, while cross-component sewing raises the sum of the Hom degrees by $2$ and replaces the two shifts by the shift for the sum of the genera. Thus both sewings have coefficient degree $0$. The coefficient axioms follow as in \zcref{log-pointed-coefficients}, with ordinary Chow pullback replacing logarithmic Chow pullback.

  If $\alpha$ has Chow codimension $q$, then $\Phi_G(\alpha)$ has Hom degree $2q-2$ and coefficient degree $2q-2-2(g(G)-1)=2q-2g(G)$, which is the degree of $\alpha$ in $R_{\mathbb P^1,0}(G)$. The relative diagonal in $B_G\times_{\overline{\mathcal M}_G}B_G$ has class $h_1+h_2$, where $h_i$ comes from the $i$th copy of $\mathbb P^1$. Applying this correspondence to $\alpha$ gives $\alpha=p_G^*(p_G)_*(h\alpha)+h p_G^*(p_G)_*\alpha$. Curve-gluing pullback acts on the two coefficients by base change for the product projection, proving contraction compatibility.

  For self-sewing, inserting $C_\eta$ multiplies the integrand by $1\cdot h+h\cdot1=2h=e_{\mathbb P^1}$. For cross-component sewing, compatibility is the diagonal identity for $C_\eta$ together with the projection formula. Thus $\Phi$ intertwines both sewing operations. Tensorwise extension gives multiplicativity and the empty-graph unit, while preservation of component number gives continuity. The identity on each determinant line then yields the stated dg BV morphism.
\end{proof}

\begin{corollary}\label{constant-map-loop-detection}
  Let $G$ be formed from a genus-zero vertex by attaching one loop $e$ and leaving one external leg. The pullback of the genus-one constant-map class to $B_G\cong\mathbb P^1$ is $2h$, and
  \[
    \Phi_G(2h)(1)
    =2.
  \]
  Hence $\widehat\Phi$ detects the contraction term $\hbar\varepsilon_e(1)\otimes 2h$ in the quantum master equation at $G$.
\end{corollary}

\begin{proof}
  On the contracted corolla one has $\Omega_{G/e}=2h-\lambda_1$. The Hodge line pulls back trivially to the genus-zero normalization $\overline{\mathcal M}_{0,3}$, so the boundary pullback is $2h$. Integration over the labelled normalization gives the displayed value. The half-edge flip fixes the unique edge and the class $2h$, so the determinant-twisted coordinate is invariant.
\end{proof}

\begin{example}
  Return to complex differential forms. For the graph $G$ with loop $e$ in \zcref{constant-map-loop-detection}, fix a Hermitian metric on $T_{\mathbb P^1}$ with Euler form $e_{\mathbb P^1}^\nabla$. Give $T_{\mathbb P^1}\boxtimes\mathbb E_{1,1}^\vee$ the product metric, so its top Chern form restricts to $e_{\mathbb P^1}^\nabla$ on the normalization of the loop boundary. Choose a nonconstant real-valued smooth function $f$ on $\mathbb P^1$ and multiply this genus-one corolla metric by $\exp(-4\pi f)$, with $f$ pulled back from the $\mathbb P^1$ factor. For the convention $\dd^c=i(\overline{\partial}-\partial)$, the new Chern form $\omega'_{1,1}$ satisfies
  \[
    c_e^*\omega'_{1,1}
    -
    e_{\mathbb P^1}^\nabla
    =
    \dd\dd^cf.
  \]
  Here $\dd\dd^cf\neq0$, since a real harmonic function on the compact connected curve $\mathbb P^1$ is constant. Hence the residual on this loop graph for the family supported on corollas is $\hbar\varepsilon_e(1)\otimes \dd\dd^cf$. The degree-zero coordinate
  \[
    s_G
    =
    \hbar\varepsilon_e(1)\otimes \dd^cf
  \]
  is nonzero and lies in the $\dd^c$-exact kernel. The loop involution fixes the edge, the $\mathbb P^1$ factor, and this coordinate, so it is determinant-twisted invariant. Since the loop has one edge,
  \[
    D_{\mathrm{int}}s_G
    =
    -\hbar\varepsilon_e(1)\otimes \dd\dd^cf,
  \]
  which cancels the residual. Choose the other one-edge coordinates as in the proof of \zcref{acyclic-kernel-lift}; its induction then extends the corrected family to graphs with arbitrarily many edges. Thus this choice of corolla metric forces a genuinely nonzero one-edge correction.
\end{example}

The comparison in \zcref{constant-map-loop-detection} retains the determinant line of the loop. The value $2$ is the integral of the coefficient on the labelled normalization.

\subsection{Chow-valued cohomological field theories}

We now replace the constant-map class by a family of Chow classes satisfying the two gluing identities. Work over $\mathbb C$, let $V$ be a finite-dimensional vector space concentrated in degree $0$, and fix a nondegenerate symmetric pairing $\eta$ with coevaluation tensor $C_\eta\in V\otimes V$. A class of codimension $q$ has de Rham degree $2q$. To combine the different codimensions in a single degree-zero element, we use a central even variable $r$ of degree $-2$. Multiplication by $r^q$ cancels the form degree on corollas. Under separating sewing the exponents add without a Koszul sign. For a connected stable graph $G$, define
\[
  R_{\eta,r}^{\mathrm{dR}}(G)^m
  =
  \operatorname{Hom}_{\mathbb C}\mleft(
    V^{\otimes L(G)},
    \bigoplus_{q=0}^\infty
    r^q\Omega^{m+2q}(\overline{\mathcal M}_G;\mathbb C)
  \mright).
\]
The internal differential is the de Rham differential. Define disconnected coefficients tensorwise. Contractions pull forms back along the usual gluing maps of stable curves, while sewing precomposes with the negative coevaluation tensor $-C_\eta$ and uses the exterior product when it joins two components.

For this coefficient system, let $K_{\dd^c}(G)$ be the subcomplex of maps with values in $\dd^c$-closed forms and let $H_{\dd^c}(G)$ be its quotient by maps with values in $\operatorname{im}\dd^c$. Extend both assignments tensorwise.

\begin{proposition}\label{chow-cohft-de-rham-coefficients}
  The assignment $R_{\eta,r}^{\mathrm{dR}}$ satisfies the coefficient and sewing hypotheses of \zcref{graph-coefficients}. The inclusion and quotient maps
  \[
    R_{\eta,r}^{\mathrm{dR}}
    \longleftarrow
    K_{\dd^c}
    \xrightarrow{\pi}
    H_{\dd^c}
  \]
  are quasi-isomorphisms of coefficient systems, the differential on $H_{\dd^c}$ is zero, and $\ker \pi_G$ is acyclic for every connected graph $G$.
\end{proposition}

\begin{proof}
  Strong monoidality is built into the componentwise tensor definition. Relabeling flags acts simultaneously on the stable-curve factors and the state-space inputs. Gluing marked pairs in either order gives the same pullback, and insertions of coevaluation tensors in disjoint positions commute. Holomorphic gluing pullback acts on the form output, whereas sewing acts on the state-space inputs and exterior products, so the mixed identities also hold. All structural maps have coefficient degree $0$.

  Each $\overline{\mathcal M}_G$ is a smooth projective Deligne--Mumford stack and hence a compact Kähler orbifold. Holomorphic pullback commutes with $\dd^c$, while the $\dd^c$ Leibniz rule is compatible with exterior products. Thus the structural maps preserve $K_{\dd^c}$ and descend to $H_{\dd^c}$. The compact-Kähler-orbifold $\dd\dd^c$ lemma \cite[Lemma~5.4]{bazzoni-2017-0c212908} gives the two quasi-isomorphisms, the zero quotient differential, and acyclicity of $\operatorname{im}\dd^c$ exactly as in \zcref{constant-map-ddc-quotient}. Finite-dimensionality of $V$ preserves these statements after applying $\operatorname{Hom}_{\mathbb C}(V^{\otimes L(G)},-)$.
\end{proof}

Let $\Omega$ be a Chow-valued cohomological field theory for $(V,\eta)$, with codimension components
\[
  \Omega_{g,n}^{(q)}\colon
  V^{\otimes n}
  \longrightarrow
  A^q(\overline{\mathcal M}_{g,n})_{\mathbb C}.
\]
No unit or semisimplicity hypothesis is imposed. On the compact Kähler orbifold $\overline{\mathcal M}_{g,n}$, smooth orbifold forms compute cohomology with complex coefficients \cite[Section~1]{bazzoni-2017-0c212908}. Locally these forms are invariant smooth forms on finite quotient charts. Apply the cycle-class map to $\Omega_{g,n}^{(q)}$ and choose multilinear closed representatives. By the argument of \zcref{constant-map-ddc-quotient} we may take them to be $\dd^c$-closed as well. Averaging over permutations of the markings gives equivariant representatives $\omega_{g,n}^{(q)}$, hence maps $\omega_{g,I}^{(q)}$ for any marking set $I$ of size $n$. These are the initial forms on the corollas.

\begin{theorem}\label{chow-cohft-de-rham-qme}
  There is a degree-zero connected solution $S$ of the quantum master equation for $R_{\eta,r}^{\mathrm{dR}}$ whose corolla coordinates are
  \[
    S_C
    =
    \hbar^{g(C)}
    \sum_{q=0}^\infty
    r^q\omega_{g(C),L(C)}^{(q)}.
  \]
  If $G$ is connected with $p>0$ edges, the $r^q$-coefficient of its coordinate may be chosen $\dd^c$-exact of ordinary form degree $2q-p$ and therefore vanishes for $p\geq2q$. For fixed corolla forms the lifts with $\dd^c$-exact corrections form one gauge orbit under kernel-valued generators supported on graphs with edges. Allowing such generators also on corollas gives one orbit for all representatives of the same quotient classes.
\end{theorem}

\begin{proof}
  The class $r^q\omega_{g,n}^{(q)}$ has coefficient degree $0$. The cycle-class map carries the separating and nonseparating gluing identities from Chow groups to de Rham cohomology. Equality in de Rham cohomology is equality in $H_{\dd^c}$ by the $\dd\dd^c$ lemma, so the family of quotient classes supported on corollas satisfies the quantum master equation.

  Apply \zcref{acyclic-kernel-lift} to the quotient in \zcref{chow-cohft-de-rham-coefficients}. Every coefficient in $\hbar$ of a coordinate on a graph with at least one edge lies in the invariant subspace obtained by tensoring the $\dd^c$-exact kernel with the determinant line. On a $p$-edge graph, the determinant line contributes degree $p$, so the form factor of a total degree-zero $r^q$-term must have degree $2q-p$. Negative form degrees vanish, and a $\dd^c$-exact form of degree $0$ is zero, which gives the stated bound. Apply \zcref{acyclic-kernel-gauge} for fixed forms and \zcref{acyclic-kernel-corolla-gauge} when the representatives vary.
\end{proof}

\subsection{Graded Gromov--Witten theory}

Hirschi and Hugtenburg construct a chain-level theory on the Deligne--Mumford spaces for a closed symplectic manifold and recover its Gromov--Witten cohomological field theory on homology \cite[Theorem~1.10]{hirschi-2026-649e57d1}. Our starting point is the family of Gromov--Witten classes on the moduli spaces of stable curves. To allow odd insertions we work in graded vector spaces.

Let $X$ be a smooth projective complex variety of complex dimension $d$. Fix an ample class on $X$. We index the Gromov--Witten classes and their representatives by effective curve classes $\beta\in H_2(X;\mathbb Z)$, including $0$. Let $\Lambda_X$ be the graded monoid algebra over $\mathbb C$ of these classes, completed degreewise with respect to the ample degree, so that only finitely many terms occur below each energy bound. Set
\[
  \lvert Q^\beta\rvert
  =
  2\int_\beta c_1(T_X).
\]
Set $V_X=H^\bullet(X;\mathbb C)\widehat\otimes\Lambda_X$. The Poincar\'e pairing $V_X\otimes_{\Lambda_X} V_X\to\Lambda_X$ is graded symmetric of degree $-2d$, and its coevaluation tensor $C_X$ has the even degree $2d$. For a connected graph $G$, define
\[
  R_{X,\mathrm{GW}}^{\mathrm{dR}}(G)^m
  =
  \operatorname{Hom}_{\Lambda_X}^{m+2d(g(G)-1)}\mleft(
    V_X^{\otimes_{\Lambda_X} L(G)},
    \Omega^\bullet(\overline{\mathcal M}_G;\mathbb C)
    \widehat\otimes\Lambda_X
  \mright).
\]
Contractions pull back forms, sewing inserts $-C_X$ with the Koszul braiding, and disconnected coefficients are tensor products over $\mathbb C$. Sewing across components multiplies the Novikov coefficients. The internal differential is the de Rham differential.

For $2g-2+n>0$, the stabilization morphism $\mathrm{st}\colon\overline{\mathcal M}_{g,n}(X,\beta)\to\overline{\mathcal M}_{g,n}$ forgets the map to $X$ and contracts the unstable rational components of the resulting pointed curve. A component of positive degree can be contracted in this step. For insertions $\gamma_i\in H^\bullet(X;\mathbb C)$ write
\[
  \Omega^X_{g,n,\beta}(\gamma_1,\ldots,\gamma_n)
  =(\mathrm{PD}\circ\mathrm{st}_*)
  \left(\prod_i\operatorname{ev}_i^*\gamma_i
  \cap[\overline{\mathcal M}_{g,n}(X,\beta)]^{\mathrm{vir}}\right),
\]
where $\operatorname{ev}_i$ evaluates at the $i$th marking and $\mathrm{PD}$ denotes Poincaré duality on the stable-curve stack. The representatives are chosen on this smooth stack.

We recall the splitting and loop axioms in the order of the inputs used here. For the even case and the Novikov convention see \cite[Section~0.3]{pandharipande-2019-5b9cad06}. Write the diagonal tensor as $C_X=\sum_j u_j\otimes v_j$ with homogeneous factors $u_j,v_j\in H^\bullet(X;\mathbb C)$ before extension of scalars. Let $A,B$ be consecutive blocks of homogeneous insertions of lengths $n_1,n_2$, with $n_1+n_2=n$, and let $|B|$ be the sum of the degrees in $B$. For $g_1+g_2=g$, let $\xi_{\mathrm{sep}}$ glue the last markings of the two stable factors of types $(g_i,n_i+1)$. For $g\geq1$, let $\xi_{\mathrm{irr}}$ glue the last two markings of type $(g-1,n+2)$. The virtual splitting and loop formulas impose the matching of the two evaluations at a node by Gysin pullback along the diagonal of $X$ \cite[Propositions~5.3.1 and~5.3.2]{abramovich-2008-6a503ae5}. Several nodes of the source curve can map to the same node after stabilization. For a stable graph with one edge, the refined pullback of the virtual class is the sum of the pushforwards of the virtual classes with a distinguished node to the fiber product of the gluing domain and the stable-map stack over $\overline{\mathcal M}_{g,n}$, where the sum runs over the lifts of the graph with their degree assignments \cite[Theorem~6, Axiom~V]{behrend-1997-0145a950}. Applying the projection formula to the evaluation insertions gives the stabilized gluing identities \cite[Definition~9.1 and Theorem~9.2]{behrend-1996-fc11487c}
\begin{align*}
  \xi_{\mathrm{sep}}^*\Omega^X_{g,n,\beta}(A,B)
  &=\sum_{\beta_1+\beta_2=\beta}\sum_j(-1)^{|u_j||B|}
  \Omega^X_{g_1,n_1+1,\beta_1}(A,u_j)
  \boxtimes\Omega^X_{g_2,n_2+1,\beta_2}(B,v_j),\\
  \xi_{\mathrm{irr}}^*\Omega^X_{g,n,\beta}(\gamma_1,\ldots,\gamma_n)
  &=\sum_j\Omega^X_{g-1,n+2,\beta}(\gamma_1,\ldots,\gamma_n,u_j,v_j).
\end{align*}
The sum is over effective splittings. Moving $u_j$ past $B$ gives the displayed sign. Other orders of the markings follow by graded symmetry.

\begin{theorem}\label{super-gw-de-rham-qme}
  The assignment $R_{X,\mathrm{GW}}^{\mathrm{dR}}$ is a strong symmetric-monoidal dg coefficient system with degree-zero sewing maps. For any choice of homogeneous graded-symmetric $\dd$- and $\dd^c$-closed multilinear form representatives $\omega_{g,n,\beta}$ of the Gromov--Witten classes, extended by relabelling and $\Lambda_X$-linearity, there is a degree-zero connected solution $S$ of the quantum master equation whose corolla coordinates are
  \[
    S_C
    =
    \hbar^{g(C)}
    \sum_\beta
    Q^\beta\omega_{g(C),L(C),\beta}.
  \]
  The coordinates on graphs with at least one edge may be chosen $\dd^c$-exact. For fixed corolla forms all such lifts are gauge equivalent by kernel-valued generators with positive edge number. Allowing generators on corollas gives an orbit independent of the choice of representatives.
\end{theorem}

\begin{proof}
  Inserting $C_X$ raises the internal graded-Hom degree by $2d$. A self-sewing also raises the graph genus by $1$, while a separating sewing changes the shift from the sum $2d(g_1-1)+2d(g_2-1)$ to $2d(g_1+g_2-1)$. Thus this genus shift makes both sewings degree $0$. Since $2d$ is even, disjoint coevaluation insertions commute under the graded symmetry, and the remaining coefficient axioms follow from the stable-curve gluing maps exactly as in \zcref{chow-cohft-de-rham-coefficients}.

  The dimension of $\overline{\mathcal M}_{g,n}$ minus the virtual dimension of $\overline{\mathcal M}_{g,n}(X,\beta)$ is $d(g-1)-\int_\beta c_1(T_X)$. Thus $\Omega^X_{g,n,\beta}$ shifts the total degree of homogeneous insertions by $2d(g-1)-2\int_\beta c_1(T_X)$. Multiplication by $Q^\beta$ gives uniform degree $2d(g-1)$, hence coefficient degree $0$. In the quotient each gluing pullback cancels the sewing with $-C_X$. The separating term multiplies the two Novikov monomials and adds the genera. The factor $\hbar$ in the loop term restores the genus lost by cutting. The Chow varieties of effective curves of bounded ample degree have finitely many connected components, and the curve class is constant on each component. Choose primitives on a homogeneous basis of the state space separately for each class, taking zero for a zero coefficient. This preserves the support condition. The compact-K\"ahler $\dd\dd^c$ quotient and its acyclic $\dd^c$-exact kernel extend coefficientwise to the Novikov completion. Applying \zcref{acyclic-kernel-lift,acyclic-kernel-gauge} proves existence and relative gauge uniqueness for fixed forms. For varying representatives apply \zcref{acyclic-kernel-corolla-gauge}.
\end{proof}

In this construction stabilization precedes the choice of forms. The corrections are homotopies on the products of stable-curve moduli spaces. Constructing virtual chains on moduli spaces of stable maps or on the moduli spaces of maps from pierced logarithmic curves defined by Herr, Holmes and Spelier \cite[Definition~3.2.6]{herr-2026-0cfc5f01} would require additional data.

\section{Bousseau's local classes and tropical curves}\label{tropical-curves}

Mandel and Ruddat compute the square of the multiplicity of a rigid tropical curve by gluing the tensors assigned to its vertices \cite[Theorems~3.6 and~3.9]{mandel-2023-5c52a36e}. Here we retain the boundary evaluation classes of Bousseau's local logarithmic invariants and sew them along each trivalent refinement. The resulting classes recover the refined summands after imposing the point conditions. For the correspondence with stationary descendants and higher-valent vertices see \cite[Theorem~A]{kennedyhunt-2024-067f300c}.

\subsection{Local Hodge integrals and boundary evaluations}

Take $\mathsf{Col}=\mathbb Z^2\setminus\{0\}$ with $a^\dagger=-a$. For a flag $h$, write $a_h=\kappa(h)$ and $w_h=w(a_h)$, where $w(a)=\gcd(\lvert a^{(1)}\rvert,\lvert a^{(2)}\rvert)$ for $a=(a^{(1)},a^{(2)})$. The two flags of an edge $e$ have common weight $w_e$. A vertex $v$ is balanced if $\sum_{h\in\partial^{-1}(v)}a_h=0$. If $v$ is a balanced trivalent vertex with outgoing colors $a_{h_1},a_{h_2},a_{h_3}$, its multiplicity is
\[
  m_v
  =
  \lvert\det(a_{h_1},a_{h_2})\rvert,
\]
independently of the chosen pair. For the local geometric construction we take $m_v>0$, so the three directions are noncollinear. For $m\geq1$, define the formal series $\Phi_m(z)$ by writing Bousseau's local genus series as
\[
  u\Phi_m(u^2)
  =
  (-i)\mleft(q^{m/2}-q^{-m/2}\mright)
  =
  2\sin\mleft(mu/2\mright),
  \qquad
  q^{1/2}=e^{iu/2}
\]
\cite[Proposition~29]{bousseau-2019-124febd0}. Here $u,z$ are formal variables, $i^2=-1$ and $q=e^{iu}$. Thus
\[
  \Phi_m(z)
  =
  \sum_{r=0}^\infty
  \frac{(-1)^rm^{2r+1}}{2^{2r}(2r+1)!}z^r,
  \qquad
  \Phi_m(0)=m.
\]

For a trivalent vertex $v$ with outgoing directions $\Delta_v=(a_{h_1},a_{h_2},a_{h_3})$, let $w_i=w_{h_i}$ and let $D_i$ be the corresponding complete toric boundary curve. For $r\geq0$, write $\mathcal M_{r,\Delta_v}$ for Bousseau's space of genus-$r$ local logarithmic maps. The three boundary evaluations give a map $\operatorname{ev}\colon\mathcal M_{r,\Delta_v}\to D_1\times D_2\times D_3$. Write $\eta_i$ for the point class pulled back from $D_i$.

\begin{proposition}\label{local-evaluation-class}
  In the rational Chow group of codimension one on $D_1\times D_2\times D_3$,
  \[
    \operatorname{ev}_*\mleft((-1)^r\lambda_r\cap[\mathcal M_{r,\Delta_v}]^{\mathrm{vir}}\mright)
    =
    N_{r,v}
    \mleft(
      \frac{\eta_1}{w_2w_3}
      +\frac{\eta_2}{w_3w_1}
      +\frac{\eta_3}{w_1w_2}
    \mright),
  \]
  where $N_{r,v}$ is Bousseau's symmetric local invariant.
\end{proposition}

\begin{proof}
  Write the pushforward as $c_1\eta_1+c_2\eta_2+c_3\eta_3$. For $\{i,j,k\}=\{1,2,3\}$, pairing with $\eta_j\eta_k$ gives
  \[
    c_i=\int_{[\mathcal M_{r,\Delta_v}]^{\mathrm{vir}}}
    (-1)^r\lambda_r\operatorname{ev}^*(\eta_j\eta_k).
  \]
  By \cite[Lemma~23]{bousseau-2019-124febd0}, the three weighted evaluations satisfy
  \[
    w_2w_3c_1=w_3w_1c_2=w_1w_2c_3=N_{r,v}.
  \]
  Dividing by the two corresponding weights gives the formula.
\end{proof}

For a finite flag set $I$, model the labelled point-class rings of the complete toric boundary curves by
\[
  Y_I=(\mathbb P^1)^I,
  \qquad
  A_I=A^*(Y_I)_{\mathbb Q}
  =
  \mathbb Q[\eta_i:i\in I]/(\eta_i^2:i\in I).
\]
Since $\sum_{r=0}^\infty N_{r,v}z^r=\Phi_{m_v}(z)$ by \cite[Propositions~25 and~29]{bousseau-2019-124febd0}, summing the classes in \zcref{local-evaluation-class} with weights $z^r$ gives
\[
  \beta_v(z)
  =
  \frac{\Phi_{m_v}(z)}{\prod_{h\in \partial^{-1}(v)}w_h}
  \sum_{h\in \partial^{-1}(v)}w_h\eta_h
  \in A^1_{\partial^{-1}(v)}\cdbr{z}.
\]
Bousseau's gluing formula weights the diagonal Gysin pullback by the product of the edge weights \cite[Proposition~20 and Corollary~16]{bousseau-2019-124febd0}. We use the corresponding operation on the Chow rings of the boundary factors.

If the flags of $e=\{i,j\}$ have opposite colors and common weight $w_e$, let $\pi_e\colon Y_{I\sqcup\{i,j\}}\to Y_I$ forget their two factors. Since $\eta_i+\eta_j$ is the diagonal class, define
\[
  \mathsf S_e(\alpha)
  =
  w_e(\pi_e)_*\mleft(\alpha(\eta_i+\eta_j)\mright),
  \qquad
  \mathsf S_e\colon A^q_{I\sqcup\{i,j\}}\to A^{q-1}_I.
\]
For sewing between two connected components, take the exterior product first. The sewing map in the graph algebra uses the negative of this operation on each output coordinate.

\begin{proposition}\label{bousseau-evaluation-sewing}
  The maps $\mathsf S_e$ for disjoint flag pairs commute. Hence sewing any finite collection of disjoint pairs is independent of its order.
\end{proposition}

\begin{proof}
  If $e=\{i,j\}$ and $f=\{k,l\}$, let $\pi_{e,f}$ forget all four factors. Both orders give
  \[
    w_ew_f(\pi_{e,f})_*\mleft(
      \alpha(\eta_i+\eta_j)(\eta_k+\eta_l)
    \mright).
  \]
  Equivalently, the two pushforwards extract disjoint pairs of point-class coefficients, so they commute. The same product formula proves the finite-order statement.
\end{proof}

\subsection{Refinements by balanced trivalent graphs}

Prescribe a nonzero integral direction $a_l$ for each end $l\in L$, with $\sum_l a_l=0$. For a connected balanced graph $T$, orient each bounded edge $e$ from $v$ to $v'$ and take $a_e$ to be the color at $v$. An affine realization of $T$ consists of vertex positions $x_v\in\mathbb R^2$ and positive lengths satisfying
\[
  x_{v'}-x_v=\ell_ea_e,
  \qquad
  \ell_e>0.
\]

\begin{proposition}\label{realizable-refinement-finiteness}
  Fix the total genus, labelled legs, and external directions. There are only finitely many direction-labelled connected balanced trivalent graphs with genus-zero vertices admitting such a realization.
\end{proposition}

\begin{proof}
  For $j\in\{1,2\}$ and an internal edge $e$ with $a_e^{(j)}\neq0$, choose a level strictly between the $j$-coordinates of its endpoints and avoiding every vertex. Every crossing bounded edge points downward when oriented out of the vertices above the level and hence has negative outgoing $j$-component. Summing the balancing equations over those vertices gives
  \[
    \sum_{f\text{ bounded and crossing}}
    \lvert a_f^{(j)}\rvert
    =
    \sum_{l\text{ attached above}}a_l^{(j)}
    \leq
    \sum_{l\in L}\max(a_l^{(j)},0).
  \]
  The right-hand side therefore bounds $\lvert a_e^{(j)}\rvert$ for every edge, including those with zero $j$-component. For fixed genus $g$ and number $d$ of legs, a connected trivalent graph with genus-zero vertices has $2g-2+d$ vertices, so only finitely many graph topologies occur. The coordinate bounds leave finitely many integral direction assignments. For each assignment, realizability is a finite system of rational linear equations and strict inequalities.
\end{proof}

For a connected stable $\mathsf{Col}$-colored graph $G$, let $\operatorname{Ref}^+(G)$ be the finite set of isomorphism classes over $G$ of contractions $\rho\colon T\to G$ such that $T$ is balanced, every vertex of $T$ is genus zero and trivalent, the connected subgraph contracted to $v\in V(G)$ has first Betti number $g(v)$, every original edge of $G$ has one distinguished preimage edge, and $T$ has nonzero directions, positive vertex multiplicities, and a positive-length affine realization. Work over $k=\mathbb Q((z))$ with $z$ of degree $0$, independent of $\hbar$. Put
\[
  R_{\mathrm{ref}}^+(G)
  =
  \prod_{\rho\in\operatorname{Ref}^+(G)}\mleft(A_{L(G)}\otimes_{\mathbb Q}k\mright).
\]
For $\alpha\in A_{L(G)}^q\otimes_{\mathbb Q}k$, give its connected coordinate degree
\[
  \lvert\alpha\rvert=2q+2g(G)-2.
\]
Use zero differential, set the coefficient space to zero when $\operatorname{Ref}^+(G)$ is empty, and define disconnected coefficients tensorwise.

A refinement $\rho\colon T\to G$ identifies $\eta_l$ on $T$ with $\eta_{\rho(l)}$ on $G$. For a contraction $c\colon\widetilde G\to G$, identify $\eta_{c(l)}$ with $\eta_l$ under pullback, including when $c$ permutes legs. With these identifications, set
\[
  (c^*a)_\rho=a_{c\circ\rho}.
\]
Let $\rho\colon T\to\xi_pG$ be a refinement of the graph obtained by sewing a complementary pair $p$ on $G$. Write $e_p$ for the edge of $T$ over the new edge. Cutting these two edges gives the contraction $\rho\setminus e_p\colon\operatorname{cut}_{e_p}T\to G$. It identifies the two exposed legs with $p$ via $\rho$. Define
\[
  (\mu_pa)_\rho
  =
  -\mathsf S_{e_p}\mleft(a_{\rho\setminus e_p}\mright),
\]
using the exterior product first when the cut graph is disconnected.

The assignment $R_{\mathrm{ref}}^+$ is a contravariant strong symmetric-monoidal coefficient functor satisfying the sewing hypotheses of \zcref{graph-coefficients} for arbitrary cycle rank. Its contraction and sewing maps have degree $0$.

Composition of contractions is composition of refinement maps. For two sewings, cutting the two distinguished edges of a final refinement in either order gives the same refined input, and \zcref{bousseau-evaluation-sewing} gives the equality of the coefficient maps. A contraction disjoint from a sewn edge commutes with cutting its distinguished preimage. Relabeling transports the refinement and evaluation data, while the componentwise tensor definition gives locality and strong monoidality.

Nonseparating sewing sends $(q,g)$ to $(q-1,g+1)$. Separating sewing sends two inputs to $(q_1+q_2-1,g_1+g_2)$. The displayed degree is therefore preserved in both cases, and contractions preserve it.

For a trivalent refinement $T$, sew every internal edge of the exterior product of its local tensors with the positive maps $\mathsf S_e$, and denote the result by $\beta_T(z)$. For $L=L(T)$, put
\[
  P_T(z)=\prod_{v\in V(T)}\Phi_{m_v}(z),
  \qquad
  W_L=\prod_{l\in L}w_l,
  \qquad
  K_L=\sum_{l\in L}w_l\eta_l.
\]

\begin{proposition}\label{bousseau-cycle-evaluation}
  The complete evaluation tensor is
  \[
    \beta_T(z)
    =
    \begin{cases}
      P_T(z)K_L/W_L, & b_1(T)=0,\\
      2P_T(z)/W_L, & b_1(T)=1,\\
      0, & b_1(T)\geq2.
    \end{cases}
  \]
\end{proposition}

\begin{proof}
  For a tree, join two assembled pieces along flags $i,j$ of weight $w$. If $A$ and $B$ are their weighted sums of point classes excluding the joining flags $i,j$, then the coefficient of $\eta_i\eta_j$ in
  \[
    (A+w\eta_i)(B+w\eta_j)(\eta_i+\eta_j)
  \]
  is $w(A+B)$. The two input denominators and the sewing weight cancel, proving the tree formula by induction.

  For general $T$, cut a set $C$ of cycle edges whose complement is a spanning tree. Writing $\eta_{e,+}$ and $\eta_{e,-}$ for the point classes of the two flags exposed by cutting $e$, the tree formula is
  \[
    \frac{P_T(z)}{W_L\prod_{e\in C}w_e^2}
    \mleft(
      K_L+
      \sum_{e\in C}w_e(\eta_{e,+}+\eta_{e,-})
    \mright).
  \]
  If $C$ is nonempty, sewing one pair uses $(\eta_{e,+}+\eta_{e,-})^2=2\eta_{e,+}\eta_{e,-}$ and gives $2P_T(z)$ divided by the remaining displayed weights. The result is independent of every other cut-flag variable, so a second cycle sewing vanishes. Order independence follows from \zcref{bousseau-evaluation-sewing}.
\end{proof}

For a corolla $C$ and a refinement $\rho\colon T\to C$, set
\[
  (S_C)_\rho=\hbar^{g(C)}\beta_T(z),
  \qquad
  S_G=0
  \quad\text{when }E(G)\neq\varnothing.
\]

\begin{theorem}
  The family $S$ is homogeneous of degree $0$ and satisfies
  \[
    DS+\hbar\Delta S+\frac12\{S,S\}=0
  \]
  in the completed stable-graph algebra associated with $R_{\mathrm{ref}}^+$.
\end{theorem}

\begin{proof}
  Let $H$ be a connected one-edge graph and fix $\rho\colon T\to H$. The expansion term selects $\beta_T(z)$ from the contracted corolla coordinate. Cutting the distinguished preimage edge and applying the negative sewing map gives $-\beta_T(z)$. If the edge is nonseparating, cutting lowers the graph genus by $1$ and the factor $\hbar$ in $\hbar\Delta$ restores the same power of $\hbar$; if it is separating, the two cut genera add to the output genus.

  Every contraction source and every nonseparating cut source of an output with at least two edges still has an edge. After a separating cut, at least one component still has an edge. Corolla support therefore makes all higher-edge coordinates vanish.

  By \zcref{bousseau-cycle-evaluation}, a nonzero corolla coordinate has $(q,g)=(1,0)$ or $(0,1)$. In either case $2q+2g-2=0$, which proves homogeneity.
\end{proof}

There is a realizable triangle with cycle-edge directions $(1,0)$, $(0,1)$, and $(-1,-1)$ and external directions $(-2,-1)$, $(1,-1)$, and $(1,2)$. Every weight and vertex multiplicity is $1$, so its one-loop tensor is $2\Phi_1(z)^3$, with constant coefficient $2$. This tensor occurs at the genus-one corolla indexed by the triangle refinement. All coordinates of $S$ on graphs with internal edges vanish.

\subsection{Interior point markings}

The vanishing for $b_1(T)\geq2$ in \zcref{bousseau-cycle-evaluation} concerns curves without point conditions. Each interior marking contributes a bivalent vertex and changes the codimension of the class obtained by sewing.

We now equip each graph with a finite set $I(G)$ of labelled point markings and an attachment map $I(G)\to V(G)$. Write $I(v)$ for the marks at $v$. Stability means $2g(v)-2+\#\partial^{-1}(v)+\#I(v)>0$. Isomorphisms preserve the labels, contractions compose the attachment map with the vertex quotient, and only direction legs are sewn. Cutting and sewing preserve the point markings and vertex valences. For a connected subgraph contracted to one vertex, its new stability expression is the sum of the old expressions. Thus the category is closed under these operations. The determinant constructions and the proof of \zcref{dgbv-theorem} apply: the two orders of choosing distinct output edges have the same marked contraction and cut objects and opposite determinant insertions.

A genus-zero vertex $v$ with two opposite direction flags $i,j$ and one point marking is now stable. For common weight $w$, its local target can be taken as $\mathbb P^1\times\mathbb P^1$, with curve class $w[\mathbb P^1\times\{y\}]$ for a point $y\in\mathbb P^1$ and contact order $w$ along the two opposite boundary divisors. The genus-$r$ local logarithmic-map space with the extra interior marking has virtual dimension $r+2$. Let $\operatorname{ev}_{\mathrm{pt}}$ evaluate at that marking and $[\mathrm{pt}]$ be the point class on the surface. After capping with $(-1)^r\lambda_r\operatorname{ev}_{\mathrm{pt}}^*[\mathrm{pt}]$, it gives a zero-cycle whose degree is $1$ for $r=0$ and $0$ for $r>0$ by \cite[Lemma~14]{bousseau-2019-124febd0}. Proper pushforward to the two boundary-evaluation curves therefore gives that degree times $\eta_i\eta_j$, since $A_0(\mathbb P^1\times\mathbb P^1)_{\mathbb Q}$ is generated by the point class. The resulting local series is
\begin{equation}\label{bousseau-point-tensor}
  \beta_v(z)=\eta_i\eta_j.
\end{equation}
There is no factor $1/w$ at this vertex. That factor belongs to an unpointed bivalent subdivision vertex \cite[Lemma~15]{bousseau-2019-124febd0}, which is suppressed in the refinements below.

Let $\operatorname{Ref}^{+,\mathrm{pt}}(G)$ consist of isomorphism classes over $G$ of combinatorial contractions $\rho\colon T\to G$ preserving the point labels, where $T$ is balanced and every vertex is either an unpointed genus-zero trivalent vertex of positive multiplicity or a genus-zero bivalent vertex with exactly one point marking. In particular, the two flags at a pointed vertex have opposite colors and common weight. Require the same distinguished edge preimages, contracted-subgraph genera, and existence of a positive-length affine realization as for $\operatorname{Ref}^+(G)$. The positions and lengths are not part of the index. Write $V^{(j)}(T)$ for the vertices incident to $j$ direction flags. For connected $T$ with $b=b_1(T)$, $d=\#L(T)$, and $n=\#I(T)$, the vertex counts are $\#V^{(3)}(T)=2b-2+d$ and $\#V^{(2)}(T)=n$. The direction bounds in \zcref{realizable-refinement-finiteness} still hold because the bivalent vertices are balanced, so this refinement set is finite.

For connected $G$, define
\begin{equation}\label{bousseau-marked-coefficient-space}
  R_{\mathrm{pt}}(G)
  =\prod_{\rho\in\operatorname{Ref}^{+,\mathrm{pt}}(G)}
  \mleft(A_{L(G)}\otimes_{\mathbb Q}k\mright),
  \qquad
  \lvert\alpha\rvert_{\mathrm{pt}}
  =2q+2g(G)-2-2\#I(G)
  \quad(\alpha\in A^q_{L(G)}\otimes_{\mathbb Q}k).
\end{equation}
Use the same identifications of leg factors as above, zero differential and tensorwise extension to disconnected graphs. For a contraction $c$ and a sewing $p$ with distinguished preimage edge $e_p$, set
\[
  (c^*a)_\rho=a_{c\circ\rho},
  \qquad
  (\mu_pa)_\rho=-\mathsf S_{e_p}(a_{\rho\setminus e_p}),
\]
with exterior product over the connected components of the cut. The ambient category includes all numbers of markings; no enumerative dimension condition is imposed on its objects.

On graphs with point markings, $R_{\mathrm{pt}}$ in \eqref{bousseau-marked-coefficient-space} is a contravariant strong symmetric monoidal functor. Its sewing maps have degree $0$ and satisfy the hypotheses of \zcref{graph-coefficients}.

Composing contractions composes the refinement maps and the marking attachments. For two disjoint sewings, both orders cut the same distinguished preimage edges and apply the same product of commuting maps $\mathsf S_e$. For a residual contraction $c$ and an output refinement $\rho\colon T\to\xi_{\widetilde p}\widetilde G$, the edge $e_p$ of $T$ lies over $\widetilde p$ before contraction and over $p$ afterwards. Thus
\[
  (c_p^*\mu_pa)_\rho
  =-\mathsf S_{e_p}(a_{(c_p\circ\rho)\setminus e_p})
  =(\mu_{\widetilde p}c^*a)_\rho.
\]
Relabelling transports every flag, marking, and tensor; tensorwise extension gives locality and strong monoidality. A nonseparating sewing sends $(q,g,n)$ to $(q-1,g+1,n)$, and a separating sewing sends two inputs to $(q_1+q_2-1,g_1+g_2,n_1+n_2)$. In both cases the degree in \eqref{bousseau-marked-coefficient-space} is preserved. Contractions preserve all three quantities.

For a connected refinement $T$, use the trivalent classes at unmarked vertices and \eqref{bousseau-point-tensor} at marked vertices. The same sewing formula as for unmarked graphs gives
\[
  \beta_T(z)
  =\left(\prod_{e\in E(T)}\mathsf S_e\right)
  \left(\mathop{\boxtimes}_{v\in V(T)}\beta_v(z)\right)
  \in A_{L(T)}\otimes_{\mathbb Q}k.
\]
For a corolla $C$, set $(S_{\mathrm{pt},C})_\rho=\hbar^{g(C)}\beta_T(z)$, and set $S_{\mathrm{pt},G}=0$ on every connected graph with at least one edge.

\begin{theorem}\label{bousseau-marked-master}
  The family $S_{\mathrm{pt}}$ is homogeneous of degree $0$ and satisfies the quantum master equation for $R_{\mathrm{pt}}$. The same assertion holds after replacing every $\Phi_m(z)$ in the trivalent tensors by an arbitrary series $f_m(z)\in\mathbb Q\cdbr{z}$.
\end{theorem}

\begin{proof}
  Put $n=\#I(T)$ and $b=b_1(T)$. Since $\#E(T)=\#V^{(3)}(T)+n+b-1$, a nonzero complete tensor has
  \[
    \operatorname{codim}\beta_T(z)=\#V^{(3)}(T)+2n-\#E(T)=n+1-b,
    \qquad
    \lvert \beta_T(z)\rvert_{\mathrm{pt}}
    =2(n+1-b)+2b-2-2n=0.
  \]
  Relabelling leaves the complete tensor equivariant. At a one-edge output, expansion selects $\beta_T(z)$, while cutting the distinguished refinement edge and sewing it back gives $-\beta_T(z)$. The nonseparating factor $\hbar$ restores the genus lost by cutting; in the separating case the two genera add. Outputs with at least two edges have an input with at least one edge in every term and hence vanish. These arguments use only the codimensions of the local tensors and their complete sewing, and apply to every collection $(f_m)$.
\end{proof}

In fact, every degree-zero solution supported on corollas in $\widehat{\mathcal C}_{R_{\mathrm{pt}}}\cdbr{\hbar}$ is determined by its values on the one-vertex refinements. For any internal edge $e$ of $T$, contract all other edges to obtain a one-edge output. At the refinement indexed by this contraction, the expansion term is the original corolla coordinate for $T$. Thus the equation identifies it with $\mathsf S_e$ applied to the exterior product of the two cut coordinates if $e$ separates, and with $\hbar\mathsf S_e$ applied to the cut coordinate otherwise. Cutting preserves realizability by extending the two cut flags to rays. Iteration gives the complete sewing of the one-vertex values with the factor $\hbar^{b_1(T)}$, since precisely $b_1(T)$ cuts lower the total cycle rank.

Conversely, any relabelling-equivariant choices of codimension one at unpointed trivalent vertices and codimension two at marked bivalent vertices, with coefficients in $k\cdbr{\hbar}$, give a solution by this formula. The codimension calculation above is unchanged, and commutativity of the disjoint sewings gives the one-edge identities in every cutting order.

\subsection{Evaluation on rigid tropical curves}

Fix a nonempty balanced multiset $\Delta$ of nonzero integral directions, write $d=\#\Delta$, and fix an integer $n\geq0$ with $b=n+1-d\geq0$. Choose a generic configuration $\mathbf p=(p_1,\ldots,p_n)\in(\mathbb R^2)^n$ in the locus of \cite[Proposition~2]{bousseau-2019-124febd0}. Let $\mathcal T_{\Delta,\mathbf p}$ consist of the rigid parametrized tropical curves of degree $\Delta$ and genus $b$ through $\mathbf p$, with equal-direction ends unordered and the $n$ point markings retained as bivalent vertices. Finiteness and uniqueness within each combinatorial type follow from \cite[Proposition~3]{bousseau-2019-124febd0}.

This is the convention of the cubic calculation in \cite[Appendix~A]{bousseau-2019-124febd0}. If $d_a$ is the multiplicity of the vector $a$ in $\Delta$, passing from numbered ends \cite[Section~2.3]{bousseau-2019-124febd0} to this convention divides both the tropical sum and the corresponding logarithmic invariant by $\prod_a d_a!$. Distinct edges of a rigid curve through general points do not overlap \cite[Proposition~2]{bousseau-2019-124febd0}, so the numberings are inequivalent. Auxiliary labels select a refinement coordinate without changing the integral. For $g\geq b$, write $N_g^{\Delta,n}$ for the logarithmic invariant in this convention with $n$ labelled interior point insertions and $(-1)^{g-b}\lambda_{g-b}$.

\begin{proposition}\label{bousseau-marked-enumeration}
  For $T\in\mathcal T_{\Delta,\mathbf p}$, the tensor of the underlying marked graph is
  \begin{equation}\label{bousseau-marked-top-class}
    \beta_T(z)=\left(\prod_{v\in V^{(3)}(T)}\Phi_{m_v}(z)\right)
    \prod_{l\in L(T)}\eta_l.
  \end{equation}
  Consequently,
  \begin{equation}\label{bousseau-marked-series}
    \sum_{r=0}^\infty N_{b+r}^{\Delta,n}z^r
    =\sum_{T\in\mathcal T_{\Delta,\mathbf p}}\int_{Y_{L(T)}}\beta_T(z)
    =\sum_{T\in\mathcal T_{\Delta,\mathbf p}}
    \prod_{v\in V^{(3)}(T)}\Phi_{m_v}(z).
  \end{equation}
\end{proposition}

\begin{proof}
  The topological complement of the pointed vertices consists of trees with exactly one unbounded end \cite[Section~6.1]{bousseau-2019-124febd0}. Orient each tree towards that end. Pointed vertices then have two outgoing flags, trivalent vertices have one outgoing flag, and every bounded edge is incoming at exactly one trivalent vertex. An edge between two pointed vertices would leave a bounded component and hence cannot occur. A marking on an unbounded ray supplies its external flag directly through \eqref{bousseau-point-tensor}; its outward ray is one of the components of the topological complement.

  A monomial survives a sewing precisely when exactly one of the paired flag variables was selected before multiplication by the diagonal. Each pointed tensor selects both its flags. To obtain the product of the external point classes, every trivalent vertex must select its outgoing flag towards the root. This choice is unique on each tree. Writing $w_{\mathrm{in},1},w_{\mathrm{in},2}$ for the two incoming weights at $v$, the selected coefficient is $\Phi_{m_v}(z)/(w_{\mathrm{in},1}w_{\mathrm{in},2})$, and each bounded-edge sewing cancels exactly one such denominator. The output codimension is $n+1-b=d$, proving \eqref{bousseau-marked-top-class}. Extracting one factor of $u$ for each of the $2b-2+d$ trivalent vertices in \cite[Proposition~24]{bousseau-2019-124febd0} and setting $z=u^2$ gives \eqref{bousseau-marked-series}, with the same normalization on both sums. For the triviality of automorphisms of the corresponding subdivided curves in the degeneration formula see \cite[Lemma~9]{bousseau-2019-124febd0}.
\end{proof}

Let $C$ be the genus-$b$ corolla with direction legs $L$ of colors $\Delta$ and point markings $\{1,\ldots,n\}$. For each $T\in\mathcal T_{\Delta,\mathbf p}$, choose direction labels over $L$ and let $\rho_T\colon T\to C$ contract every internal edge. Define
\[
  \operatorname{Ev}_{\Delta,\mathbf p}\colon R_{\mathrm{pt}}(C)^{\operatorname{Aut}(C)}\longrightarrow k,
  \qquad
  \operatorname{Ev}_{\Delta,\mathbf p}(a)
  =\sum_{T\in\mathcal T_{\Delta,\mathbf p}}\int_{Y_L}a_{\rho_T}.
\]
The sum is finite. Invariance of $a$ and permutation invariance of integration make it independent of the chosen direction labels. Integration selects codimension $d$, whose coefficient degree is $2d+2b-2-2n=0$, so the map has degree $0$. Extend it coefficientwise in $\hbar$. Then \eqref{bousseau-marked-series} gives $\operatorname{Ev}_{\Delta,\mathbf p}(S_{\mathrm{pt},C})=\hbar^b\sum_{r=0}^\infty N_{b+r}^{\Delta,n}z^r$. On this fixed sector the coefficients lie in $\mathbb Q\cdbr{z}$, so the specialization
\[
  \mleft.u^{d-2}\operatorname{Ev}_{\Delta,\mathbf p}(S_{\mathrm{pt},C})\mright|_{\hbar=z=u^2}
  =\sum_{g\geq b}N_g^{\Delta,n}u^{2g-2+d}
\]
is defined. It compares evaluated series. The coefficient system itself remains a product of local evaluation rings, with $z$ independent of the graph-sewing parameter $\hbar$.

\begin{example}
  Take vertices $x_0=(0,0)$, $x_1=(1,0)$, $x_2=(1,1)$, $x_3=(-2,-1)$, $x_4=(-3,-1)$, and $x_5=(-3,-2)$, with bounded edges $01,12,20,34,45,53,03$. Attach the external directions $(1,-1)$, $(1,2)$, $(-1,1)$, and $(-1,-2)$ at vertices $1,2,4,5$, respectively. All weights and trivalent multiplicities are $1$, and the skeleton has genus $2$. Let $T$ be the marked graph obtained by placing point markings in the interiors of $01,12,34,45,03$.

  These five incidence conditions give a rigid type. The lines through the points on $01$ and $03$ determine $x_0$; those through the points on $01$ and $12$ determine $x_1$; the line through the point on $12$ and the diagonal through $x_0$ determine $x_2$. The other triangle is determined in the same order by the points on $34,03,45$. The lengths and marking parameters are then unique and remain positive for nearby point configurations. Every direction has a component equal to $1$ or $-1$, so those parameters can be eliminated integrally. The remaining six successive line-intersection matrices each have determinant $1$ or $-1$. Hence the full $24$-variable incidence matrix has determinant of absolute value $1$.

  Removing the marked vertices leaves rooted components $\{0,2\}$, $\{1\}$, $\{3,5\}$, and $\{4\}$. Thus
  \[
    \beta_T(z)=\Phi_1(z)^6\prod_{l\in L(T)}\eta_l,
    \qquad
    \int_{Y_{L(T)}}\beta_T(z)
    =1-\frac14z+\frac7{240}z^2-\frac2{945}z^3+O(z^4).
  \]
  Retaining one nonseparating edge $e$ and contracting the others gives a one-loop graph with vertex genus $1$. Its contraction and loop-sewing terms are $\hbar^2\varepsilon_e(1)\otimes \beta_T(z)$ and its negative. Both are nonzero and retain the determinant factor.
\end{example}

\subsection{The four-valent relation}

Itenberg and Mikhalkin prove invariance of the refined count under variation of the point conditions by comparing the resolutions at a wall \cite[Theorem~1 and proof of Lemma~3.3]{itenberg-2013-6b142140}. The four-valent case explains why we assign separate coordinates to the resolutions.

Let $ABCD$ be a convex lattice quadrilateral with vertices in cyclic order and no parallel sides. Label the vertices so that the fourth vertex $E=B+D-A$ of the parallelogram $ABED$ lies inside $ABCD$ \cite[Section~8.2]{bousseau-2019-124febd0}. With bars denoting ordinary area, set
\[
  (a,b,c,d,e,f)
  =
  \mleft(
    2\lvert BCD\rvert,
    2\lvert ABD\rvert,
    2\lvert ACD\rvert,
    2\lvert ABC\rvert,
    2\lvert BCE\rvert,
    2\lvert DEC\rvert
  \mright).
\]
The deformation identity preceding \cite[Proposition~26]{bousseau-2019-124febd0} reads
\[
  \Phi_c(z)\Phi_d(z)
  =
  \Phi_a(z)\Phi_b(z)
  +
  \Phi_e(z)\Phi_f(z),
\]
whereas the printed hypothesis of that proposition interchanges the first two products. For $z=u^2$ and $x=u/2$, the parallelogram relations $a=c+d-b$, $e=c-b$, and $f=d-b$ reduce the formula to
\[
  \sin(cx)\sin(dx)
  =
  \sin\mleft((c+d-b)x\mright)\sin(bx)
  +
  \sin\mleft((c-b)x\mright)\sin\mleft((d-b)x\mright).
\]

\begin{proposition}\label{bousseau-channel-obstruction}
  Let $a_1,\ldots,a_4$ be nonzero integral directions in the plane with $\sum_i a_i=0$ and $\det(a_i,a_j)\ne0$ for $i\ne j$. The three trivalent resolution tensors cannot arise from a single four-valent corolla coordinate by identity contraction maps.
\end{proposition}

\begin{proof}
  Let $L=\{1,2,3,4\}$ and write $D_{ij}=\det(a_i,a_j)$. For the partition $ij\mid kl$ the internal direction on the first vertex is $-a_i-a_j\ne0$. Placing the second vertex at any positive multiple of this vector from the first realizes the tree. The two multiplicities are $|D_{ij}|$ and $|D_{kl}|$. By \zcref{bousseau-cycle-evaluation} the tensor of the resolution $ij\mid kl$ has constant term
  \[
    \beta_{ij\mid kl}(0)=|D_{ij}D_{kl}|K_L/W_L.
  \]
  The factor $K_L/W_L$ is common and nonzero, even for nonprimitive ends. By the Pl\"ucker relation
  \[
    D_{12}D_{34}-D_{13}D_{24}+D_{14}D_{23}=0,
  \]
  the largest absolute product is the sum of the other two. Since both summands are positive, the three constant terms cannot all coincide. Identity contractions in the three one-edge equations would require them all to equal the same constant term.
\end{proof}

For example, take the four directions $(0,-1)$, $(3,-2)$, $(-2,3)$ and $(-1,0)$ in this order. Here $W_L=1$ and $K_L=\eta_1+\eta_2+\eta_3+\eta_4$. Thus the three pairs of multiplicities $(3,3)$, $(2,2)$ and $(1,5)$ give $9K_L$, $4K_L$ and $5K_L$ at $z=0$. The wall relation gives $9K_L=4K_L+5K_L$, whereas identity contractions would require $9K_L=4K_L=5K_L$.

Now take $t\in\mathbb Q$ nonzero and replace $\Phi_3$ by $\Phi_3+tz$, keeping the other series fixed. By \zcref{bousseau-marked-master} with no point markings, the master equation still holds. The difference between the two sides of the wall relation is
\[
  (\Phi_3+tz)^2-\Phi_2^2-\Phi_1\Phi_5
  =2tz\Phi_3+t^2z^2=6tz+O(z^2).
\]

For solutions supported on corollas, the master equation determines each refinement coordinate from the classes at its vertices. Comparing different refinements requires the additional wall relation. In \zcref{plane-refinement-application} we use a different geometric input, a relation on the moduli space of genus-two curves, to compare counts of different genera.

\section{Refined rational curves and elliptic plane curves}\label{plane-refinement-application}

We compute the first two Hodge corrections for rational plane curves by applying the dgBV quantum master equation of \zcref{super-gw-de-rham-qme} to graphs with one edge. A loop suffices in genus one. In genus two the BV bracket also enters, and sewing a constant elliptic component to a degree-$d$ component produces the term $E_d/80$. Comparing the second correction with the fourth derivative of the refined rational count with respect to $\log q$ gives a recursion for the elliptic counts.

\subsection{Plane curve invariants}

Let $h=c_1(\mathcal O_{\mathbb P^2}(1))$ and $\mathrm{pt}=h^2$. For integers $g,n,d\geq0$ subject to $2g-2+n>0$ when $d=0$, let $\gamma_1,\ldots,\gamma_n\in H^\bullet(\mathbb P^2;\mathbb C)$. For $0\leq j\leq g$, put
\[
  \langle\lambda_j;\gamma_1,\ldots,\gamma_n\rangle_{g,d}
  =\int_{[\overline{\mathcal M}_{g,n}(\mathbb P^2,d)]^{\mathrm{vir}}}
  \lambda_j\prod_{i=1}^n\operatorname{ev}_i^*\gamma_i,
\]
omitting $\lambda_0=1$ from the bracket. Repeated point insertions are written as $\mathrm{pt}^{n}$. For $d\geq1$, define $R_d=\langle\mathrm{pt}^{3d-1}\rangle_{0,d}$, $E_d=\langle\mathrm{pt}^{3d}\rangle_{1,d}$, and
\begin{equation}\label{plane-hodge-invariants}
  H_{g,d}=(-1)^g\langle\lambda_g;\mathrm{pt}^{3d-1}\rangle_{g,d}.
\end{equation}
The invariants are defined on stable-map spaces, including $R_1$ with two markings. For $2g-2+n>0$ we use the stabilized class $\Omega^{\mathbb P^2}_{g,n,d}$ of \zcref{super-gw-de-rham-qme}, with $d$ denoting the curve class $d[\mathrm{line}]$. By the projection formula we may apply the Hodge insertion and the tautological relations on $\overline{\mathcal M}_{g,n}$ after stabilization.

The genus-zero and genus-one invariants $R_d,E_d$ count curves of geometric genus $0,1$ through $3d-1,3d$ general points. Indeed, $\mathbb P^2$ is Fano, and the generic-incidence result of \cite[Proposition~4.2 and Section~4.3]{vakil-2000-9c127394} identifies these stable-map invariants with the reduced incidence loci of unramified birational maps from smooth curves. The general curves meet the toric boundary transversely and avoid its vertices, so the logarithmic invariants with unordered simple contacts give the same counts. In particular, $R_1=R_2=1$ and $E_1=E_2=0$.

\subsection{The one-edge master equation and boundary integration}

Let $S$ be a solution of \zcref{super-gw-de-rham-qme} for $X=\mathbb P^2$. Write $C_{\mathbb P^2}=\sum_j u_j\otimes v_j$ for the inverse Poincar\'e pairing
\begin{equation}\label{plane-diagonal}
  [\Delta_{\mathbb P^2}]
  =1\otimes\mathrm{pt}+h\otimes h+\mathrm{pt}\otimes1.
\end{equation}
On a connected graph with one edge, the coordinate of $D_{\mathrm{int}}S$ is de Rham exact. Passing to cohomology in \zcref{coefficientwise-qme} leaves the boundary pullback from $D_{\mathrm{exp}}S$ and a single sewing with $-C_{\mathbb P^2}$. Moving the sewing to the other side gives the positive diagonal in \eqref{plane-diagonal}.

For each $d\geq1$ put $n=3d-1$ and write $Q^d$ for $Q^{d[\mathrm{line}]}$. For a loop in total genus $g=1,2$, the factor $\hbar$ in $\hbar\Delta S$ restores the genus lost on cutting the loop. Taking the coefficient of $\hbar^g Q^d$ gives
\[
  \xi_{\mathrm{irr}}^*\Omega^{\mathbb P^2}_{g,n,d}(\mathrm{pt}^n)
  =\sum_j\Omega^{\mathbb P^2}_{g-1,n+2,d}(\mathrm{pt}^n,u_j,v_j).
\]
For two genus-one vertices, the factor $1/2$ in $\{S,S\}/2$ cancels the two orders of the vertices. Sewing multiplies the Novikov monomials. Thus for each partition of the labelled points into blocks $A,B$ of sizes $n_1,n_2$, the coefficient of $\hbar^2 Q^d$ gives
\[
  \xi_{\mathrm{sep}}^*\Omega^{\mathbb P^2}_{2,n,d}(A,B)
  =\sum_{a+b=d}\sum_j
  \Omega^{\mathbb P^2}_{1,n_1+1,a}(A,u_j)
  \boxtimes\Omega^{\mathbb P^2}_{1,n_2+1,b}(B,v_j),
\]
where $a,b\geq0$ and each label in $A,B$ carries $\mathrm{pt}$. Both factors are stable even when one block is empty.

We use the signed Hodge polynomial $\sum_{j=0}^g(-1)^j\lambda_j t_{\mathrm{dR}}^j$ before taking coefficients. Its separating restriction is the product of the two vertex polynomials, and its nonseparating restriction is the lower-genus polynomial. With its variable of degree $-2$, every term has the grading required by \zcref{super-gw-de-rham-qme}.

\begin{lemma}\label{plane-genus-one-hodge}
  For $d\geq1$, one has $H_{1,d}=-d^2R_d/24$.
\end{lemma}

\begin{proof}
  Pull $12\lambda_1=\delta_{\mathrm{irr}}$ back from $\overline{\mathcal M}_{1,1}$ along the map forgetting all but one marking on the stabilized curve. The gluing map labels the two branches of the node and has degree $2$ onto the boundary. Thus
  \[
    -H_{1,d}
    =\frac1{24}\int_{\overline{\mathcal M}_{0,n+2}}
    \xi_{\mathrm{irr}}^*\Omega^{\mathbb P^2}_{1,n,d}(\mathrm{pt}^n)
    =\frac1{24}\sum_j\langle u_j,v_j,\mathrm{pt}^n\rangle_{0,d},
  \]
  where the second equality uses the loop term $\hbar\Delta S$. The string equation eliminates both unit terms in \eqref{plane-diagonal} since $d>0$. By the divisor equation \cite[Sections~2.2.3 and~2.2.4]{kontsevich-1994-1d6669be}, each of the two remaining insertions of $h$ contributes a factor of $d$. Thus
  \[
    -H_{1,d}
    =\frac1{24}\langle h,h,\mathrm{pt}^{3d-1}\rangle_{0,d}
    =\frac{d^2}{24}R_d.
  \]
  For $d=1$ the last step uses $\langle h,\mathrm{pt},\mathrm{pt}\rangle_{0,1}=R_1=1$, since the line through two general points meets a general line once. This extends the cubic calculation of \cite[Appendix~A]{bousseau-2019-124febd0} to all positive degrees.
\end{proof}

For an expression of $\lambda_2$ in terms of strata with a nonseparating node see \cite[Section~2.2.2]{janda-2024-1a5e9271}. We use Mumford's relations to keep the separating contribution explicit, since it contains the elliptic counts.

\begin{theorem}\label{plane-genus-two-hodge}
  For every $d\geq1$,
  \begin{equation}\label{plane-genus-two-formula}
    H_{2,d}
    =\frac{d^3(2d-1)}{1920}R_d+\frac{E_d}{80}
    +\frac1{240}
    \sum_{\substack{a+b=d\\a,b>0}}
    \binom{3d-1}{3a-1}a^3bR_aE_b.
  \end{equation}
\end{theorem}

\begin{proof}
  On $\overline{\mathcal M}_2$, the relations $10\lambda_1=\delta_{\mathrm{irr}}+2\delta_{1,1}$ and $\lambda_1^2=2\lambda_2$ give
  \begin{equation}\label{genus-two-hodge-boundary}
    \lambda_2
    =\frac1{20}\lambda_1\delta_{\mathrm{irr}}
    +\frac1{10}\lambda_1\delta_{1,1}.
  \end{equation}
  The first relation is \cite[eq.~(8.4)]{mumford-1983-b7024ade}. The second is the codimension-two part of the Chern-class identity in \cite[eqs.~(5.4)--(5.5)]{mumford-1983-b7024ade}. Pull \eqref{genus-two-hodge-boundary} back along the marking-forgetting map and pair it with $\Omega^{\mathbb P^2}_{2,3d-1,d}(\mathrm{pt}^{3d-1})$. The pullback of $\delta_{1,1}$ includes every distribution of the labelled markings between the two genus-one components.

  For the first summand of \eqref{genus-two-hodge-boundary}, $\hbar\Delta S$ again replaces the boundary pullback of the Gromov--Witten class by a diagonal insertion, now in genus one. On the irreducible-boundary normalization, $\lambda_1$ pulls back to the genus-one Hodge class. The branch factor $1/2$, \eqref{plane-diagonal}, the string and divisor equations, and \zcref{plane-genus-one-hodge} give
  \begin{align*}
    \frac1{20}\int_{\overline{\mathcal M}_{2,3d-1}}
    \lambda_1\delta_{\mathrm{irr}}
    \Omega^{\mathbb P^2}_{2,3d-1,d}(\mathrm{pt}^{3d-1})
    &=\frac1{40}\langle\lambda_1;h,h,\mathrm{pt}^{3d-1}\rangle_{1,d}\\
    &=\frac{d^4}{960}R_d.
  \end{align*}

  For the second summand, the bracket $\{S,S\}/2$ gives the product of the two genus-one classes contracted with \eqref{plane-diagonal}. Under separating gluing, $\lambda_1$ restricts to $\lambda_1\boxtimes1+1\boxtimes\lambda_1$. Summing over ordered components introduces a factor $1/2$, which is cancelled by these two Hodge placements. Distinguish the Hodge-decorated component and write $a$ for its degree and $b=d-a$ for the degree of the other component. If $a,b>0$, the unit terms of \eqref{plane-diagonal} again vanish. Dimension forces $3a-1$ point markings on that component and $3b$ on the other. The positive-degree part of the second summand of \eqref{genus-two-hodge-boundary} is consequently
  \begin{equation*}
    \frac1{10}\sum_{\substack{a+b=d\\a,b>0}}
    \binom{3d-1}{3a-1}
    \langle\lambda_1;h,\mathrm{pt}^{3a-1}\rangle_{1,a}
    \langle h,\mathrm{pt}^{3b}\rangle_{1,b}
    =\frac1{240}\sum_{\substack{a+b=d\\a,b>0}}
    \binom{3d-1}{3a-1}a^3bR_aE_b.
  \end{equation*}

  A degree-zero genus-one component with $k\geq0$ ordinary markings and one branch of the node has virtual class
  \[
    [\overline{\mathcal M}_{1,k+1}(\mathbb P^2,0)]^{\mathrm{vir}}
    =(3h^2-3\lambda_1h+\lambda_1^2)
    \cap[\mathbb P^2\times\overline{\mathcal M}_{1,k+1}],
  \]
  by the constant-map formula used in \zcref{constant-map-qme}. Here $\lambda_1^2=0$, since the Hodge class pulls back from $\overline{\mathcal M}_{1,1}$. Using $\int_{\overline{\mathcal M}_{1,1}}\lambda_1=1/24$ gives
  \[
    \langle\lambda_1;1\rangle_{1,0}=\frac18,
    \qquad
    \langle h\rangle_{1,0}=-\frac18,
    \qquad
    \langle\mathrm{pt},1\rangle_{1,0}=0.
  \]
  The last two values also follow from Getzler's degree-zero calculation \cite[Proposition~2.7]{getzler-1997-3fd98f87}. If the constant component carries $\lambda_1$, dimension forces zero ordinary point markings and the unit at the node. Without $\lambda_1$, it has either zero point markings and $h$ at the node, or one point marking and the unit; the latter invariant vanishes as displayed. Two point insertions already vanish on the target.

  The splittings $a=0$ and $b=0$ in the bracket give, respectively,
  \begin{align*}
    \frac1{10}\langle\lambda_1;1\rangle_{1,0}E_d
    &=\frac{E_d}{80},\\
    \frac1{10}\langle h\rangle_{1,0}d(-H_{1,d})
    &=-\frac{d^3}{1920}R_d.
  \end{align*}
  Combining them with the two preceding boundary calculations yields
  \[
    H_{2,d}
    =\frac{d^4}{960}R_d-\frac{d^3}{1920}R_d
    +\frac{E_d}{80}
    +\frac1{240}\sum_{\substack{a+b=d\\a,b>0}}
    \binom{3d-1}{3a-1}a^3bR_aE_b,
  \]
  which is \eqref{plane-genus-two-formula}.
\end{proof}

\subsection{Derivatives of the refined count}

For $d\geq1$, let $\Delta_d$ consist of $d$ copies of each of $(1,0)$, $(0,1)$ and $(-1,-1)$. Thus $\#\Delta_d=3d$, and $3d-1$ point conditions give $b=0$ in \eqref{bousseau-marked-series}. We use the irreducible rational Block--Göttsche count $P_d(q)$ through $3d-1$ points. The projective plane is a smooth toric del Pezzo surface and $d[\mathrm{line}]$ meets each boundary line in degree $d>0$. Thus the comparison of Argüz and Bousseau \cite[Theorem~3.9]{arguz-2025-2f25a881} identifies \eqref{plane-hodge-invariants} with $N_g^{\Delta_d,3d-1}$ for unordered simple contacts. Numbering the ends would multiply the logarithmic and tropical counts by $(d!)^3$. The specialization of their formula \cite[Theorem~3.11 and eq.~(3.18)]{arguz-2025-2f25a881}, using Bousseau's correspondence \cite[Theorem~5]{bousseau-2019-124febd0}, is
\begin{equation}\label{plane-refined-hodge-series}
  \sum_{g\geq0}H_{g,d}u^{2g}
  =\Phi_1(u^2)^{3d-2}P_d(e^{iu}).
\end{equation}
Since $b=0$, the coefficient of $u^4$ here is the coefficient of $z^2$ in $\operatorname{Ev}_{\Delta_d,\mathbf p}(S_{\mathrm{pt},C})$ of \zcref{tropical-curves}. The powers of $\hbar$ in the preceding boundary calculation record the genus of the Gromov--Witten classes.

With $3d$ point conditions the genus is $1$. For $E_d=N_1^{\Delta_d,3d}$ we use the generic-incidence identification above and Mikhalkin's unrefined correspondence \cite[Theorem~1]{mikhalkin-2005-9747952f} in the logarithmic setting of \cite[Section~2.4]{bousseau-2019-124febd0}.

\begin{corollary}
  Let $d\geq1$ and $\theta=q\partial_q$. The second and fourth derivatives of $P_d$ with respect to $\log q$ at $q=1$ satisfy
  \begin{align}
    (\theta^2P_d)(1)
    &=\frac{(d-1)(d-2)}{12}R_d,\label{plane-second-derivative}\\
    (\theta^4P_d)(1)
    &=\frac{(d-1)(d-2)(6d^2-15d+8)}{240}R_d
    +\frac3{10}E_d
    +\frac1{10}\sum_{\substack{a+b=d\\a,b>0}}
    \binom{3d-1}{3a-1}a^3bR_aE_b.\label{plane-fourth-derivative}
  \end{align}
  In particular, $P_d(1)=R_d$ and $(\theta^4P_d)(1)$ determine $E_d$ recursively from the invariants of lower degree.
\end{corollary}

\begin{proof}
  Symmetry under $q\mapsto q^{-1}$ and \eqref{plane-refined-hodge-series} give
  \begin{align*}
    H_{1,d}
    &=-\frac12(\theta^2P_d)(1)-\frac{3d-2}{24}R_d,\\
    H_{2,d}
    &=\frac1{24}(\theta^4P_d)(1)
    +\frac{3d-2}{48}(\theta^2P_d)(1)
    +\frac{(3d-2)(15d-12)}{5760}R_d.
  \end{align*}
  Substituting \zcref{plane-genus-one-hodge,plane-genus-two-hodge} proves \eqref{plane-second-derivative} and \eqref{plane-fourth-derivative}. Solving the latter for $E_d$ gives
  \begin{equation}\label{plane-elliptic-reconstruction}
    E_d=\frac{10}{3}(\theta^4P_d)(1)
    -\frac{(d-1)(d-2)(6d^2-15d+8)}{72}P_d(1)
    -\frac13\sum_{\substack{a+b=d\\a,b>0}}
    \binom{3d-1}{3a-1}a^3bR_aE_b.
  \end{equation}
  Every $E_b$ in the sum has $b<d$.
\end{proof}

Fix a general configuration $\mathbf p$ of $3d-1$ points. For $T\in\mathcal T_{\Delta_d,\mathbf p}$, let $v$ range over the unpointed trivalent vertices of $T$. The expansion
\[
  \prod_v\Phi_{m_v}(z)
  =\mleft(\prod_v m_v\mright)
  \mleft(1-\frac{z}{24}\sum_v m_v^2
    +\frac{z^2}{5760}\mleft(5\mleft(\sum_v m_v^2\mright)^2-2\sum_v m_v^4\mright)
  +O(z^3)\mright)
\]
and \eqref{bousseau-marked-series} turn the two Hodge identities into the sum rules
\begin{align*}
  \sum_T\mleft(\prod_v m_v\mright)\sum_v m_v^2&=d^2R_d,\\
  \sum_T\mleft(\prod_v m_v\mright)\mleft(5\mleft(\sum_v m_v^2\mright)^2-2\sum_v m_v^4\mright)
  &=3d^3(2d-1)R_d+72E_d
  +24\sum_{\substack{a+b=d\\a,b>0}}
  \binom{3d-1}{3a-1}a^3bR_aE_b.
\end{align*}
The sums use the same general point configuration and boundary-contact convention as $P_d$.

Let the formal variable $Q$ record the plane degree and $x$ the number of labelled point insertions. Define
\begin{align*}
  \mathcal R(Q,x)&=\sum_{d\geq1}R_dQ^d\frac{x^{3d-1}}{(3d-1)!},\\
  \mathcal E(Q,x)&=\sum_{d\geq1}E_dQ^d\frac{x^{3d}}{(3d)!}.
\end{align*}
Then \eqref{plane-genus-two-formula} is equivalent to
\[
  \sum_{d\geq1}H_{2,d}Q^d\frac{x^{3d-1}}{(3d-1)!}
  =\frac{2(Q\partial_Q)^4-(Q\partial_Q)^3}{1920}\mathcal R
  +\frac1{80}\partial_x\mathcal E
  +\frac1{240}\mleft((Q\partial_Q)^3\mathcal R\mright)(Q\partial_Q\mathcal E).
\]
For $a+b=d$, the contribution of $a^3bR_aE_b$ to the coefficient of $Q^dx^{3d-1}/(3d-1)!$ in the product carries the weight $\binom{3d-1}{3a-1}$.

\begin{example}
  The plane Fock-space formula \cite[Corollary~3.7(1)]{block-2016-797bb90f}, followed by the logarithm extracting irreducible curves \cite[Remark~3.10]{block-2016-797bb90f}, gives
  \[
    P_4(q)=q^3+13q^2+94q+404+94q^{-1}+13q^{-2}+q^{-3}.
  \]
  Before taking the logarithm, the refined Severi polynomial has central coefficient $459$; the logarithm removes $\binom{11}{2}=55$ line-plus-smooth-cubic curves. Thus $R_4=620$, $(\theta^2P_4)(1)=310$, and $(\theta^4P_4)(1)=766$. The unique cubic through nine general points is smooth, so $E_3=1$. Together with $E_1=E_2=0$, this makes the splitting sum in \eqref{plane-fourth-derivative} equal to $\binom{11}{2}3=165$. Formula \eqref{plane-elliptic-reconstruction} yields
  \[
    E_4=\frac{10}{3}766-\frac{11}{3}620-\frac{165}{3}=225.
  \]
  The four contributions in the proof of \zcref{plane-genus-two-hodge} give
  \[
    H_{2,4}=\frac{496}{3}-\frac{62}{3}+\frac{45}{16}+\frac{11}{16}
    =\frac{889}{6}.
  \]
\end{example}

For $\Delta_d$ and $n=3d-1$, the coefficient of $z^2$ in the tropical sum \eqref{bousseau-marked-series} equals $H_{2,d}$ by \eqref{plane-refined-hodge-series}. Its elliptic term $E_d/80$ comes from splitting at a separating node with one component of degree zero. The calculation integrates tautological classes on the moduli space of stable curves and requires neither a scalar evaluation of the determinant line nor a second application of the BV operator $\Delta$. We make no claim of priority for the numerical formulas.

\section*{Declarations}

\subsection*{Funding}
The authors were partially supported by Taiwan NSTC grant 115-2115-M-002-010-MY2 and NTU Core Consortiums grant 115L890503 (TIMS).

\subsection*{Author contributions}
Both authors contributed to and approved the manuscript.

\subsection*{Data availability}
No datasets were generated or analysed during this study.

\subsection*{Competing interests}
The authors have no relevant financial or non-financial interests to disclose.

\subsection*{Statement on AI use}
During the preparation of this manuscript, the authors benefited from the assistance of GPT-6. The original ideas, main results, and overall mathematical framework of this work were developed by the authors. All AI-assisted suggestions and outputs were evaluated by the authors, who take full responsibility for the correctness of the manuscript.

\printbibliography

@ARTICLE{deligne-1975-969a9088,
  AUTHOR = {Deligne, Pierre Ren\'{e} and Griffiths, Phillip Augustus and Morgan, John Willard and Sullivan, Dennis Parnell},
  DATE = {1975},
  DOI = {10.1007/bf01389853},
  ISSN = {0020-9910},
  JOURNALTITLE = {Inventiones Mathematicae},
  MRNUMBER = {382702},
  NUMBER = {3},
  PAGES = {245--274},
  SHORTJOURNAL = {Invent. Math.},
  TITLE = {Real homotopy theory of {K\"{a}hler} manifolds},
  VOLUME = {29},
}

@INCOLLECTION{mumford-1983-b7024ade,
  AUTHOR = {Mumford, David},
  EDITOR = {Artin, Michael and Tate, Jr., John Torrence},
  LOCATION = {Boston, MA},
  PUBLISHER = {Birkh\"{a}user Boston},
  BOOKTITLE = {Geometry},
  DATE = {1983},
  DOI = {10.1007/978-1-4757-9286-7_12},
  ISBN = {9783764331337},
  MAINSUBTITLE = {Papers Dedicated to {I.} {R.} {Shafarevich} on the Occasion of His Sixtieth Birthday},
  MAINTITLE = {Arithmetic and Geometry},
  MRNUMBER = {717614},
  NUMBER = {36},
  PAGES = {271--328},
  SERIES = {Progress in Mathematics},
  SHORTSERIES = {Progr. Math.},
  TITLE = {Towards an enumerative geometry of the moduli space of curves},
  VOLUME = {2},
}

@ARTICLE{kontsevich-1994-1d6669be,
  AUTHOR = {Kontsevich, Maxim and Manin, Yuri Ivanovich},
  URL = {https://projecteuclid.org/euclid.cmp/1104270948},
  DATE = {1994},
  DOI = {10.1007/bf02101490},
  ISSN = {0010-3616},
  JOURNALTITLE = {Communications in Mathematical Physics},
  MRNUMBER = {1291244},
  NUMBER = {3},
  PAGES = {525--562},
  SHORTJOURNAL = {Comm. Math. Phys.},
  TITLE = {{Gromov}--{Witten} classes, quantum cohomology, and enumerative geometry},
  VOLUME = {164},
}

@ARTICLE{behrend-1996-fc11487c,
  AUTHOR = {Behrend, Kai and Manin, Yuri Ivanovich},
  DATE = {1996},
  DOI = {10.1215/s0012-7094-96-08501-4},
  ISSN = {0012-7094},
  JOURNALTITLE = {Duke Mathematical Journal},
  MRNUMBER = {1412436},
  NUMBER = {1},
  PAGES = {1--60},
  SHORTJOURNAL = {Duke Math. J.},
  TITLE = {Stacks of stable maps and {Gromov}--{Witten} invariants},
  VOLUME = {85},
}

@ARTICLE{behrend-1997-0145a950,
  AUTHOR = {Behrend, Kai},
  DATE = {1997},
  DOI = {10.1007/s002220050132},
  ISSN = {0020-9910},
  JOURNALTITLE = {Inventiones Mathematicae},
  MRNUMBER = {1431140},
  NUMBER = {3},
  PAGES = {601--617},
  SHORTJOURNAL = {Invent. Math.},
  TITLE = {{Gromov}--{Witten} invariants in algebraic geometry},
  VOLUME = {127},
}

@ARTICLE{eguchi-1997-cbc9179a,
  AUTHOR = {Eguchi, Tohru and Hori, Kentaro and Xiong, Chuan-Sheng},
  DATE = {1997},
  DOI = {10.1016/s0370-2693(97)00401-2},
  ISSN = {0370-2693},
  JOURNALTITLE = {Physics Letters. B},
  MRNUMBER = {1454328},
  NUMBER = {1--2},
  PAGES = {71--80},
  SHORTJOURNAL = {Phys. Lett. B},
  TITLE = {Quantum cohomology and {Virasoro} algebra},
  VOLUME = {402},
}

@ARTICLE{getzler-1997-3fd98f87,
  AUTHOR = {Getzler, Ezra},
  DATE = {1997},
  DOI = {10.1090/s0894-0347-97-00246-4},
  ISSN = {0894-0347},
  JOURNALTITLE = {Journal of the American Mathematical Society},
  MRNUMBER = {1451505},
  NUMBER = {4},
  PAGES = {973--998},
  SHORTJOURNAL = {J. Amer. Math. Soc.},
  TITLE = {Intersection theory on {$\overline{\mathcal{M}}_{1,4}$} and elliptic {Gromov}--{Witten} invariants},
  VOLUME = {10},
}

@ARTICLE{getzler-1998-03bbd8bd,
  AUTHOR = {Getzler, Ezra and Kapranov, Mikhail},
  DATE = {1998},
  DOI = {10.1023/A:1000245600345},
  ISSN = {0010-437X},
  JOURNALTITLE = {Compositio Mathematica},
  MRNUMBER = {1601666},
  NUMBER = {1},
  PAGES = {65--126},
  SHORTJOURNAL = {Compos. Math.},
  TITLE = {Modular operads},
  VOLUME = {110},
}

@ARTICLE{pandharipande-1999-bce86e0a,
  AUTHOR = {Pandharipande, Rahul Vijay},
  DATE = {1999},
  DOI = {10.1007/s002080050279},
  ISSN = {0025-5831},
  JOURNALTITLE = {Mathematische Annalen},
  MRNUMBER = {1686935},
  NUMBER = {4},
  PAGES = {715--729},
  SHORTJOURNAL = {Math. Ann.},
  TITLE = {A geometric construction of {Getzler}'s elliptic relation},
  VOLUME = {313},
}

@ARTICLE{faber-2000-263518d2,
  AUTHOR = {Faber, Carel and Pandharipande, Rahul Vijay},
  DATE = {2000},
  DOI = {10.1007/s002229900028},
  ISSN = {0020-9910},
  JOURNALTITLE = {Inventiones Mathematicae},
  MRNUMBER = {1728879},
  NUMBER = {1},
  PAGES = {173--199},
  SHORTJOURNAL = {Invent. Math.},
  TITLE = {Hodge integrals and {Gromov}--{Witten} theory},
  VOLUME = {139},
}

@ARTICLE{vakil-2000-9c127394,
  AUTHOR = {Vakil, Ravi},
  DATE = {2000},
  DOI = {10.1007/s002291020053},
  ISSN = {0025-2611},
  JOURNALTITLE = {Manuscripta Mathematica},
  MRNUMBER = {1771228},
  NUMBER = {1},
  PAGES = {53--84},
  SHORTJOURNAL = {Manuscripta Math.},
  TITLE = {Counting curves on rational surfaces},
  VOLUME = {102},
}

@ARTICLE{guillensantos-2005-894f3d9e,
  AUTHOR = {Guill\'{e}n Santos, Francisco and Navarro Aznar, Vicen\c{c} and Pascual Gainza, Pere and Roig Mart\'{\i}, Agust\'{\i}},
  DATE = {2005},
  DOI = {10.1215/s0012-7094-05-12924-6},
  ISSN = {0012-7094},
  JOURNALTITLE = {Duke Mathematical Journal},
  MRNUMBER = {2165544},
  NUMBER = {2},
  PAGES = {291--335},
  SHORTJOURNAL = {Duke Math. J.},
  TITLE = {Moduli spaces and formal operads},
  VOLUME = {129},
}

@ARTICLE{mikhalkin-2005-9747952f,
  AUTHOR = {Mikhalkin, Grigory},
  DATE = {2005},
  DOI = {10.1090/s0894-0347-05-00477-7},
  ISSN = {0894-0347},
  JOURNALTITLE = {Journal of the American Mathematical Society},
  MRNUMBER = {2137980},
  NUMBER = {2},
  PAGES = {313--377},
  SHORTJOURNAL = {J. Amer. Math. Soc.},
  TITLE = {Enumerative tropical algebraic geometry in {$\mathbb{R}^2$}},
  VOLUME = {18},
}

@ARTICLE{barannikov-2007-f30a4999,
  AUTHOR = {Barannikov, Serguei},
  DATE = {2007},
  DOI = {10.1093/imrn/rnm075},
  EID = {rnm075},
  ISSN = {1073-7928},
  JOURNALTITLE = {International Mathematics Research Notices},
  MRNUMBER = {2359547},
  NUMBER = {19},
  PAGETOTAL = {31},
  SHORTJOURNAL = {Int. Math. Res. Not. {IMRN}},
  TITLE = {Modular operads and {Batalin}--{Vilkovisky} geometry},
  VOLUME = {2007},
}

@ARTICLE{abramovich-2008-6a503ae5,
  AUTHOR = {Abramovich, Dan and Graber, Tom and Vistoli, Angelo},
  DATE = {2008},
  DOI = {10.1353/ajm.0.0017},
  ISSN = {0002-9327},
  JOURNALTITLE = {American Journal of Mathematics},
  MRNUMBER = {2450211},
  NUMBER = {5},
  PAGES = {1337--1398},
  SHORTJOURNAL = {Amer. J. Math.},
  TITLE = {{Gromov}--{Witten} theory of {Deligne}--{Mumford} stacks},
  VOLUME = {130},
}

@ARTICLE{lazarev-2008-c2bd3201,
  AUTHOR = {Lazarev, Andrey Yur'evich and Voronov, Alexander A.},
  DATE = {2008},
  DOI = {10.1016/j.aim.2008.03.022},
  ISSN = {0001-8708},
  JOURNALTITLE = {Advances in Mathematics},
  MRNUMBER = {2431663},
  NUMBER = {6},
  PAGES = {1878--1894},
  SHORTJOURNAL = {Adv. Math.},
  SUBTITLE = {{Koszul} and {Verdier} duality},
  TITLE = {Graph homology},
  VOLUME = {218},
}

@ARTICLE{itenberg-2013-6b142140,
  AUTHOR = {Itenberg, Ilia and Mikhalkin, Grigory},
  DATE = {2013},
  DOI = {10.1093/imrn/rns207},
  ISSN = {1073-7928},
  JOURNALTITLE = {International Mathematics Research Notices},
  MRNUMBER = {3142257},
  NUMBER = {23},
  PAGES = {5289--5320},
  SHORTJOURNAL = {Int. Math. Res. Not. {IMRN}},
  TITLE = {On {Block}--{G\"{o}ttsche} multiplicities for planar tropical curves},
  VOLUME = {2013},
}

@ARTICLE{dolgushev-2015-df754c67,
  AUTHOR = {Dolgushev, Vasily Alexandrovich and Rogers, Christopher Lee},
  DATE = {2015},
  DOI = {10.1016/j.jalgebra.2015.01.032},
  ISSN = {0021-8693},
  JOURNALTITLE = {Journal of Algebra},
  MRNUMBER = {3323983},
  PAGES = {260--302},
  SHORTJOURNAL = {J. Algebra},
  TITLE = {A version of the {Goldman}--{Millson} theorem for filtered {$L_\infty$}-algebras},
  VOLUME = {430},
}

@ARTICLE{kaufmann-2015-b20d6fb6,
  AUTHOR = {Kaufmann, Ralph M. and Ward, Benjamin C. and Z\'{u}\~{n}iga, J. Javier},
  DATE = {2015},
  DOI = {10.1063/1.4932962},
  EID = {103504},
  ISSN = {0022-2488},
  JOURNALTITLE = {Journal of Mathematical Physics},
  MRNUMBER = {3412702},
  NUMBER = {10},
  PAGETOTAL = {40},
  SHORTJOURNAL = {J. Math. Phys.},
  TITLE = {The odd origin of {Gerstenhaber} brackets, {Batalin}--{Vilkovisky} operators, and master equations},
  VOLUME = {56},
}

@ARTICLE{block-2016-797bb90f,
  AUTHOR = {Block, Florian and G\"{o}ttsche, Lothar},
  DATE = {2016},
  DOI = {10.1093/imrn/rnv355},
  ISSN = {1073-7928},
  JOURNALTITLE = {International Mathematics Research Notices},
  MRNUMBER = {3579972},
  NUMBER = {21},
  PAGES = {6553--6580},
  SHORTJOURNAL = {Int. Math. Res. Not. {IMRN}},
  TITLE = {{Fock} spaces and refined {Severi} degrees},
  VOLUME = {2016},
}

@ARTICLE{block-2016-c0ce3693,
  AUTHOR = {Block, Florian and G\"{o}ttsche, Lothar},
  DATE = {2016},
  DOI = {10.1112/s0010437x1500754x},
  ISSN = {0010-437X},
  JOURNALTITLE = {Compositio Mathematica},
  MRNUMBER = {3453390},
  NUMBER = {1},
  PAGES = {115--151},
  SHORTJOURNAL = {Compos. Math.},
  TITLE = {Refined curve counting with tropical geometry},
  VOLUME = {152},
}

@INCOLLECTION{bazzoni-2017-0c212908,
  AUTHOR = {Bazzoni, Giovanni and Biswas, Indranil and Fern\'{a}ndez, Marisa and Mu\~{n}oz, Vicente and Tralle, Aleksy},
  EDITOR = {Chiossi, Simon G. and Fino, Anna and Musso, Emilio and Podest\`{a}, Fabio and Vezzoni, Luigi},
  LOCATION = {Cham},
  PUBLISHER = {Springer},
  BOOKTITLE = {Special Metrics and Group Actions in Geometry},
  DATE = {2017},
  DOI = {10.1007/978-3-319-67519-0_2},
  ISBN = {978-3-319-67518-3},
  MRNUMBER = {3751961},
  NUMBER = {23},
  PAGES = {23--57},
  SERIES = {Springer INdAM Series},
  SHORTSERIES = {Springer INdAM Ser.},
  TITLE = {Homotopic properties of {K\"{a}hler} orbifolds},
}

@ARTICLE{bousseau-2019-124febd0,
  AUTHOR = {Bousseau, Pierrick},
  DATE = {2019},
  DOI = {10.1007/s00222-018-0823-z},
  ISSN = {0020-9910},
  JOURNALTITLE = {Inventiones Mathematicae},
  MRNUMBER = {3904449},
  NUMBER = {1},
  PAGES = {1--79},
  SHORTJOURNAL = {Invent. Math.},
  TITLE = {Tropical refined curve counting from higher genera and lambda classes},
  VOLUME = {215},
}

@INPROCEEDINGS{pandharipande-2019-5b9cad06,
  AUTHOR = {Pandharipande, Rahul Vijay},
  EDITOR = {Sirakov, Boyan and de Souza, Paulo Ney and Viana, Marcelo},
  LOCATION = {Singapore},
  PUBLISHER = {World Scientific},
  BOOKTITLE = {Plenary Lectures},
  DATE = {2019},
  DOI = {10.1142/9789813272880_0031},
  ISBN = {978-981-3272-90-3},
  MAINSUBTITLE = {{Rio de Janeiro} 2018},
  MAINTITLE = {Proceedings of the {International Congress of Mathematicians}},
  MRNUMBER = {3966747},
  PAGES = {869--898},
  TITLE = {Cohomological field theory calculations},
  VOLUME = {1},
}

@ARTICLE{yu-2021-94e63897,
  AUTHOR = {Yu, Hao},
  DATE = {2021},
  DOI = {10.1007/s40062-021-00286-4},
  ISSN = {2193-8407},
  JOURNALTITLE = {Journal of Homotopy and Related Structures},
  MRNUMBER = {4303646},
  NUMBER = {3},
  PAGES = {427--449},
  SHORTJOURNAL = {J. Homotopy Relat. Struct.},
  TITLE = {The equivalence between {Feynman} transform and {Verdier} duality},
  VOLUME = {16},
}

@ONLINE{holmes-2023-6c6e95a5,
  AUTHOR = {Holmes, David and Spelier, Pim},
  DATE = {2023},
  EPRINT = {2308.01099},
  EPRINTCLASS = {math.AG},
  EPRINTTYPE = {arxiv},
  TITLE = {Logarithmic cohomological field theories},
}

@ARTICLE{mandel-2023-5c52a36e,
  AUTHOR = {Mandel, Travis and Ruddat, Helge},
  DATE = {2023},
  DOI = {10.1093/imrn/rnab332},
  ISSN = {1073-7928},
  JOURNALTITLE = {International Mathematics Research Notices},
  MRNUMBER = {4565638},
  NUMBER = {4},
  PAGES = {3249--3304},
  SHORTJOURNAL = {Int. Math. Res. Not. {IMRN}},
  TITLE = {Tropical quantum field theory, mirror polyvector fields, and multiplicities of tropical curves},
}

@ARTICLE{dotsenko-2024-86ee8771,
  AUTHOR = {Dotsenko, Vladimir and Shadrin, Sergey and Vaintrob, Arkady and Vallette, Bruno},
  DATE = {2024},
  DOI = {10.1515/crelle-2023-0098},
  ISSN = {0075-4102},
  JOURNALTITLE = {Journal f\"{u}r die reine und angewandte Mathematik},
  MRNUMBER = {4726567},
  PAGES = {91--157},
  SHORTJOURNAL = {J. Reine Angew. Math.},
  TITLE = {Deformation theory of cohomological field theories},
  VOLUME = {809},
}

@ARTICLE{janda-2024-1a5e9271,
  AUTHOR = {Janda, Felix and Wang, Xin},
  DATE = {2024},
  DOI = {10.1007/s00220-024-04931-w},
  EID = {47},
  ISSN = {0010-3616},
  JOURNALTITLE = {Communications in Mathematical Physics},
  MRNUMBER = {4706055},
  NUMBER = {2},
  PAGETOTAL = {25},
  SHORTJOURNAL = {Comm. Math. Phys.},
  TITLE = {Universal equations for higher genus {Gromov}--{Witten} invariants from {Hodge} integrals},
  VOLUME = {405},
}

@ARTICLE{kennedyhunt-2024-067f300c,
  AUTHOR = {Kennedy-Hunt, Patrick and Shafi, Qaasim and Urundolil Kumaran, Ajith},
  DATE = {2024},
  DOI = {10.1007/s00220-024-05114-3},
  EID = {240},
  ISSN = {0010-3616},
  JOURNALTITLE = {Communications in Mathematical Physics},
  MRNUMBER = {4797751},
  NUMBER = {10},
  PAGETOTAL = {41},
  SHORTJOURNAL = {Comm. Math. Phys.},
  TITLE = {Tropical refined curve counting with descendants},
  VOLUME = {405},
}

@ONLINE{arguz-2025-2f25a881,
  AUTHOR = {Arg\"{u}z, H\"{u}lya and Bousseau, Pierrick},
  DATE = {2025},
  EPRINT = {2506.02770},
  EPRINTCLASS = {math.AG},
  EPRINTTYPE = {arxiv},
  TITLE = {{BPS} polynomials and {Welschinger} invariants},
}

@ONLINE{herr-2026-0cfc5f01,
  AUTHOR = {Herr, Leo and Holmes, David and Spelier, Pim},
  DATE = {2026},
  EPRINT = {2608.24718},
  EPRINTCLASS = {math.AG},
  EPRINTTYPE = {arxiv},
  TITLE = {Splitting and loop theorems in logarithmic {Gromov}--{Witten} theory},
}

@ONLINE{hirschi-2026-649e57d1,
  AUTHOR = {Hirschi, Amanda and Hugtenburg, Kai},
  DATE = {2026},
  EPRINT = {2605.03521},
  EPRINTCLASS = {math.SG},
  EPRINTTYPE = {arxiv},
  SUBTITLE = {Construction},
  TITLE = {Open-closed {Deligne}--{Mumford} field theories},
}

\end{document}